\documentclass[11pt,twoside]{article}
\usepackage[hmargin=3cm,vmargin=1in,a4paper,centering]{geometry}
\usepackage[T1]{fontenc}
\usepackage[lining]{ebgaramond}
\usepackage{amsmath,amsthm,mathtools}
\usepackage[ebgaramond]{newtxmath}
\usepackage{enumerate}
\usepackage[font=footnotesize, labelfont=bf, labelsep=colon, margin=0.5in]{caption}
\usepackage{graphicx}
\graphicspath{{./}{figures/}}

\usepackage{xcolor}
\usepackage[toc,titletoc]{appendix}
\appendixtocoff
\usepackage{etoolbox, apptools}
\AtBeginEnvironment{appendices}{\appendixtrue}
\usepackage[nobottomtitles,pagestyles]{titlesec}
\titleformat{\section}
{\normalfont\large\bfseries}
{\filcenter\IfAppendix{Appendix }{\S}\thesection.}{1ex}{\filcenter}
\titleformat{\subsection}
{\normalfont\bfseries}
{\filcenter\S\thesubsection.}{1ex}{\filcenter}
\usepackage[hypertexnames=false,colorlinks,allcolors=blue,pagebackref]{hyperref}
\usepackage{pifont}
\renewcommand*{\backrefalt}[4]{%
\ifcase #1 %
\textcolor{red}{No citations}%
\or
\ding{43}~p.~#2%
\else
\ding{43}~pp.~#2%
\fi}
\usepackage{breakcites}
\newcommand{\mydoi}[1]{\href{https://doi.org/#1}{doi: #1}}
\newcommand{\myarXiv}[1]{\href{https://arxiv.org/abs/#1}{arXiv: #1}}
\numberwithin{equation}{section}
\ifdefined\iflatexml
\theoremstyle{plain}
\newtheorem{theorem}{Theorem}[section]
\newtheorem{proposition}[theorem]{Proposition}
\newtheorem{lemma}[theorem]{Lemma}
\newtheorem{corollary}[theorem]{Corollary}
\theoremstyle{definition}

\newtheorem{remark}[theorem]{Remark}
\else
\usepackage{tcolorbox,varwidth}
\tcbuselibrary{skins, breakable, theorems}
\colorlet{thmcolor}{orange!80!white}
\colorlet{conjcolor}{orange!40!white}
\colorlet{remcolor}{teal!50!white}
\colorlet{defncolor}{blue!50!black}
\usepackage{keytheorems}
\tcbset{commonstyle/.style={%
colback=white!95!tcbcolframe,
colbacktitle=white!80!tcbcolframe,
arc=2mm,
fonttitle=\bfseries,
coltitle=black,
enhanced,
varwidth boxed title*=-2cm,
attach boxed title to top left={yshift=-3mm,xshift=0.5cm,yshifttext=-1mm},
description font=\mdseries,
breakable,
before upper={\parindent15pt\noindent},
beforeafter skip balanced=10.0pt plus 1.0pt minus 1.0pt,
separator sign={\textbf{: }},
overlay first={\draw[color=tcbcolframe, line width=.5pt] (frame.south west)--(frame.south east);},
overlay middle={\draw[color=tcbcolframe, line width=.5pt] (frame.south west)--(frame.south east);\draw[color=tcbcolframe, line width=.5pt] (frame.north west)--(frame.north east);},
overlay last={\draw[color=tcbcolframe, line width=.5pt] (frame.north west)--(frame.north east);}
}
}
\newkeytheoremstyle{mythmstyle}{
bodyfont=\normalfont,
headpunct={},
notebraces={}{},
noteseparator={: },
notefont=\bfseries,
tcolorbox = {colframe=thmcolor,commonstyle}
}
\newkeytheoremstyle{myremstyle}{
bodyfont=\normalfont,
headpunct={},
notebraces={}{},
noteseparator={: },
notefont=\bfseries,
tcolorbox = {colframe=remcolor,commonstyle}
}
\newkeytheoremstyle{mydefstyle}{
bodyfont=\normalfont,
headpunct={},
notebraces={}{},
noteseparator={: },
notefont=\bfseries,
tcolorbox = {colframe=defncolor,commonstyle}
}
\newkeytheorem{theorem}[name=Theorem, style=mythmstyle, parent=section]
\newkeytheorem{lemma}[name=Lemma, style=mythmstyle, sibling=theorem]
\newkeytheorem{proposition}[name=Proposition, style=mythmstyle, sibling=theorem]
\newkeytheorem{corollary}[name=Corollary, style=mythmstyle, sibling=theorem]
\newkeytheorem{remark}[name=Remark, sibling=theorem, style=myremstyle]
\newkeytheorem{definition}[name=Definition, style=mydefstyle, sibling=theorem]
\fi
\usepackage{mleftright}
\mleftright
\usepackage{array,booktabs}
\newcommand{\R}{\mathbb R}
\newcommand{\C}{\mathbb C}
\newcommand{\N}{\mathbb N}
\newcommand{\D}{\mathbb D}
\newcommand{\Bd}{\mathbb B}
\newcommand{\Sph}{\mathbb S^{d-1}}
\newcommand{\eps}{\varepsilon}
\newcommand{\usc}{u^{\mathrm{sc}}}
\newcommand{\Pcal}{\mathcal P}
\newcommand{\Fcal}{\mathcal F}
\newcommand{\Ycal}{\mathcal Y}
\newcommand{\Xcal}{\mathcal X}
\newcommand{\Tcal}{\mathcal T}
\newcommand{\cI}{\mathcal I}
\newcommand{\id}{\mathrm{id}}
\newcommand{\Id}{\mathrm{Id}}
\newcommand{\Ran}{\operatorname{Ran}}
\newcommand{\ir}{\mathrm{i}}
\newcommand{\dr}{\mathrm{d}}
\newcommand{\sj}{\mathcal J}
\newcommand{\be}{\mathbf e}
\newcommand{\bb}{\mathbf b}
\newcommand{\so}{\mathfrak{so}}
\newcommand{\Dih}{\mathsf D}
\newcommand{\av}[1]{\left\langle #1\right\rangle}
\DeclareMathOperator{\tr}{tr}
\DeclareMathOperator{\spanop}{span}
\DeclareMathOperator{\Hess}{Hess}
\renewcommand{\tilde}{\widetilde}
\allowdisplaybreaks[2]
\newcommand{\asize}{\footnotesize}
\title{Families of non-spherical non-scattering domains in every dimension}
\author{Fioralba Cakoni\\%
\asize Department of Mathematics, Rutgers University\\%
\asize Piscataway, NJ 08854-8019, USA\\%
\asize \url{https://sites.math.rutgers.edu/~fc292/}\\%
\asize \href{mailto:fc292@math.rutgers.edu}{\nolinkurl{fc292@math.rutgers.edu}}
\and
Matthew J. Colbrook\\%
\asize DAMTP, University of Cambridge\\%
\asize Cambridge CB3 0WA, U. K.\\%
\asize  \url{https://www.damtp.cam.ac.uk/user/mjc249/home.html}\\%
\asize \href{mailto:m.colbrook@damtp.cam.ac.uk}{\nolinkurl{m.colbrook@damtp.cam.ac.uk}}
\and
Michael Levitin\\
\asize Department of Mathematics and Statistics, University of Reading\\%
\asize Pepper Lane, Whiteknights, Reading RG6 6AX, U. K.\\%
\asize  \url{https://michaellevitin.net}\\%
\asize \href{mailto:M.Levitin@reading.ac.uk}{\nolinkurl{M.Levitin@reading.ac.uk}}
\and
George Stepaniants\\%
\asize DAMTP, University of Cambridge\\%
\asize Cambridge CB3 0WA, U. K.\\%
\asize \url{https://georgestepaniants.com/}\\%
\asize \href{mailto:gs852@cam.ac.uk}{\nolinkurl{gs852@cam.ac.uk}}}
\date{\footnotesize 27 December 2026}
\begin{document}
\maketitle
\thispagestyle{empty}
\begin{abstract}
In dimensions two and higher, we construct non-scattering domains with
constant refractive index by perturbing any Schiffer domain whose associated
Dirichlet eigenspace is spanned by the derivatives of the Schiffer solution
along infinitesimal rigid motions. For any sufficiently large prescribed
squared refractive index, we obtain such a domain near each critical
sphere of a given radial Herglotz wave. In particular, perturbing a ball
yields infinitely many pairwise non-congruent, strictly convex domains with
pairwise disjoint closures. Any finite union of these domains is also
non-scattering for the same incident wave. In the plane, perturbing the
tenfold-symmetric Schiffer domain of Colbrook and Stepaniants yields an
analogous family of non-convex domains. We further extend the bifurcation
result of Cakoni and Levitin to higher dimensions and new symmetry classes.
Computer-assisted estimates for the planar family, with the accompanying
verification code, are given in the Supplement.
\end{abstract}

\begin{center}
{\footnotesize\noindent

\textbf{MSC (2020):} Primary 35R35. Secondary 35P25, 35N25, 35B32.\\
\textbf{Keywords:} non-scattering, free boundary, overdetermined problems, Schiffer conjecture, transmission eigenvalues.}
\end{center}

{\footnotesize\tableofcontents}

%%%%%%%%%%%%%%%%%%%%%%%%%%%%%%%%%%%%%%%%%%%%%%%%%%%%%%%%%%%%%%%%
\section{Introduction}\label{sec:intro}
\subsection{Statement of the problem}\label{sec:statement}
We consider the scattering of time-harmonic waves by a homogeneous penetrable
medium occupying a bounded domain $\Omega\subset\R^d$, $d\ge2$. We assume
that $\R^d\setminus\overline{\Omega}$ is connected. In $\Omega$, the square
of the refractive index is a positive constant $\sigma\ne1$. We normalise
the exterior refractive index to one. If $k>0$ is the exterior wave number,
then the interior wave number is
\begin{equation}\label{eq:kappa}
\kappa:=k\sqrt\sigma.
\end{equation}
Let $v$ be a non-zero entire incident field satisfying
\begin{equation}\label{eq:incident-equation}
(\Delta+k^2)v=0\qquad\text{in }\R^d.
\end{equation}
For the transmission conditions below we assume that $\Omega$ is Lipschitz.
The interior total field $u$ and the exterior scattered field $\usc$ satisfy
\begin{equation}\label{eq:scattering}
\begin{cases}
(\Delta+k^2\sigma)u=0&\text{in }\Omega,\\
(\Delta+k^2)\usc=0&\text{in }\R^d\setminus\overline\Omega,\\
u=v+\usc&\text{on }\partial\Omega,\\
\partial_\nu u=\partial_\nu v+\partial_\nu \usc
&\text{on }\partial\Omega,\\
\displaystyle\lim_{r\to\infty}r^{(d-1)/2}
\left(\partial_r \usc-\ir k\,\usc\right)=0,
\end{cases}
\end{equation}
where $\nu$ is the outward unit normal to $\partial\Omega$ and $r=|x|$. The
Sommerfeld radiation condition in the last line holds uniformly in
$x/|x|\in\Sph$. This problem has a unique solution
\cite[Chapter~8]{ColtonKress2019}.

We say that $\Omega$ with coefficient $\sigma$ is \emph{non-scattering for
$v$}  if $\usc\equiv0$ in the exterior of $\Omega$. The corresponding $k$ is called a non-scattering wave number. By
uniqueness and for smooth $\Omega$, this holds if and only if there exists $u\in H^2(\Omega)$ such
that
\begin{equation}\label{eq:physical}
\begin{cases}
(\Delta+k^2\sigma)u=0&\text{in }\Omega,\\
u=v&\text{on }\partial\Omega,\\
\partial_\nu u=\partial_\nu v&\text{on }\partial\Omega.
\end{cases}
\end{equation}
With $w:=u-v$, problem \eqref{eq:physical} is equivalent to the free-boundary
problem
\begin{equation}\label{eq:nonscat}
\begin{cases}
(\Delta+\kappa^2)w=(k^2-\kappa^2)v&\text{in }\Omega,\\
w=0&\text{on }\partial\Omega,\\
\partial_\nu w=0&\text{on }\partial\Omega,
\end{cases}
\end{equation}
for $w\in H^2(\Omega)$.  For
background on non-scattering and its relation to transmission eigenvalues,
see \cite{CL,CakoniColtonHaddar2023} and the references therein.

\begin{remark}\label{rem:scaling}
Problem \eqref{eq:nonscat} is invariant under dilations. For every $c>0$,
the domain $\Omega$ with the coefficient $\sigma$ is non-scattering for $v$
at the wave number $k$ if and only if $c\,\Omega$ with the coefficient
$\sigma$ is non-scattering for $v(\,\cdot\,/c)$ at the wave number $k/c$.
Thus a dilation of the domain leaves $\sigma$ unchanged and rescales both
wave numbers by the same factor $1/c$. As in \cite{CL}, we retain both $k$
and $\kappa$ as parameters and use this invariance to normalise the
domain.
\end{remark}

Throughout the paper, we take the incident field to be the spherical
average of plane waves of wave number $k$,
\begin{equation}\label{eq:incident}
v_k(x):=\frac1{|\Sph|}\int_{\Sph}e^{\ir k\,x\cdot\theta}\,\dr S(\theta)
=\sj_0(k|x|),
\qquad
\sj_0(t):=\Gamma\left(\tfrac d2\right)\left(\tfrac 2t\right)^{d/2-1}
J_{d/2-1}(t),
\end{equation}
so that $v_k$ is the unique radial solution of \eqref{eq:incident-equation}
regular at the origin with $v_k(0)=1$. It is the Herglotz wave function with
density $1$ with respect to the normalised surface measure
$\dr S/|\Sph|$. For $d=2$, it is
$J_0(k|x|)$ considered in \cite{CL}. For $d=3$, it is $\sin(k|x|)/(k|x|)$.
The dilation in Remark~\ref{rem:scaling} maps $v_k$ to $v_{k/c}$. Apart from the
origin, the critical points of $v_k$ form the \emph{critical spheres}
$\{|x|=a_n/k\}$, $n\in\N$, where
\begin{equation}\label{eq:critical-radii}
0<a_1<a_2<\cdots
\end{equation}
are the positive zeros of $\sj_0'$, or equivalently of $J_{d/2}$, as shown in
Lemma~\ref{lem:bessel}.

Consider first a ball centred at the origin. By Remark~\ref{rem:scaling} it
suffices to take the unit ball, and by rotational averaging it suffices to
consider radial interior fields. With $\kappa=k\sqrt\sigma$ as in
\eqref{eq:kappa}, matching the Cauchy data of $v_k$ is then equivalent to
\[
\kappa\,\sj_0'(\kappa)\sj_0(k)-k\,\sj_0(\kappa)\sj_0'(k)=0 .
\]
For fixed $\sigma\ne1$ the positive roots $k$ form a discrete sequence
tending to $+\infty$. Indeed, the left-hand side is analytic in $k$ and
equals $(1-\sigma)k^2/d+O(k^4)$ near zero. Common zeros of $\sj_0(k)$ and
$\sj_0(k\sqrt\sigma)$ are roots. If there are only finitely many common
zeros, use the fact that $\sj_0(bk)$ has $bT/\pi+O(1)$ positive zeros
in $(0,T]$ as $T\to\infty$ for fixed $b>0$ \cite{Watson}.
Thus infinitely many consecutive pairs of zeros of the factor with
the larger frequency enclose no zero of the other factor and have
no common zero as an endpoint. Since the zeros are simple, the
left-hand side changes sign between the two endpoints of each such
interval.

In the plane, Cakoni and Levitin \cite[Corollary~1.5]{CL} constructed
strictly convex, non-circular non-scattering domains centred at the
origin. Their construction covers every coefficient $\sigma$ in an interval
$(\sigma_*,\sigma_*+\delta)$, with $\sigma_*\approx5.2996$ and $\delta>0$,
and, by Remark~\ref{rem:scaling}, every wave number $k>0$ of the incident
wave $v_k$.

\subsection{Main results}
We ask the
following question.
\begin{quote}
\emph{How many pairwise non-congruent non-spherical homogeneous domains with the same
prescribed coefficient $\sigma$ can be non-scattering for the same incident
wave $v_k$?}
\end{quote}
Two domains are congruent if one is the image of the other under an isometry
of $\R^d$, which may reverse orientation. By Remark~\ref{rem:scaling}, the answer
is independent of $k$. We show that for all sufficiently large $\sigma$ there
are infinitely many such domains.

\begin{theorem}\label{thm:main}
For each $d\ge2$, there exist constants $\sigma_0(d)>1$ and $C_d>0$ such
that, for every $\sigma>\sigma_0(d)$, $k>0$ and $\be\in\Sph$, there are
domains $\Omega_n\subset\R^d$, $n\in\N$, with the following properties.
\begin{itemize}
\item For every $n$, the domain $\Omega_n$ with constant coefficient $\sigma$
is non-scattering for $v_k$. It lies in the ball of radius
$C_d/(k\sqrt\sigma)$ centred at the point $(a_n/k)\,\be$ on the $n$th
critical sphere.
\item The closures $\overline{\Omega_n}$ are pairwise disjoint, and the
domains $\Omega_n$ are pairwise non-congruent.
\item Every $\Omega_n$ is strictly convex and has a real-analytic boundary with
positive principal curvatures. The isometries of $\R^d$ preserving $\Omega_n$ are precisely the orthogonal
transformations that fix $\be$. In particular, $\Omega_n$ has no centre of symmetry and is neither a ball nor an ellipsoid.
\end{itemize}
\end{theorem}

Since $v_k$ is radial, every rotation of $\Omega_n$ about the origin is also
non-scattering for $v_k$. Moreover, the interior fields $u_n$ in
\eqref{eq:physical} all match the same exterior field $v_k$ on their
respective boundaries. Let $\mathcal N\subset\N$ be finite and non-empty.
Since the domains $\Omega_n$ are convex and have pairwise disjoint closures,
the exterior of $\bigcup_{n\in\mathcal N}\Omega_n$ is connected. The
function equal to $u_n$ in $\Omega_n$ for each $n\in\mathcal N$, together
with $\usc\equiv0$, then solves \eqref{eq:scattering} with $\Omega$ replaced
by this union. We therefore obtain
\begin{corollary}\label{cor:unions}
Let $\sigma$, $k$ and $\Omega_n$, $n\in\N$, be as in Theorem~\ref{thm:main}.
For every finite non-empty set $\mathcal N\subset\N$, the medium with
constant coefficient $\sigma$ occupying $\bigcup_{n\in\mathcal N}\Omega_n$ is
non-scattering for~$v_k$.
\end{corollary}

The planar Schiffer domain of \cite{ColbrookStepaniants2026} yields a second
family, consisting of non-convex domains.

\begin{theorem}\label{thm:two-planar}
Let $d=2$ and let $\be_1,\be_2$ be distinct unit vectors in $\R^2$. There
exist $\sigma_0>1$ and $C>0$ such that, for every $\sigma>\sigma_0$ and
$k>0$, there are domains $\Omega_n^{(j)}\subset\R^2$, $n\in\N$, $j=1,2$, with
the following properties.
\begin{itemize}
\item Each domain $\Omega_n^{(j)}$ with constant coefficient $\sigma$ is
non-scattering for $v_k(x)=J_0(k|x|)$. It has a real-analytic boundary and no
centre of symmetry, and lies in the disk of radius $C/(k\sqrt\sigma)$ centred
at $(a_n/k)\,\be_j$.
\item The closures of these domains are pairwise disjoint, and the domains
are pairwise non-congruent.
\item The domains $\Omega_n^{(1)}$ are strictly convex with positive boundary
curvature, and the domains $\Omega_n^{(2)}$ are non-convex.
\end{itemize}
As $\sigma\to\infty$, the closures of the translated and rescaled domains
$k\sqrt\sigma\left(\Omega_n^{(j)}-(a_n/k)\,\be_j\right)$ converge in the
Hausdorff metric, up to rotation and uniformly in $n$ and $k$, to the closed
disk of radius $a_1$ centred at the origin for $j=1$ and to the closure of
the tenfold-symmetric Schiffer domain of \cite{ColbrookStepaniants2026},
normalised by $\mu=1$ in \eqref{eq:schiffer}, for $j=2$. In both cases
the Hausdorff distance to the limit is $O(\sigma^{-1})$, uniformly in $n$
and $k$.
\end{theorem}

\begin{remark}\label{rem:thresholds}
For the second family, Theorem~\ref{thm:concrete-offcentre} gives an explicit
range of admissible coefficients. For every $\sigma\ge10^{22}$, the domains
$\Omega_n^{(2)}$ exist and have all the properties stated for this family,
including pairwise disjointness of their closures. Disjointness from the
first family may require a larger threshold, depending on $|\be_1-\be_2|$.
Both the bound $10^{22}$ and the identification of the Dirichlet eigenspace
on which it rests were obtained with computer assistance. We make no attempt
to optimise the bound.
\end{remark}

\begin{figure}[htb]
\centering
$\vcenter{\hbox{\includegraphics[width=.36\linewidth]{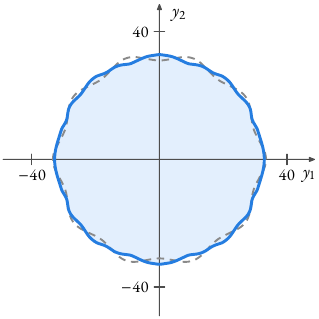}}}$\hfil
$\vcenter{\hbox{\includegraphics[width=.54\linewidth]{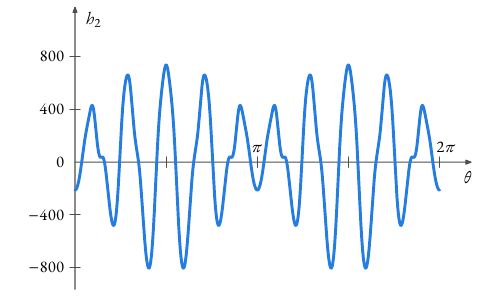}}}$
\caption{The second family in Theorem~\ref{thm:two-planar}. Left: the
boundary of the tenfold-symmetric Schiffer domain $D$ of
\cite{ColbrookStepaniants2026} (dashed) and the curve
$\{y+k^2h_2(y)\,\nu(y):y\in\partial D\}$ (solid), where $h=k^2h_2+O(k^3)$
is the normal displacement in Theorem~\ref{thm:concrete-offcentre}; see
\S\ref{sec6.3}. The symmetry axis $\bb_*$ points to the right, and the
centre of the incident wave lies far to the left. To make the difference
visible, we use $k=\sigma^{-1/2}=0.05$, outside the range
$\sigma\ge10^{22}$ of the theorem, in which the curves are visually
indistinguishable. Right: $h_2$ as a function of the polar angle $\theta$
of $y\in\partial D$, measured from $\bb_*$. Its values range from $-804$
to $737$.}
\label{fig:tenfold}
\end{figure}

Our last theorem extends the bifurcation result of \cite{CL} to all
dimensions $d\ge2$ and to other symmetry classes. In contrast to
Theorems~\ref{thm:main} and~\ref{thm:two-planar}, the domains have their
centroids at the origin, and $\sigma$ is close to a finite value $\sigma_*$. Throughout the paper, we fix a H\"older exponent $\alpha\in(0,1)$. 

\begin{theorem}\label{thm:finite-overview}
Let $d\ge2$ and $m\in\{2,3,4\}$. There exist $\eps_0>0$, constants
$0<k_*<\kappa_*$ and real-analytic families of positive wave numbers
$k_\eps,\kappa_\eps$ and domains $\Omega_\eps$, defined for $|\eps|<\eps_0$,
with $k_0=k_*$, $\kappa_0=\kappa_*$ and
\[
\Omega_\eps=\left\{r\omega:\ \omega\in\Sph,\ 0\le r<\rho_\eps(\omega)\right\},
\qquad
\rho_\eps=1+\eps Y+O_{C^{4,\alpha}(\Sph)}(\eps^2),
\qquad \av{\rho_\eps}=1,
\]
where $Y$ is a non-zero spherical harmonic of degree $m$ and $\av{\cdot}$
denotes the mean over $\Sph$. These families have the following properties.
\begin{itemize}
\item The domain $\Omega_\eps$ with constant coefficient
$\sigma_\eps=\kappa_\eps^2/k_\eps^2>1$ is non-scattering for the incident
wave $v_{k_\eps}$. The exterior and interior wave numbers are $k_\eps$ and
$\kappa_\eps$, respectively.
\item For $\eps\ne0$, the domain $\Omega_\eps$ is strictly convex, has a
real-analytic boundary with positive principal curvatures, and is neither a
ball nor an ellipsoid.
\item For $m=2$, the domains are invariant under the subgroup
$O(1)\times O(d-1)$ of $O(d)$ consisting of the block diagonal matrices
$\operatorname{diag}(\eta,Q)$ with $\eta=\pm1$ and $Q\in O(d-1)$. For
$m=3$, they have the symmetries of a regular simplex and, when $\eps\ne0$,
no centre of symmetry. For $m=4$, they have the symmetries of a hypercube.
\item For $m\in\{2,4\}$ and $d\ge3$, the values $\sigma_\eps$,
$0<|\eps|<\eps_0$, cover a punctured neighbourhood of
$\sigma_*=\kappa_*^2/k_*^2$. For $m\in\{2,4\}$ and $d=2$, they cover an
interval $(\sigma_*,\sigma_*+\delta)$, $\delta>0$.
\end{itemize}
For $d=m=2$, this family coincides locally with the one constructed
in \cite{CL}, whose members are symmetric with respect to both coordinate axes.
\end{theorem}

In \S\ref{sec:center} we specify $\kappa_*$ and $k_*$, derive expansions for
$\rho_\eps$ and $\sigma_\eps$, and explain the role of the symmetry classes.
As in \cite{CL}, we bifurcate from a ball centred at the origin for which
$\kappa_*^2$ is a Dirichlet eigenvalue. We replace the conformal maps used in
\cite{CL} by diffeomorphisms with harmonic inverses. This approach works in
every dimension. In place of the two reflection symmetries, we impose
invariance under a group chosen so that the invariant subspace of the
resonant eigenspace is one-dimensional.

\begin{figure}[htb]
\centering
$\vcenter{\hbox{\includegraphics[width=.36\linewidth]{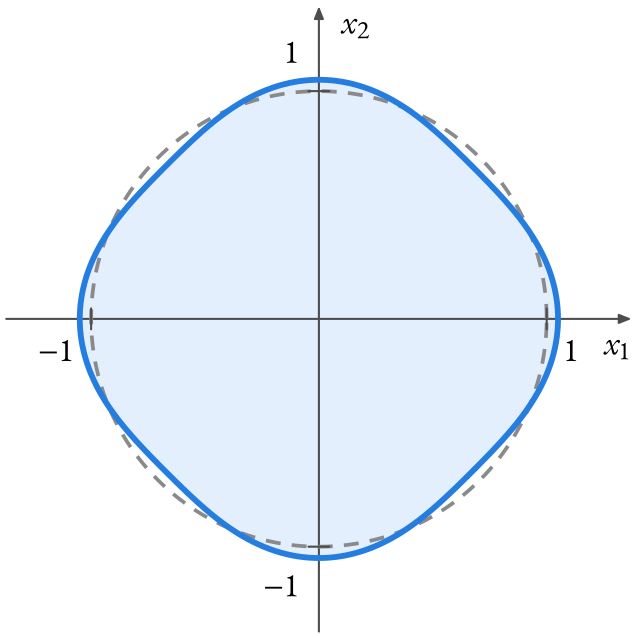}}}$\hfil
$\vcenter{\hbox{\includegraphics[width=.54\linewidth]{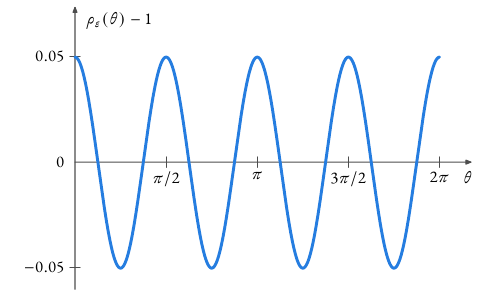}}}$
\caption{The family in Theorem~\ref{thm:finite-overview} for $d=2$ and $m=4$,
with $\rho_\eps(\theta)=1+\eps\cos4\theta+O(\eps^2)$ and $\eps=0.05$. The
left panel shows the boundary $r=\rho_\eps(\theta)$ of $\Omega_\eps$ (solid)
and the unit circle (dashed). The right panel shows $\rho_\eps(\theta)-1$ for
$0\le\theta\le 2\pi$. Here $\sigma_\eps\approx15.037$ and $\sigma_*\approx14.881$.}
\label{fig:planar-m4}
\end{figure}

\begin{figure}[htb]
\centering
\includegraphics[width=.4\linewidth]{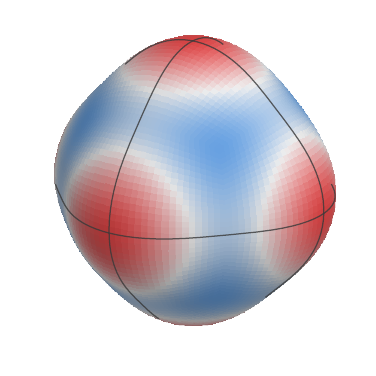}\hfil
\includegraphics[width=.4\linewidth]{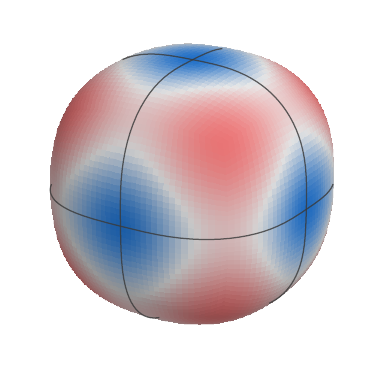}
\caption{The surfaces $r=\rho_\eps(\omega)$ in
Theorem~\ref{thm:finite-overview} for $d=3$, $m=4$ and
$Y(\omega)=\omega_1^4+\omega_2^4+\omega_3^4-\tfrac{3}{5}$, with $\eps=0.2$
(left) and $\eps=-0.2$ (right). The colours show $\rho_\eps-1$ on a common
scale from blue (negative) through grey (zero) to red (positive). The values
range from $-0.052$ to $0.078$ on the left and from $-0.080$ to $0.057$ on
the right. The curves show the intersections with the coordinate planes. Here
$\sigma_\eps\approx 12.547$ on the left, $\sigma_\eps\approx 10.793$ on the
right and $\sigma_*\approx 11.378$.}
\label{fig:cubes}
\end{figure}

\begin{figure}[htb]
\centering
$\vcenter{\hbox{\includegraphics[width=.4\linewidth]{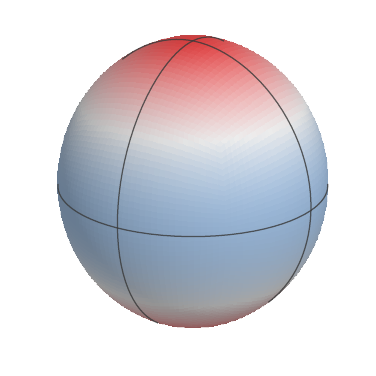}}}$\hfil
$\vcenter{\hbox{\includegraphics[width=.5\linewidth]{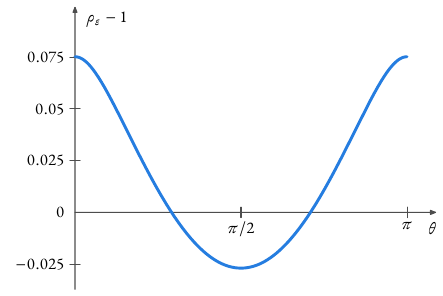}}}$
\caption{Case (a) for $d=3$ and $\eps=0.06$, computed numerically from
\eqref{eq:radial-moments}. The left panel shows the surface
$r=\rho_\eps(\omega)$ with the symmetry axis vertical. The colours
represent $\rho_\eps-1$, as in Figure~\ref{fig:cubes}. The right panel
shows $\rho_\eps-1$ as a function of the angle $\theta$ from the axis.
The numerical minimum
and maximum are approximately $-0.02695$ and $0.07525$, respectively.
The largest absolute difference between $\rho_\eps$ and its
second-order approximation in \eqref{eq:quad-radius} occurs at the poles
and is approximately $0.00662$. Here $\sigma_\eps\approx4.0721$ and
$\sigma_*\approx4.0482$.}
\label{fig:quad}
\end{figure}

Figures~\ref{fig:planar-m4} and~\ref{fig:cubes} show examples with $m=4$, and
Figure~\ref{fig:quad} in \S\ref{sec:coefficients} shows an example with $m=2$. The domains shown in
these figures were computed numerically using \eqref{eq:radial-moments}.
The computations indicate that all the displayed domains are strictly convex.

\subsection{Schiffer domains and the continuation argument}
The Schiffer problem provides a common starting point for the proofs
of Theorems~\ref{thm:main} and~\ref{thm:two-planar}. A bounded domain $D\subset\R^d$ is a \emph{Schiffer domain} if there exist
$\mu>0$ and a function $\phi$ such that
\begin{equation}\label{eq:schiffer}
\begin{cases}
\Delta \phi +\mu \phi=0&\text{in }D,\\
\phi=1&\text{on }\partial D,\\
\partial_\nu \phi=0&\text{on }\partial D.
\end{cases}
\end{equation}
We call $(D,\phi,\mu)$ a \emph{Schiffer solution}. Balls are Schiffer
domains. The planar Schiffer conjecture asserted that disks were the only
bounded, simply connected Schiffer domains with smooth boundaries. It was
recently disproved in \cite{CaoLaboraDeDiosPont2026,ColbrookStepaniants2026}; see also \cite{Guo2026}, and, in any dimension, \cite{ColbrookStepaniants2026b}. As observed in \cite[Remark~1.1]{CL}, if we regard
$k$ and $\kappa$ as independent parameters, setting $w=\phi-1$ identifies
\eqref{eq:schiffer} with \eqref{eq:nonscat} for the constant incident field
$v\equiv1$, exterior wave number $k=0$ and interior wave number
$\kappa=\sqrt\mu$. In Theorems~\ref{thm:main} and~\ref{thm:two-planar} we use
this observation to continue the solution to positive values of $k$.

We fix a Schiffer solution $(D,\phi,\mu)$ and, as in \S\ref{sec:results}, assume
that $D$ has a connected exterior and a real-analytic boundary, and we place
its centroid at the origin. For fixed $\kappa=\sqrt\mu$ and small $k>0$, the
coefficient
\[
\sigma=\frac{\mu}{k^2}
\]
is large. We seek a domain of the form
\[
\Omega=x_0+RD'
\]
that is non-scattering for $v_k$, where $x_0\in\R^d$, $v_k(x_0)\ne0$, $R$ belongs to the special orthogonal group $SO(d)$, and $D'$ is a small deformation of $D$. In the coordinates $x=x_0+Ry$,
we normalise the incident field by setting $V(y)=v_k(x_0+Ry)/v_k(x_0)$.
Writing $w(y)=u(x_0+Ry)/v_k(x_0)-V(y)$, we obtain the normalised form of
\eqref{eq:nonscat},
\begin{equation}\label{eq:clamped-intro}
\begin{cases}
(\Delta+\mu)w=(k^2-\mu)V&\text{in }D',\\
w=\partial_\nu w=0&\text{on }\partial D'.
\end{cases}
\end{equation}
At $k=0$, we have $V\equiv1$, so $D'=D$ and $w=\phi-1$ solve
\eqref{eq:clamped-intro}. The linearisation of \eqref{eq:clamped-intro} at
this solution is not invertible. The obstruction to solvability comes from
the Dirichlet eigenspace $E_\mu$ of $D$ at $\mu$. This space is non-trivial
because it contains the derivatives of $\phi$ along infinitesimal rigid
motions. Our \emph{non-degeneracy condition} is that these derivatives span
the eigenspace,
\begin{equation}\tag{ND}\label{eq:ND}
E_\mu=\left\{(c+My)\cdot\nabla\phi:\ c\in\R^d,\ M\in\mathfrak{so}(d)\right\},
\end{equation}
where $\mathfrak{so}(d)$ is the space of real skew-symmetric $d\times d$
matrices. We also use the analogue of \eqref{eq:ND} in a symmetry class. In
either case, a Lyapunov--Schmidt reduction leaves one equation for each
independent mode generated by an infinitesimal rigid motion. We use the
translation $x_0$ and the rotation $R$ to solve these equations. To leading
order, the translation equations require $x_0$ to be a critical point of
$v_k$. For $k>0$, the Hessian of $v_k$ is non-degenerate at the origin. On a critical
sphere $|x_0|=a_n/k$, it has rank one and determines only the radial
displacement of $x_0$.

We handle the remaining equations in two ways. For the ball and the tenfold
planar Schiffer domain, restricting to a suitable symmetry class leaves only
the radial translation mode. Alternatively, under \eqref{eq:ND}, rotational
invariance of $v_k$ allows us to eliminate the equations for translations
tangent to the sphere. We then determine the orientation $R$ by maximising a
finite-dimensional action. Treating $\tau=1/a_n$ as a parameter in the
compact interval $[0,1/a_1]$ gives estimates uniform in $n$ and allows us to
prescribe a single coefficient $\sigma$ for all the domains.

Since the resulting domains are small perturbations of congruent copies of
$D$, their pairwise non-congruence requires proof. For sufficiently small
$k>0$, we bound the number of domains in each congruence class by the
multiplicity of $\mu$ as an eigenvalue of the clamped buckling problem on
$D$. This proves pairwise non-congruence when the eigenvalue is simple, as it
is for the ball in our construction. For the ball, the same count shows
that the only isometries preserving each domain are the orthogonal
transformations fixing $\be$. For the tenfold planar domain, we use
the modulus of a moment of angular order three. By \eqref{eq:M3-expansion},
this congruence invariant is of order $k^3\tau$ uniformly for
$0<\tau\le1/a_1$. For each sufficiently small $k>0$, it vanishes at
$\tau=0$ and is strictly increasing in $\tau$ on $[0,1/a_1]$.

\begin{remark}\label{rem:other-schiffer}
The continuation results of \S\ref{sec:results} apply in every dimension to
any Schiffer solution satisfying \eqref{eq:ND}. For all sufficiently large
$\sigma$, each such solution yields a family of non-scattering domains near
the critical spheres. Other candidates include the strictly convex Schiffer
domains of \cite{ColbrookStepaniants2026b} in the plane and in
higher dimensions, and the
planar domains of \cite{CaoLaboraDeDiosPont2026}. We have not verified
\eqref{eq:ND} for these domains.
\end{remark}

\subsection{Related work}

A smooth, bounded, simply connected planar domain fails to have the Pompeiu
property if and only if \eqref{eq:schiffer} has a solution for some $\mu>0$
\cite{BST,Williams}. Examples of non-circular planar Schiffer domains constructed in \cite{ColbrookStepaniants2026, CaoLaboraDeDiosPont2026} exploit a perturbation argument from the disk; see also the joint website \href{https://pompeiu-schiffer.org}{pompeiu-schiffer.org} for visualisation.
Hovsepyan and Vogelius \cite[\S7]{HV1} discuss the relation between the
Schiffer problem and non-scattering of a constant field. They ask whether a
bounded, simply connected, non-circular planar domain with constant
non-trivial contrast can be non-scattering. The domains in \cite{CL} answer
this question affirmatively. Theorem~\ref{thm:two-planar} gives infinitely
many pairwise non-congruent examples for the same prescribed coefficient and
incident wave.

For a homogeneous Lipschitz inclusion, the boundary is real analytic near
every point where a non-scattering incident field does not vanish
\cite{CV,SS}. For a planar inclusion with non-zero constant contrast,
Salo and Shahgholian \cite[Theorem~1.2]{SaSh} show that a boundary point
at which the boundary fails to be $C^1$ forces scattering of every
non-trivial incident wave, even if the wave vanishes there. Their result
applies when the inclusion is convex or is simply connected with piecewise
$C^1$ boundary. For a prescribed
real-analytic domain, Salo and Shahgholian \cite{SS} construct a non-constant,
sign-changing contrast that admits a non-scattering incident wave under a
non-resonance condition. Kow et al.~\cite{KLSS} use quadrature
domains for the Helmholtz equation to construct non-scattering media with
inward cusps. For a fixed Herglotz density, the set of non-scattering wave
numbers is finite for certain classes of perturbed disks
\cite{VX25,Xiao2026}. In \cite{DEP}, small perturbations of a ball are placed
near non-degenerate critical points of the Dirichlet datum. In that
overdetermined problem, the multiplier of the Neumann datum is also unknown.

\medskip
The paper is organised as follows. In \S\ref{sec:setting} we write the
non-scattering problem in coordinates attached to the domain and transfer it
to a fixed reference domain. We then derive the linearisation of this formulation, which replaces
the conformal approach of \cite[\S2.2]{CL}. In \S\ref{sec:center} we prove
Theorem~\ref{thm:finite-overview}. In \S\ref{sec:results} we prove the
continuation theorems for Schiffer domains and analyse the incident wave near
a critical sphere, uniformly in the reciprocal rescaled radius $\tau=1/a_n$. In
\S\ref{sec:noncongruence} we study congruence and prove
Theorem~\ref{thm:main} by applying the continuation results to the ball. In
\S\ref{sec:concrete-offcentre} we treat the tenfold planar Schiffer domain
and prove Theorem~\ref{thm:two-planar}. The properties of the radial modes are
collected in Appendix~\ref{sec:modes}. The computer-assisted estimates used
in \S\ref{sec:concrete-offcentre} are stated in
Appendix~\ref{sec:planar-certificates} and proved in the
Supplement~\cite{Supp}.

%%%%%%%%%%%%%%%%%%%%%%%%%%%%%%%%%%%%%%%%%%%%%%%%%%%%%%%%%%%%%%%%
\section{Preliminaries}\label{sec:setting}
We express the non-scattering problem in coordinates attached to the domain
in \S\ref{non-scat} and transfer it to a fixed reference domain in
\S\S\ref{sec:fixed}--\ref{sec:geometry}. The radial modes $\sj_\ell$, their
zeros $t_\ell$ and $a_n$, and the properties we use are collected in
Appendix~\ref{sec:modes}.

%%%%%%%%%%%%%%%%%%%%%%%%%%
\subsection{The non-scattering problem in the coordinates of the body}\label{non-scat}
We formulate the non-scattering problem in the coordinates of the domain. To this end, fix $k>0$, $x_0\in\R^d$ with $v_k(x_0)\ne0$, and $R\in SO(d)$.
Let $D'\subset\R^d$ be a bounded domain. For
\begin{equation}\label{eq:placement}
\Omega=x_0+RD'
\end{equation}
we introduce the coordinates $y=R^\top(x-x_0)$, so that $x=x_0+Ry$.
We refer to $D'$ as the \emph{body} and to $y$ as the coordinates of
the body. We define the \emph{normalised incident field} on $\R^d$ by
\begin{equation}\label{eq:V}
V(y):=\frac{v_k(x_0+Ry)}{v_k(x_0)},\qquad (\Delta+k^2)V=0,\qquad V(0)=1.
\end{equation}
For $u\in H^2(\Omega)$, set $w(y):=u(x_0+Ry)/v_k(x_0)-V(y)$ in $D'$.
Whenever the boundary traces are well defined, as they are for Lipschitz
domains, $u$ satisfies \eqref{eq:physical} with $v=v_k$ if and only if
$w$ satisfies
\begin{equation}\label{eq:clamped}
\begin{cases}
(\Delta+\kappa^2)w=(k^2-\kappa^2)V&\text{in }D',\\
w=0&\text{on }\partial D',\\
\partial_\nu w=0&\text{on }\partial D',
\end{cases}
\qquad\qquad \kappa=k\sqrt\sigma,
\end{equation}
where $\nu$ is the outward unit normal to $\partial D'$. This is
\eqref{eq:nonscat} in the coordinates of the body, with the incident
field normalised at $x_0$. See also \cite[(1.11)]{CL}. For $x_0=0$ and
$R=\Id$, we have $D'=\Omega$ and $V=v_k$. In what follows, we regard $k$ and $\kappa$ as independent
parameters. In particular, this allows us to consider the
limiting problem at $k=0$ with $\kappa>0$ fixed.
For $k>0$, the coefficient $\sigma$ is recovered from
$\sigma=\kappa^2/k^2$.

Since $v_k(x)=v_1(kx)$, Taylor expansion of $v_1$ at $kx_0$ gives
\begin{equation}\label{eq:V-expansion}
V(y)=1+k\,\mathsf g\cdot y+\tfrac12k^2\,y^\top\mathsf H\, y+O(k^3),
\qquad
\mathsf g:=\frac{R^\top\nabla v_k(x_0)}{k\,v_k(x_0)},\quad
\mathsf H:=\frac{R^\top\Hess v_k(x_0)\,R}{k^2\,v_k(x_0)},
\end{equation}
as $k\to0$. The remainder is uniform for $y$ in bounded sets and
$R\in SO(d)$, provided that $kx_0$ stays in a fixed compact subset of
$\{z\in\R^d:\sj_0(|z|)\ne0\}$. Under this assumption, $\mathsf g$ and
$\mathsf H$ are uniformly bounded. The uniformity of the expansion with respect to the index
of the critical sphere will be addressed separately in \S\ref{sec:profile}, Lemma~\ref{lem:profile}(iii).
 
The next lemma extends the necessary condition in \cite[Lemma~3.2]{CL}
to arbitrary dimensions and general Helmholtz test functions.

\begin{lemma}\label{lem:moments}
Let $D'$ be a bounded $C^2$ domain and suppose that $k^2\ne\kappa^2$.
If $w\in H^2(D')$ satisfies \eqref{eq:clamped}, then
\begin{equation}\label{eq:greens}
\int_{D'} V\varphi\,\dr y=0
\end{equation}
for every solution $\varphi$ of $(\Delta+\kappa^2)\varphi=0$ in a
neighbourhood of $\overline{D'}$.
\end{lemma}

\begin{proof}
Since $w$ has zero Cauchy data, Green's second identity gives
\[
(k^2-\kappa^2)\int_{D'} V\varphi\,\dr y
=\int_{D'}\left(\varphi\Delta w-w\Delta\varphi\right)\,\dr y=0.
\]
Since $k^2\ne\kappa^2$, \eqref{eq:greens} follows.
\end{proof}

\subsection{Harmonic coordinates}\label{sec:fixed}

In \cite{CL}, a conformal map transfers the free-boundary problem to
the unit disk and preserves the Laplacian up to a scalar factor.
We now transfer the problem to an arbitrary reference domain
$D\subset\R^d$. To avoid first-order terms in the transformed equation,
it suffices to use a diffeomorphism whose inverse has harmonic components.
We construct such diffeomorphisms in every dimension.

In the rest of this section, $D\subset\R^d$ is a bounded domain with
real-analytic boundary and outward unit normal $\nu$. For
$h\in C^{4,\alpha}(\partial D;\R)$ of small norm, $D_h$ denotes the domain
bounded by the normal graph
\begin{equation}\label{eq:normal-graph}
\partial D_h=\left\{y+h(y)\nu(y):\ y\in\partial D\right\}.
\end{equation}
For $D=\Bd$, the unit ball, this is the domain with polar radius $1+h$,
\begin{equation}\label{eq:Bh}
\Bd_h:=\left\{r\omega:\ \omega\in\Sph,\ 0\le r<1+h(\omega)\right\}.
\end{equation}
We write $\|\cdot\|_{j,\alpha}$ for the $C^{j,\alpha}$ norm on
$\overline D$ or $\partial D$, as appropriate. We use equivalent norms
that are invariant under orthogonal transformations preserving $D$.

\begin{lemma}\label{lem:Phi}
There exist $r_0>0$ and a real-analytic map $h\mapsto\Phi_h$ from the
ball $\{\|h\|_{4,\alpha}<r_0\}$ in $C^{4,\alpha}(\partial D;\R)$ into
$C^{4,\alpha}(\overline D;\R^d)$ with the following properties.
\begin{enumerate}[\rm(i)]
\item $\Phi_h=\id+E_h+\eta(h)$, where $E_h$ is the harmonic extension of
$h\nu$ to $D$, and $\eta(h)$ vanishes on $\partial D$ and satisfies
$\|\eta(h)\|_{4,\alpha}\le C\|h\|_{4,\alpha}^2$.
\item $\Phi_h$ is a diffeomorphism of $\overline D$ onto $\overline{D_h}$.
It maps $y\in\partial D$ to $y+h(y)\nu(y)$ and extends to a
diffeomorphism of $\R^d$.
\item With
$A_h:=\left((D\Phi_h)^\top D\Phi_h\right)^{-1}
\in C^{3,\alpha}(\overline D;\R^{d\times d})$, we have
\begin{equation}\label{eq:pullback}
A_h:\Hess(w\circ\Phi_h)=(\Delta w)\circ\Phi_h
\qquad\text{for every }w\in C^2(\overline{D_h}).
\end{equation}
Equivalently, the components of $\Phi_h^{-1}$ are harmonic in $D_h$.
\item If $\gamma\in O(d)$ and $\gamma D=D$, then
$\Phi_{h\circ\gamma^{-1}}=\gamma\circ\Phi_h\circ\gamma^{-1}$.
\end{enumerate}
\end{lemma}

Here and below, $A:B=\sum_{i,j}A_{ij}B_{ij}$ and
$D\Phi=(\partial_i\Phi_a)_{a,i}$ denotes the Jacobian matrix of $\Phi$.

\begin{proof}
(i) By the maximum principle and the Schauder estimate for the
Dirichlet problem \cite[Theorem~6.19 and Problem~6.2]{GilbargTrudinger},
$\|E_h\|_{4,\alpha}\le C\|h\|_{4,\alpha}$. For $\Phi=\id+E_h+\eta$,
where $\eta\in C^{4,\alpha}(\overline D;\R^d)$ vanishes on $\partial D$,
set $A=\left((D\Phi)^\top D\Phi\right)^{-1}$ and consider the system
\begin{equation}\label{eq:harmonic-gauge}
A:\Hess\Phi_a=0,\qquad a=1,\ldots,d.
\end{equation}
Near $(0,0)$, the left-hand side defines a real-analytic map of
$(h,\eta)$ into $C^{2,\alpha}(\overline D;\R^d)$. Its derivative with
respect to $\eta$ at $(0,0)$ is the componentwise Laplacian, an
isomorphism from the subspace of $C^{4,\alpha}(\overline D;\R^d)$
with zero trace onto $C^{2,\alpha}(\overline D;\R^d)$. The derivative
with respect to $h$ vanishes at $(0,0)$ because $\Delta E_h=0$.
The analytic implicit function theorem therefore gives a unique small
solution $\eta=\eta(h)$, real analytic in $h$, with
$\eta(0)=0$ and $D\eta(0)=0$. This yields the quadratic estimate in (i).

(ii) A bounded extension operator followed by multiplication by a
cut-off function gives a compactly supported vector field
$X\in C^{4,\alpha}(\R^d;\R^d)$ that agrees with $E_h+\eta(h)$ on
$\overline D$ and satisfies $\|DX\|_\infty<1$ for small $h$. Since
\[
|(\id+X)(x)-(\id+X)(y)|\ge(1-\|DX\|_\infty)|x-y|,
\]
$\id+X$ is injective and is a local diffeomorphism. It is proper since
it agrees with the identity outside a compact set. Its image is therefore
both open and closed in $\R^d$, so $\id+X$ is a global diffeomorphism.
It maps $\partial D$ onto the normal graph \eqref{eq:normal-graph} and
hence $D$ onto $D_h$.

(iii) Write $\Phi=\Phi_h$ and $A=A_h$. The chain rule gives
\[
A:\Hess(w\circ\Phi)
=\left(D\Phi\,A\,(D\Phi)^\top\right):\left((\Hess w)\circ\Phi\right)
+\sum_{a=1}^d\left((\partial_a w)\circ\Phi\right)\,(A:\Hess\Phi_a).
\]
Since $D\Phi\,A\,(D\Phi)^\top=\Id$, \eqref{eq:pullback} follows from
\eqref{eq:harmonic-gauge}. Taking $w$ to be any component of
$\Psi:=\Phi^{-1}$ in \eqref{eq:pullback} gives $\Delta w=0$.
Conversely, if the components of $\Psi$ are harmonic, the chain rule
applied to $w=(w\circ\Phi)\circ\Psi$ gives \eqref{eq:pullback}, since
$\left(D\Psi\,(D\Psi)^\top\right)\circ\Phi=A$.

(iv) If $\gamma D=D$, then $\nu(\gamma y)=\gamma\nu(y)$ on $\partial D$.
Thus $\gamma\circ\Phi_h\circ\gamma^{-1}$ has the boundary values
prescribed by $h\circ\gamma^{-1}$ and satisfies \eqref{eq:harmonic-gauge}
by orthogonal invariance. The asserted identity follows from local
uniqueness in (i).
\end{proof}

\subsection{The nonlinear map and its linearisation}\label{sec:lift}
Let $\mathcal O\subset\R^N$ be open. For $\lambda\in\mathcal O$ we assume
that the following data are given.
\begin{itemize}
\item The function $\lambda\mapsto\kappa_\lambda\in(0,\infty)$ is real
analytic.
\item The source $S_\lambda(y)$ is real valued and jointly real analytic
in $(y,\lambda)$ on a neighbourhood of $\overline D\times\mathcal O$.
\item The reference field $w_0(\,\cdot\,;\lambda)$ depends real
analytically on $\lambda$ with values in $C^{6,\alpha}(\overline D;\R)$
and satisfies $w_0=\partial_\nu w_0=0$ on $\partial D$.
\end{itemize}
As in \cite[(2.13)]{CL}, we separate the first-order contribution of the
change of coordinates to the pulled-back field. We set
\begin{equation}\label{eq:lift}
B_\lambda h:=\nabla w_0(\,\cdot\,;\lambda)\cdot E_h,\qquad
W:=w_0(\,\cdot\,;\lambda)+p+B_\lambda h,
\end{equation}
and take $(p,h)$ as the unknowns, where $h\in C^{4,\alpha}(\partial D;\R)$
and
\begin{equation}\label{space}
p\in\Pcal:=\left\{p\in C^{5,\alpha}(\overline D;\R):\ p|_{\partial D}=0\right\}.
\end{equation}
Only the Dirichlet condition is built into $\Pcal$. We also set
\begin{equation}\label{eq:C-lambda}
C_\lambda:=\left.\nu^\top \Hess w_0(\,\cdot\,;\lambda)\,\nu\right|_{\partial D}
\in C^{4,\alpha}(\partial D;\R).
\end{equation}

\begin{lemma}\label{lem:lift-regularity}
The operator $B_\lambda:C^{4,\alpha}(\partial D;\R)\to\Pcal$ is bounded
locally uniformly in $\lambda\in\mathcal O$, and the map
$\lambda\mapsto B_\lambda$ is real analytic in the operator norm.
Moreover,
\begin{equation}\label{eq:lift-normal}
\partial_\nu(B_\lambda h)=C_\lambda h\qquad\text{on }\partial D.
\end{equation}
\end{lemma}

\begin{proof}
Since $w_0$ and $\partial_\nu w_0$ vanish on $\partial D$, so does
$\nabla w_0$. Thus $B_\lambda h$ has zero trace. The components of $E_h$
are harmonic, so
\begin{equation}\label{eq:liftlap}
\Delta(B_\lambda h)=\nabla(\Delta w_0)\cdot E_h+2\,\Hess w_0:DE_h.
\end{equation}
The right-hand side belongs to $C^{3,\alpha}(\overline D)$. Since
$B_\lambda h$ has zero trace, the Schauder estimate
\cite[Theorem~6.19 and Problem~6.2]{GilbargTrudinger} and the bound
$\|E_h\|_{4,\alpha}\le C\|h\|_{4,\alpha}$ give
\[
\|B_\lambda h\|_{5,\alpha}
\le C\|w_0(\,\cdot\,;\lambda)\|_{6,\alpha}\|h\|_{4,\alpha}.
\]
The right-hand side of \eqref{eq:liftlap} depends continuously and
bilinearly on $w_0$ and $h$. Since the Dirichlet solution operator is
bounded and independent of $\lambda$, the asserted analytic dependence
follows. Differentiating $\nabla w_0=0$ tangentially gives
$\Hess w_0=C_\lambda\,\nu\otimes\nu$ on $\partial D$. As $E_h=h\nu$ there,
we obtain
$\partial_\nu(B_\lambda h)=\nu^\top \Hess w_0\,E_h=C_\lambda h$.
\end{proof}

We now define the nonlinear map. Set
\begin{equation}\label{space2}
\Xcal:=\Pcal\times C^{4,\alpha}(\partial D;\R),\qquad
\Ycal:=C^{3,\alpha}(\overline D;\R)\times C^{4,\alpha}(\partial D;\R),
\end{equation}
and, with $W$ given by \eqref{eq:lift},
\begin{equation}\label{eq:F}
\Fcal(p,h;\lambda):=
\begin{pmatrix}
A_h:\Hess W+\kappa_\lambda^2W-S_\lambda\circ\Phi_h\\[1mm]
\partial_\nu W|_{\partial D}
\end{pmatrix}.
\end{equation}

\begin{proposition}\label{lem:gauge}
For every $\lambda_0\in\mathcal O$, there exist neighbourhoods $\mathcal U$
of $(0,0)$ in $\Xcal$ and $\mathcal O_0$ of $\lambda_0$ in $\mathcal O$ such
that $\Fcal:\mathcal U\times\mathcal O_0\to\Ycal$ is well defined and real
analytic. For $(p,h;\lambda)\in\mathcal U\times\mathcal O_0$, we have
$\Fcal(p,h;\lambda)=0$ if and only if
$w=W\circ\Phi_h^{-1}$ satisfies
\begin{equation}\label{eq:clamped-h}
\begin{cases}
(\Delta+\kappa_\lambda^2)w=S_\lambda&\text{in }D_h,\\
w=\partial_{\nu_h}w=0&\text{on }\partial D_h,
\end{cases}
\end{equation}
where $\nu_h$ is the outward unit normal to $\partial D_h$.
If $\gamma\in O(d)$ preserves $D$, $w_0(\,\cdot\,;\lambda)$ and
$S_\lambda$, then
\[
\Fcal(p\circ\gamma^{-1},h\circ\gamma^{-1};\lambda)
=\Fcal(p,h;\lambda)\circ\gamma^{-1},
\]
where the composition on the right is taken componentwise.
\end{proposition}

\begin{proof}
By Lemmas~\ref{lem:Phi} and~\ref{lem:lift-regularity},
$W\in C^{5,\alpha}(\overline D)$ and
$A_h\in C^{3,\alpha}(\overline D;\R^{d\times d})$ depend real analytically
on $(p,h;\lambda)$. The same is true of
$A_h:\Hess W\in C^{3,\alpha}(\overline D)$ and
$\partial_\nu W|_{\partial D}\in C^{4,\alpha}(\partial D)$.
For the source term, expand $S_\lambda(\Phi_h(y))$ in powers of
$\Phi_h(y)-y$ and $\lambda-\lambda_0$ about $(y,\lambda_0)$.
By compactness, the source extends holomorphically to a complex
neighbourhood of $\overline D\times\{\lambda_0\}$. Cauchy's estimates
for the coefficients and their $y$-derivatives up to order four give
convergence in the Banach algebra $C^{3,\alpha}(\overline D)$ for
$\|h\|_{4,\alpha}$ and $|\lambda-\lambda_0|$ sufficiently small.
This proves joint real analyticity. We may take $\mathcal U$ to be a
ball in the invariant norm.

By \eqref{eq:pullback}, the first component of $\Fcal$ is
$\left((\Delta+\kappa_\lambda^2)w-S_\lambda\right)\circ\Phi_h$.
Every term in \eqref{eq:lift} vanishes on $\partial D$, so $W=0$ on
$\partial D$ and $w=0$ on $\partial D_h$. In particular, the tangential
derivatives of both functions vanish on their respective boundaries.
Since $\nabla W=(D\Phi_h)^\top((\nabla w)\circ\Phi_h)$ and $D\Phi_h$
is invertible, $\partial_\nu W=0$ on $\partial D$ if and only if
$\partial_{\nu_h}w=0$ on $\partial D_h$. This proves the equivalence.
Equivariance follows from Lemma~\ref{lem:Phi}(iv) and the orthogonal
invariance of the Laplacian and the normal derivative.
\end{proof}

\begin{remark}\label{rem:converse}
Conversely, let $w\in C^2(\overline{D_h};\R)$ solve \eqref{eq:clamped-h}
for small $h$. By \eqref{eq:pullback}, $W=w\circ\Phi_h$ solves a
uniformly elliptic Dirichlet problem on $D$ with zero boundary data and
with coefficients and right-hand side in $C^{3,\alpha}(\overline D)$.
Schauder regularity gives $W\in C^{5,\alpha}(\overline D)$, so
$p=W-w_0-B_\lambda h\in\Pcal$. Thus every such solution with
$(p,h;\lambda)\in\mathcal U\times\mathcal O_0$ gives a zero of $\Fcal$.
\end{remark}

We now linearise the nonlinear problem. The following lemma gives the
properties of the linearised map used in our perturbation arguments.
\begin{lemma}\label{prop:linearization}
Let $\lambda\in\mathcal O$. The derivative
$L_\lambda:=D_{(p,h)}\Fcal(0,0;\lambda):\Xcal\to\Ycal$ is given by
\begin{equation}\label{eq:L-general}
L_\lambda(q,b)=
\begin{pmatrix}
(\Delta+\kappa_\lambda^2)q
+E_b\cdot\nabla\left((\Delta+\kappa_\lambda^2)w_0-S_\lambda\right)\\[1mm]
\partial_\nu q|_{\partial D}+C_\lambda b
\end{pmatrix}.
\end{equation}
In particular, if $(\Delta+\kappa_\lambda^2)w_0(\,\cdot\,;\lambda)=S_\lambda$
in $D$, then
\begin{equation}\label{eq:gauge-derivative}
L_\lambda(q,b)=
\begin{pmatrix}
(\Delta+\kappa_\lambda^2)q\\[1mm]
\partial_\nu q|_{\partial D}+C_\lambda b
\end{pmatrix},
\qquad C_\lambda=S_\lambda|_{\partial D}.
\end{equation}
\end{lemma}

\begin{proof}
Fix $(q,b)\in\Xcal$ and set $(p,h)=t(q,b)$ for small real $t$.
By Lemma~\ref{lem:Phi}(i), $\Phi_{tb}=\id+tE_b+O(t^2)$, whence
\[
\left.\frac{\dr}{\dr t}A_{tb}\right|_{t=0}=-DE_b-(DE_b)^\top,\qquad
\left.\frac{\dr}{\dr t}\left(S_\lambda\circ\Phi_{tb}\right)\right|_{t=0}
=\nabla S_\lambda\cdot E_b.
\]
Since $\Hess w_0$ is symmetric, differentiating the first component of
\eqref{eq:F} gives
\[
\left[L_\lambda(q,b)\right]_1
=(\Delta+\kappa_\lambda^2)(q+B_\lambda b)-2\,\Hess w_0:DE_b
-\nabla S_\lambda\cdot E_b.
\]
By \eqref{eq:liftlap},
\[
(\Delta+\kappa_\lambda^2)B_\lambda b
=\nabla\left((\Delta+\kappa_\lambda^2)w_0\right)\cdot E_b+2\,\Hess w_0:DE_b.
\]
Substitution gives the first component of \eqref{eq:L-general}.
The second follows from \eqref{eq:lift-normal}. If
$(\Delta+\kappa_\lambda^2)w_0=S_\lambda$ in $D$, then
$C_\lambda=\Delta w_0=S_\lambda$ on $\partial D$, since $w_0=0$ and
$\Hess w_0=C_\lambda\,\nu\otimes\nu$ there.
\end{proof}

Suppose now that $(\Delta+\kappa_\lambda^2)w_0=S_\lambda$ in $D$.
In this case, as in \cite{CL}, the lift cancels all terms involving
$b$ in the linearised interior equation. If, in addition, $C_\lambda$
is nowhere zero on $\partial D$, then solving $L_\lambda(q,b)=(G,g)$
reduces to solving the Dirichlet problem
\begin{equation}\label{eq:linear-dirichlet}
(\Delta+\kappa_\lambda^2)q=G\quad\text{in }D,\qquad q=0\quad\text{on }\partial D,
\end{equation}
and setting
$b=C_\lambda^{-1}\left(g-\partial_\nu q|_{\partial D}\right)$.
Thus all solvability conditions come from \eqref{eq:linear-dirichlet}.
If $\kappa_\lambda^2$ is a Dirichlet eigenvalue of $-\Delta$ on $D$,
the Fredholm alternative shows that \eqref{eq:linear-dirichlet} is
solvable if and only if $G$ is orthogonal in $L^2(D)$ to the corresponding
eigenspace. Each solution $q$ determines $b$ uniquely.

\subsection{Geometry and regularity of the deformed domains}\label{sec:geometry}

\begin{proposition}\label{lem:geometry}
There exists $r_1>0$ such that the following assertions hold whenever
$\|h\|_{4,\alpha}<r_1$.
\begin{enumerate}[\rm(i)]
\item $D_h$ and $\R^d\setminus\overline{D_h}$ are diffeomorphic to $D$ and
to $\R^d\setminus\overline D$, respectively.
\item If the principal curvatures of $\partial D$ are positive, then so
are those of $\partial D_h$. If, in addition, $D$ is strictly convex,
then so is $D_h$.
\item Suppose that $\Fcal(p,h;\lambda)=0$ with $(p,h)$ small and that
$S_\lambda$ is nowhere zero on $\partial D_h$. Then $\partial D_h$ is
real analytic.
\end{enumerate}
\end{proposition}

\begin{proof}
(i) This follows from Lemma~\ref{lem:Phi}(ii).

(ii) The principal curvatures of the normal graph depend continuously on
$h$ in the $C^2$ topology. By compactness of $\partial D$, positivity
therefore persists for small $h$. If $D$ is strictly convex, its boundary
is connected, and so is $\partial D_h$ by Lemma~\ref{lem:Phi}(ii).
A compact connected embedded hypersurface with positive principal
curvatures bounds a strictly convex domain.

(iii) By Proposition~\ref{lem:gauge}, $w=W\circ\Phi_h^{-1}$ solves
\eqref{eq:clamped-h} and belongs to $C^{4,\alpha}(\overline{D_h})$.
Since $\nabla w=0$ on $\partial D_h$, tangential differentiation and
the equation give
\[
\Hess w=(\Delta w)\,\nu_h\otimes\nu_h
=S_\lambda\,\nu_h\otimes\nu_h\qquad\text{on }\partial D_h.
\]
In particular, the second normal derivative of $w$ is nowhere zero on
$\partial D_h$. The elliptic operator
\[
F(y,z,\xi,H)=\operatorname{tr}H+\kappa_\lambda^2z-S_\lambda(y)
\]
is real analytic and satisfies $F(y,0,0,0)=-S_\lambda(y)\ne0$ at every
boundary point. Since $w$ has zero Cauchy data, the free-boundary
regularity theorem of Kinderlehrer and Nirenberg
\cite[Theorem~$1'$(iii)]{KinderlehrerNirenberg} implies that
$\partial D_h$ is real analytic.
\end{proof}

\begin{remark}
In \cite{CL}, the analyticity of the boundary was deduced from
\cite[Theorem~2.1]{CV}, which treats dimensions two and three.
In part~(iii), the regularity of the constructed fields up to the
boundary allows us to apply the theorem of Kinderlehrer and Nirenberg
in any dimension. The same theorem, applied to $w=\phi-1$ in
\eqref{eq:schiffer}, shows that a Schiffer domain with $C^1$ boundary
and $\phi\in C^2(\overline D)$ has a real-analytic boundary. Indeed,
$(\Delta+\mu)w=-\mu$ in $D$, and $w$ has zero Cauchy data and second
normal derivative $-\mu\ne0$ on $\partial D$.
\end{remark}

%%%%%%%%%%%%%%%%%%%%%%%%%%%%%%%%%%%%%%%%%%%%%%%%%%%%%%%%%%%%%%%%
\section{Bifurcation from centred balls}\label{sec:center}

In this section we prove Theorem~\ref{thm:finite-overview}. The argument
closely follows \cite[\S\S2--3]{CL}, and we indicate the corresponding
steps below. We take $x_0=0$ and $R=\Id$ in \eqref{eq:placement}, so
that $V=v_k$ in \eqref{eq:clamped}. The domains we construct have their
centroids at the origin. Both wave numbers $k$ and $\kappa$ vary, while
the coefficient $\sigma=\kappa^2/k^2$ remains close to a finite value.

\subsection{Resonant balls}\label{sec:disk}

With the radial modes $\sj_\ell$ of \eqref{eq:modes}, for $\ell\ge0$ and
$t>0$ such that $\sj_\ell(t)\ne0$, set
\begin{equation}\label{eq:Lambda}
\Lambda_\ell(t):=\frac{t\,\sj_\ell'(t)}{\sj_\ell(t)}.
\end{equation}
For a spherical harmonic $Y_\ell$ of degree $\ell$, the regular solution
$\sj_\ell(tr)Y_\ell(\omega)/\sj_\ell(t)$ of the Helmholtz equation in
$\Bd$ has boundary value $Y_\ell$ and outward normal derivative
$\Lambda_\ell(t)Y_\ell$. When $t^2$ is outside the Dirichlet spectrum
of $-\Delta$ on $\Bd$, $\Lambda_\ell(t)$ is therefore the eigenvalue
of the Dirichlet-to-Neumann map for $\Delta+t^2$ on this space of
spherical harmonics. The formula \eqref{eq:Lambda} remains valid
in degree $\ell$ even when another degree is resonant. For $d=2$,
$\Lambda_0$ is the function $d_0$ of \cite[(1.6)]{CL}.

For $k,\kappa>0$ with $k\ne\kappa$ and
$\sj_0(k)\sj_0(\kappa)\ne0$, the unit ball with coefficient
$\sigma=\kappa^2/k^2$ is non-scattering for $v_k$ whenever
\begin{equation}\label{eq:ck-match}
\Lambda_0(k)=\Lambda_0(\kappa).
\end{equation}
We impose this matching condition on the wave numbers before the
normalisation in \eqref{eq:normalized-family}.

\begin{lemma}\label{lem:Lambda}
For $t>0$ with $\sj_0(t)\ne0$, we have
\begin{equation}\label{eq:ck-dprime}
\begin{aligned}
t\Lambda_0'(t)&=-t^2-\Lambda_0(t)\left(\Lambda_0(t)+d-2\right),\\
\Lambda_0'(t)&=-\frac{2t}{\sj_0(t)^2}\int_0^1\sj_0(tr)^2r^{d-1}\,\dr r<0.
\end{aligned}
\end{equation}
The function $\Lambda_0$ decreases strictly from $0$ to $-\infty$ on
$(0,t_0)$ and from $+\infty$ to $-\infty$ between any two successive
positive zeros of $\sj_0$.
\end{lemma}

\begin{proof}
The first identity follows from the differential equation for $\sj_0$
in Lemma~\ref{lem:bessel}(i). For the second, set
$f_t(r)=\sj_0(tr)/\sj_0(t)$. Then
\[
(r^{d-1}f_t')'+t^2r^{d-1}f_t=0,\qquad
f_t(1)=1,\qquad f_t'(1)=\Lambda_0(t).
\]
Writing $\dot f_t=\partial_t f_t$, we differentiate the equation with
respect to $t$, multiply by $f_t$ and subtract the original equation
multiplied by $\dot f_t$. Integration gives
\[
\Lambda_0'(t)
=\left[r^{d-1}(f_t\dot f_t'-f_t'\dot f_t)\right]_0^1
=-2t\int_0^1 f_t(r)^2r^{d-1}\,\dr r,
\]
since $\dot f_t(1)=0$ and the solutions are regular at the origin.
The endpoint limits follow from \eqref{eq:modes}, $\sj_0'=-\sj_1$
and the simplicity of the positive zeros of $\sj_0$.
\end{proof}

\begin{lemma}\label{lem:seeds}
Let $m\in\{2,3,4\}$ and let $\kappa_*:=t_m$ be the first positive
zero of $\sj_m$.
\begin{enumerate}[\rm(i)]
\item $\sj_0(\kappa_*)\ne0$.
\item There exists $k_*\in(0,\kappa_*)$ such that $\sj_0(k_*)\ne0$
and $\Lambda_0(k_*)=\Lambda_0(\kappa_*)$.
\item For $m=2$, we have
\begin{equation}\label{eq:seed-values}
\Lambda_0(\kappa_*)=-\frac{\kappa_*^2}{d},\qquad
\Lambda_4(\kappa_*)=\frac{\kappa_*^2}{d+4}-(d+2),
\end{equation}
and $k_*$ can be chosen in $(0,t_0)$, where it is unique.
\end{enumerate}
For $d=2$ and $m=2$, this choice gives the parameters in
\cite[(1.12)]{CL}.
\end{lemma}

\begin{proof}
(i) For $m=2$, the last recurrence in \eqref{eq:mode-recur} gives
$\sj_1(\kappa_*)=\kappa_*\sj_0(\kappa_*)/d$. Since $\sj_0$ and
$\sj_0'=-\sj_1$ have no common positive zero, $\sj_0(\kappa_*)\ne0$.
Now let $m\in\{3,4\}$ and suppose that $\sj_0(x)=0$ for some $x>0$.
Then $\sj_1(x)\ne0$, and the same recurrence gives
\[
\sj_3(x)=\frac{d(d+2)-x^2}{x^2}\sj_1(x),\qquad
\sj_4(x)=\frac{(d+2)\left(d(d+4)-2x^2\right)}{x^3}\sj_1(x).
\]
If $\sj_m(x)=0$, then $x^2$ is rational and $x$ is a positive
algebraic zero of $J_{d/2-1}$. This contradicts Siegel's theorem,
since every positive zero of a Bessel function $J_\nu$ of rational
order $\nu\ge0$ is transcendental \cite[\S15.28]{Watson}. For even $d$, the assertion also follows
from Bourget's hypothesis, discussed in the same reference.

(ii) Let $\zeta_1=t_0<\zeta_2$ be the first two positive zeros of
$\sj_0$. By Lemma~\ref{lem:Lambda}, $\Lambda_0$ is negative on
$(0,\zeta_1)$ and has a unique zero in $(\zeta_1,\zeta_2)$. This zero
is $t_1$, since the positive zeros of $\Lambda_0$ are precisely those
of $\sj_1$. By Lemma~\ref{lem:bessel}(iv), $\kappa_*>t_1$. If
$\Lambda_0(\kappa_*)<0$, there is a unique matching $k_*$ in
$(0,\zeta_1)$. Otherwise $\kappa_*>\zeta_2$ by part~(i) and the
strict decrease of $\Lambda_0$ on $(t_1,\zeta_2)$. In this case
$\Lambda_0$ takes the value $\Lambda_0(\kappa_*)$ in
$(\zeta_1,\zeta_2)$.

(iii) For $m=2$, the recurrences \eqref{eq:mode-recur} and
$\sj_2(\kappa_*)=0$ give
\[
\sj_1(\kappa_*)=\frac{\kappa_*}{d}\sj_0(\kappa_*),\qquad
\sj_3(\kappa_*)=-\sj_1(\kappa_*),\qquad
\sj_4(\kappa_*)=\frac{d+4}{\kappa_*}\sj_3(\kappa_*).
\]
Using $\Lambda_0=-t\sj_1/\sj_0$ and
$\sj_4'=\sj_3-(d+2)\sj_4/t$ yields \eqref{eq:seed-values}.
The last assertion follows from $\Lambda_0(\kappa_*)<0$ and
Lemma~\ref{lem:Lambda}.
\end{proof}

Fix $m$ and $\kappa_*$ as in Lemma~\ref{lem:seeds}. Throughout the
rest of this section and in the figures, we take $k_*$ to be the
smallest positive solution of \eqref{eq:ck-match} with $\kappa=\kappa_*$.
The bifurcation argument also applies to any other matching
$k_*\in(0,\kappa_*)$. Set
\[
\sigma_*:=\kappa_*^2/k_*^2>1,\qquad
\Lambda_*:=\Lambda_0(k_*)=\Lambda_0(\kappa_*).
\]
Since $\Lambda_0'(k_*)\ne0$, the analytic implicit function theorem
gives an open interval $I_*$ containing $\kappa_*$ and a real-analytic
function $k=k(\kappa)$ on $I_*$ such that $k(\kappa_*)=k_*$ and
$\Lambda_0(k(\kappa))=\Lambda_0(\kappa)$. In
\S\S\ref{sec:disk}--\ref{sec:bifurcation}, we write $k=k(\kappa)$
and shrink $I_*$ as necessary. As in
\cite[(2.3)--(2.5)]{CL}, we set
\begin{equation}\label{eq:w0-ball}
w_0(r;\kappa):=
\frac{\sj_0(k)}{\sj_0(\kappa)}\,\sj_0(\kappa r)-\sj_0(kr),
\qquad
S_\kappa(y):=(k^2-\kappa^2)\,\sj_0(k|y|).
\end{equation}
The matching condition and the radial equation give
\begin{equation}\label{eq:diskcurve}
\begin{gathered}
(\Delta+\kappa^2)w_0=S_\kappa\quad\text{in }\Bd,\qquad
w_0=\partial_r w_0=0\quad\text{on }\Sph,\\
C_\kappa:=\partial_r^2w_0(1;\kappa)
=(k^2-\kappa^2)\sj_0(k)\ne0.
\end{gathered}
\end{equation}
This is the \emph{trivial branch}. With the wave numbers constrained by
\eqref{eq:ck-match}, a non-zero first-order deformation of the ball
preserving both boundary conditions requires $\kappa^2$ to be a
Dirichlet eigenvalue of $-\Delta$ on $\Bd$, as explained in
\cite[\S2.1]{CL}. For $\kappa_*=t_m$, each spherical harmonic
$Y$ of degree $m$ gives a Dirichlet eigenfunction
$\sj_m(\kappa_*r)Y(\omega)$, so the eigenspace has dimension greater
than one. In \cite{CL}, two reflection symmetries were imposed to
select a single mode. Here we impose invariance under a group.

\subsection{Bifurcation in a symmetry class}\label{sec:bifurcation}

Let $\mathcal H_\ell$ denote the space of real spherical harmonics of
degree $\ell$ on $\Sph$. For a closed subgroup $\Gamma\subset O(d)$,
we use a superscript $\Gamma$ to denote the subspace of
$\Gamma$-invariant functions. We assume that
\begin{equation}\tag{H$_\Gamma$}\label{eq:H-Gamma}
\mathcal H_\ell^\Gamma=\{0\}\ \text{ for }1\le\ell<m,\qquad
\mathcal H_m^\Gamma=\spanop\{Y\},\quad Y\ne0.
\end{equation}

We apply the formulation of \S\ref{sec:lift} with $D=\Bd$, parameter
$\lambda=\kappa\in I_*$ and data \eqref{eq:w0-ball}. The domain
$D_h$ is then $\Bd_h$ as defined in \eqref{eq:Bh}, and $E_h$ is the
harmonic extension of $h(\omega)\omega$. All the data are
$\Gamma$-invariant. Thus, by Proposition~\ref{lem:gauge}, after
shrinking $I_*$ if necessary, the map
\[
\Fcal:\mathcal U^\Gamma\times I_*\longrightarrow\Ycal^\Gamma,
\qquad
\Xcal^\Gamma=\Pcal^\Gamma\times C^{4,\alpha}(\Sph;\R)^\Gamma
\]
is well defined and real analytic, where $\mathcal U^\Gamma$ is a
neighbourhood of the origin in $\Xcal^\Gamma$. By
\eqref{eq:diskcurve} and Lemma~\ref{prop:linearization}, for every
$\kappa\in I_*$ we have
\begin{equation}\label{eq:L}
\Fcal(0,0;\kappa)=0,\qquad
L_\kappa(q,b):=D_{(p,h)}\Fcal(0,0;\kappa)(q,b)
=\begin{pmatrix}
(\Delta+\kappa^2)q\\[1mm]
\partial_r q|_{\Sph}+C_\kappa b
\end{pmatrix}.
\end{equation}
Set
\begin{equation}\label{eq:psi}
\psi(r\omega):=\sj_m(\kappa_*r)\,Y(\omega),\qquad
C_*:=C_{\kappa_*},\qquad
\beta_*:=\kappa_*\sj_m'(\kappa_*)\ne0.
\end{equation}
The following result is the analogue of \cite[Proposition~2.6]{CL}.

\begin{proposition}\label{prop:kernel-range}
Assume \eqref{eq:H-Gamma}. The operator
$L_{\kappa_*}:\Xcal^\Gamma\to\Ycal^\Gamma$ has the following properties.
\begin{enumerate}[\rm(i)]
\item Its kernel is one-dimensional and is given by
\begin{equation}\label{eq:kernel}
\ker L_{\kappa_*}=\spanop\{\xi_*\},\qquad
\xi_*:=\left(-\frac{C_*}{\beta_*}\,\psi,\ Y\right).
\end{equation}
\item Its range is closed, has codimension one and is given by
\begin{equation}\label{eq:range}
\Ran L_{\kappa_*}
=\left\{(G,g)\in\Ycal^\Gamma:\ \int_{\Bd}G\,\psi\,\dr y=0\right\}.
\end{equation}
\item The transversality condition
$\left(\partial_\kappa L_\kappa|_{\kappa=\kappa_*}\right)\xi_*
\notin\Ran L_{\kappa_*}$ holds.
\end{enumerate}
\end{proposition}

\begin{proof}
(i) Suppose that $L_{\kappa_*}(q,b)=0$. Then $q$ belongs to the
$\Gamma$-invariant Dirichlet eigenspace of $-\Delta$ on $\Bd$ at
$\kappa_*^2$. Hence $q$ is a sum of functions
$\sj_\ell(\kappa_*r)Y_\ell(\omega)$ with $\sj_\ell(\kappa_*)=0$
and $Y_\ell\in\mathcal H_\ell^\Gamma$. Lemma~\ref{lem:seeds}(i)
excludes degree zero, \eqref{eq:H-Gamma} excludes degrees
$1\le\ell<m$, and Lemma~\ref{lem:bessel}(iv) excludes all degrees
$\ell>m$, since $t_\ell>t_m=\kappa_*$. Thus $q=c\psi$ for some
$c\in\R$. Since $\partial_r\psi|_{\Sph}=\beta_*Y$, the second
component of \eqref{eq:L} gives $b=-c(\beta_*/C_*)Y$.
Conversely, every such pair belongs to the kernel.

(ii) By the Fredholm alternative, the Dirichlet problem
\eqref{eq:linear-dirichlet} at $\kappa=\kappa_*$ is solvable if and
only if $G$ is orthogonal to the entire Dirichlet eigenspace.
Let $\dr\gamma$ denote normalised Haar measure on the compact group
$\Gamma$. For an eigenfunction $u$, its average
\[
u^\Gamma(y):=\int_\Gamma u(\gamma^{-1}y)\,\dr\gamma
\]
belongs to the invariant eigenspace and is therefore a multiple of
$\psi$ by part~(i). Since $G$ is $\Gamma$-invariant, a change of
variables gives $\int_{\Bd}Gu\,\dr y=\int_{\Bd}Gu^\Gamma\,\dr y$.
Thus the sole compatibility condition is
$\ell(G,g):=\int_{\Bd}G\psi\,\dr y=0$. When it holds, averaging a
solution over $\Gamma$ gives a solution $q\in\Pcal^\Gamma$, and
$b=C_*^{-1}(g-\partial_r q|_{\Sph})$ solves the boundary equation.
This proves \eqref{eq:range}. The functional $\ell$ is continuous
and non-zero, so its kernel is closed and has codimension one.

(iii) By \eqref{eq:L}, the first component of
$\partial_\kappa L_\kappa(q,b)$ is $2\kappa q$. Hence
\[
\ell\left((\partial_\kappa L_\kappa|_{\kappa=\kappa_*})\xi_*\right)
=-2\kappa_*\frac{C_*}{\beta_*}\int_{\Bd}\psi^2\,\dr y\ne0. \qedhere
\]
\end{proof}

\begin{proposition}\label{lem:center-bif}
Assume \eqref{eq:H-Gamma}. There exist $\eps_0>0$ and a real-analytic curve
\[
(-\eps_0,\eps_0)\ni\eps\longmapsto
(\tilde p_\eps,\tilde h_\eps;\tilde\kappa_\eps)\in\Xcal^\Gamma\times I_*,
\qquad (\tilde p_0,\tilde h_0;\tilde\kappa_0)=(0,0;\kappa_*),
\]
such that
\begin{equation}\label{eq:branch-tangent}
\Fcal(\tilde p_\eps,\tilde h_\eps;\tilde\kappa_\eps)=0,
\qquad
(\tilde p_\eps,\tilde h_\eps)=\eps\,\xi_*+O_{\Xcal}(\eps^2).
\end{equation}
Every zero of $\Fcal$ in $\Xcal^\Gamma\times I_*$ sufficiently close to
$(0,0;\kappa_*)$ belongs either to the trivial branch or to this curve.
The polar radius $\tilde r_\eps:=1+\tilde h_\eps$ and its mean
$R_\eps:=\av{\tilde r_\eps}$ satisfy
\begin{equation}\label{fin}
\tilde r_\eps=1+\eps Y+O_{C^{4,\alpha}}(\eps^2),\qquad
R_\eps=1+O(\eps^2),\qquad
\frac{\av{\tilde r_\eps Y}}{R_\eps\av{Y^2}}=\eps.
\end{equation}
With $\tilde k_\eps:=k(\tilde\kappa_\eps)$, the domain
$\Bd_{\tilde h_\eps}$ with the coefficient
$\sigma_\eps:=\tilde\kappa_\eps^2/\tilde k_\eps^2>1$ is non-scattering for
the incident wave $v_{\tilde k_\eps}$.
\end{proposition}

\begin{proof}
By \eqref{eq:L} and Proposition~\ref{prop:kernel-range},
$\Fcal$ satisfies the hypotheses of the analytic version
\cite[Theorem~8.3.1]{BT} of the Crandall--Rabinowitz theorem
\cite[Theorem~1.7]{CR}. We apply it in the form stated
in \cite[Theorem~A.1]{CL}, with unknown $(p,h)$, parameter $\kappa$
and kernel vector $\xi_*$. This gives a real-analytic curve of solutions
$s\mapsto(p_s,h_s;\kappa_s)$ with
$(p_s,h_s)=s\xi_*+O_{\Xcal}(s^2)$, together with the asserted local
description of the zero set.

Since $h_s=sY+O_{C^{4,\alpha}}(s^2)$ and $\av{Y}=0$, we have
$\av{1+h_s}=1+O(s^2)$. Hence the function
\[
E(s):=\frac{\av{(1+h_s)Y}}{\av{1+h_s}\av{Y^2}}=s+O(s^2)
\]
is real analytic near $s=0$ and satisfies $E'(0)=1$. By the analytic
inverse function theorem, we may use $\eps=E(s)$ as a local parameter.
Since $s=\eps+O(\eps^2)$, the reparametrised curve satisfies
\eqref{eq:branch-tangent} and \eqref{fin}.

By Proposition~\ref{lem:gauge}, the field
\[
\tilde w=
\left(w_0(\,\cdot\,;\tilde\kappa_\eps)+\tilde p_\eps
+B_{\tilde\kappa_\eps}\tilde h_\eps\right)
\circ\Phi_{\tilde h_\eps}^{-1}
\]
solves \eqref{eq:clamped} in $\Bd_{\tilde h_\eps}$ with wave numbers
$(\tilde k_\eps,\tilde\kappa_\eps)$ and
$V=v_{\tilde k_\eps}$, as given by \eqref{eq:V} with $x_0=0$ and
$R=\Id$. This proves the non-scattering assertion. Finally,
$\sigma_\eps\to\sigma_*>1$ as $\eps\to0$, so $\sigma_\eps>1$ after
reducing $\eps_0$ if necessary.
\end{proof}

As in \cite[\S3.1]{CL}, we now normalise the mean polar radius. Set
\begin{equation}\label{eq:normalized-family}
\begin{gathered}
\rho_\eps:=\frac{\tilde r_\eps}{R_\eps},\qquad
k_\eps:=R_\eps\tilde k_\eps,\qquad
\kappa_\eps:=R_\eps\tilde\kappa_\eps,\\
\Omega_\eps:=\{r\omega:\ \omega\in\Sph,\ 0\le r<\rho_\eps(\omega)\}
=R_\eps^{-1}\Bd_{\tilde h_\eps}.
\end{gathered}
\end{equation}
Then $\sigma_\eps=\kappa_\eps^2/k_\eps^2$, and by the scaling
invariance of Remark~\ref{rem:scaling}, $\Omega_\eps$ with coefficient
$\sigma_\eps$ is non-scattering for $v_{k_\eps}$. The functions
$\rho_\eps\in C^{4,\alpha}(\Sph)$, $k_\eps$ and $\kappa_\eps$ depend
real analytically on $\eps$. By \eqref{fin},
\begin{equation}\label{eq:polar-normalisation}
\av{\rho_\eps}=1,\qquad \av{\rho_\eps Y}=\eps\av{Y^2},\qquad
\rho_\eps=1+\eps Y+\eps^2h_2+O_{C^{4,\alpha}}(\eps^3)
\end{equation}
for some $h_2\in C^{4,\alpha}(\Sph)^\Gamma$ satisfying
$\av{h_2}=\av{h_2Y}=0$. The unnormalised pair
$(\tilde k_\eps,\tilde\kappa_\eps)$ satisfies
\eqref{eq:ck-match}. The normalised pair $(k_\eps,\kappa_\eps)$
need no longer satisfy this identity.

\begin{proposition}\label{prop:branch-geometry}
Assume \eqref{eq:H-Gamma}. For all sufficiently small
$\eps$, the domain $\Omega_\eps$ is $\Gamma$-invariant and strictly
convex, has its centroid at the origin and has a real-analytic boundary
with positive principal curvatures. If $\eps\ne0$, it is not a ball.
\end{proposition}

\begin{proof}
Since $\tilde h_\eps\in C^{4,\alpha}(\Sph)^\Gamma$, both
$\Bd_{\tilde h_\eps}$ and its dilation $\Omega_\eps$ are
$\Gamma$-invariant. The centroid of $\Omega_\eps$ is therefore fixed
by $\Gamma$. If a vector $c$ is fixed by $\Gamma$, then
$\omega\mapsto c\cdot\omega$ belongs to $\mathcal H_1^\Gamma=\{0\}$,
so $c=0$. In particular, the centroid is the origin.

Proposition~\ref{lem:geometry}(ii) gives strict convexity and positive
principal curvatures for $\Bd_{\tilde h_\eps}$. The source in
\eqref{eq:clamped-h} satisfies $S_{\kappa_*}=C_*\ne0$ on $\Sph$.
By continuity, $S_{\tilde\kappa_\eps}$ is nowhere zero on
$\partial\Bd_{\tilde h_\eps}$ for sufficiently small $\eps$.
Proposition~\ref{lem:geometry}(iii) thus gives real analyticity of the
boundary. These properties are preserved under dilation. Finally,
if $\Omega_\eps$ were a ball, it would be centred at the origin and
$\rho_\eps$ would be constant. This would give $\av{\rho_\eps Y}=0$,
contrary to \eqref{eq:polar-normalisation} for $\eps\ne0$.
\end{proof}

\subsection{Three symmetry classes}

\begin{lemma}\label{lem:invariants}
Condition \eqref{eq:H-Gamma} holds in each of the following three cases.
\begin{enumerate}[\rm(a)]
\item $m=2$, $\Gamma=O(1)\times O(d-1)$ acts on $\R\times\R^{d-1}$, and
\begin{equation}\label{eq:quad-y}
Y(\omega)=\frac{d\,\omega_1^2-1}{d-1}.
\end{equation}
\item $m=3$ and $\Gamma$ is the symmetry group of a regular simplex
centred at the origin. We identify $\R^d$ isometrically with the
hyperplane $\{x\in\R^{d+1}:\sum_{i=1}^{d+1}x_i=0\}$, on which $\Gamma$
acts by permuting the coordinates, and take
\begin{equation}\label{eq:simplex-y}
Y(\omega)=\sum_{i=1}^{d+1}\omega_i^3.
\end{equation}
\item $m=4$, $\Gamma$ is the group of signed permutations of the
coordinates (the symmetry group of the hypercube), and
\begin{equation}\label{eq:cube-y}
Y(\omega)=\sum_{i=1}^d\omega_i^4-\frac{3}{d+2}.
\end{equation}
\end{enumerate}
In cases (a) and (c), $-\Id\in\Gamma$. In case (b), $Y$ is odd.
\end{lemma}

\begin{proof}
(a) The $\Gamma$-invariant polynomials are precisely the polynomials
in $x_1^2$ and $|x|^2$. There are no non-zero invariant homogeneous
polynomials of degree one. The invariant harmonic homogeneous polynomials
of degree two are the multiples of $d\,x_1^2-|x|^2$.

(b) Every $\Gamma$-invariant homogeneous polynomial on the hyperplane
is the restriction of a symmetric homogeneous polynomial of the same
degree on $\R^{d+1}$, as can be seen by composing it with the orthogonal
projection onto the hyperplane. Set $p_j(x)=\sum_{i=1}^{d+1}x_i^j$.
The spaces of symmetric homogeneous polynomials of degrees one, two and
three are spanned by $\{p_1\}$, $\{p_1^2,p_2\}$ and
$\{p_1^3,p_1p_2,p_3\}$, respectively. Since $p_1=0$ and $p_2=|x|^2$
on the hyperplane, there are no non-zero invariant spherical harmonics
of degree one or two. The invariant homogeneous cubics are the multiples
of the restriction of $p_3$, which is non-zero at $(1,1,-2,0,\ldots,0)$.
For $\mathbf n=(1,\ldots,1)/\sqrt{d+1}$, the Laplacian on the hyperplane
is the restriction of $\Delta_{\R^{d+1}}-\partial_{\mathbf n}^2$, and
\[
\left(\Delta_{\R^{d+1}}-\partial_{\mathbf n}^2\right)p_3
=6\left(1-\frac1{d+1}\right)p_1,
\]
which vanishes on the hyperplane.

(c) The $\Gamma$-invariant polynomials are the symmetric polynomials in
$x_1^2,\ldots,x_d^2$. There are no non-zero invariant homogeneous
polynomials of odd degree. Those of degree two are the multiples of
$|x|^2$, and those of degree four are spanned by $|x|^4$ and
$\sum_{i=1}^d x_i^4$. Their Laplacians are $4(d+2)|x|^2$ and
$12|x|^2$, respectively, which gives \eqref{eq:cube-y}.
\end{proof}

\begin{theorem}\label{thm:branches}
Choose $\Gamma$, $m$ and $Y$ as in
Lemma~\ref{lem:invariants}, and let
$(\Omega_\eps,\rho_\eps,k_\eps,\kappa_\eps,\sigma_\eps)$ be the family
defined by \eqref{eq:normalized-family}, with $\sigma_\eps=\kappa_\eps^2/k_\eps^2$.
For all sufficiently small $\eps\ne0$, the domain $\Omega_\eps$ with
coefficient $\sigma_\eps$ is non-scattering for the incident wave
$v_{k_\eps}$ and has the properties stated in
Proposition~\ref{prop:branch-geometry}. In addition, the following hold.
\begin{enumerate}[\rm(a)]
\item In case (a), $\Omega_\eps$ is not an ellipsoid.
\item In case (b), $\Omega_\eps$ has no centre of symmetry.
\item In case (c), $\Omega_\eps$ is not an ellipsoid.
\end{enumerate}
\end{theorem}

\begin{proof}
The first assertions follow from Propositions~\ref{lem:center-bif}
and~\ref{prop:branch-geometry} and the scaling in \eqref{eq:normalized-family}.
A bounded domain has at most one centre of symmetry. For a
$\Gamma$-invariant domain, such a centre must be fixed by $\Gamma$
and hence must be the origin, since $\mathcal H_1^\Gamma=\{0\}$.

(a) The assertion follows from Proposition~\ref{prop:expansions}(iii) below.

(b) If $\Omega_\eps$ were symmetric about the origin, $\rho_\eps$ would
be even. Since $Y$ is odd, this would give $\av{\rho_\eps Y}=0$,
contrary to \eqref{eq:polar-normalisation}.

(c) An ellipsoid invariant under signed permutations of the coordinates
is centred at the origin, and the matrix of its quadratic form is
diagonal with equal diagonal entries. It is therefore a ball, which
Proposition~\ref{prop:branch-geometry} excludes.
\end{proof}

\subsection{Expansions of the shape and of the coefficient}
\label{sec:coefficients}

As in \cite[\S3.2]{CL}, we compute the first corrections from the moment
identities of Lemma~\ref{lem:moments} without expanding the fields. Set
\begin{equation}\label{eq:radial-integrals}
b_\ell(r;k,\kappa):=r^{d-1}\sj_0(kr)\,\sj_\ell(\kappa r),
\qquad
F_\ell(\rho;k,\kappa):=\int_0^\rho b_\ell(r;k,\kappa)\,\dr r.
\end{equation}
Applying \eqref{eq:greens} on $\Omega_\eps$ with $V=v_{k_\eps}$,
$\kappa=\kappa_\eps$ and $\varphi=\sj_\ell(\kappa_\eps r)Z(\omega)$,
we obtain
\begin{equation}\label{eq:radial-moments}
\av{Z\,F_\ell(\rho_\eps;k_\eps,\kappa_\eps)}=0
\qquad\text{for every }Z\in\mathcal H_\ell,\ \ell\ge0.
\end{equation}
Below, $b_\ell$, $b_\ell'$ and $b_\ell''$ denote the values of $b_\ell$
and its first two derivatives with respect to $r$ at
$(r,k,\kappa)=(1,k_*,\kappa_*)$. Since $\sj_m(\kappa_*)=0$, we have
\begin{equation}\label{eq:b-values}
b_m=0,\qquad b_m'=\beta_*\,\sj_0(k_*)\ne0,\qquad
\frac{b_\ell'}{b_\ell}=d-1+\Lambda_*+\Lambda_\ell(\kappa_*)
\quad\text{if }\sj_\ell(\kappa_*)\ne0.
\end{equation}

\begin{proposition}\label{prop:expansions}
Assume \eqref{eq:H-Gamma} with $m\in\{2,3,4\}$.
\begin{enumerate}[\rm(i)]
\item We have $\kappa_\eps=\kappa_*+\kappa^{(1)}\eps+O(\eps^2)$ and
$\sigma_\eps=\sigma_*+\sigma^{(1)}\eps+O(\eps^2)$, where
\begin{equation}\label{eq:slope}
\frac{\kappa^{(1)}}{\kappa_*}=-\frac{\av{Y^3}}{2\av{Y^2}},
\qquad
\frac{\sigma^{(1)}}{\sigma_*}=
\frac{\av{Y^3}}{\av{Y^2}}\,
\frac{\kappa_*^2-k_*^2}{k_*^2+\Lambda_*(\Lambda_*+d-2)},
\end{equation}
and the last denominator equals $-k_*\Lambda_0'(k_*)>0$.
\item In the three cases of Lemma~\ref{lem:invariants}, we have
\begin{equation}\label{eq:Y-moments}
\frac{\av{Y^3}}{\av{Y^2}}=
\begin{cases}
\dfrac{4(d-2)}{(d-1)(d+4)}&\text{in case {\rm(a)}},\\[2mm]
0&\text{in case {\rm(b)}},\\[1mm]
\dfrac{72(d-2)}{(d+2)(d+8)(d+10)}&\text{in case {\rm(c)}}.
\end{cases}
\end{equation}
In particular, $\sigma^{(1)}>0$ in cases (a) and (c) for $d\ge3$.
It vanishes in case (b) for every $d$ and in all three cases for $d=2$.
\item Let $P_\ell$ denote the orthogonal projection of $L^2(\Sph)$ onto
$\mathcal H_\ell$. In case (a), $P_4(Y^2)\ne0$,
\begin{equation}\label{eq:quad-radius}
\rho_\eps=1+\eps Y+
\left(\frac32+\frac{2\kappa_*^2}{d(d+4)}\right)\eps^2 P_4(Y^2)
+O_{C^{4,\alpha}}(\eps^3),
\end{equation}
and $\Omega_\eps$ is not an ellipsoid for all sufficiently small $\eps\ne0$.
\end{enumerate}
\end{proposition}

For $d=2$, we have $Y=\cos2\theta$ and $P_4(Y^2)=\tfrac12\cos4\theta$
in case (a), so \eqref{eq:quad-radius} reduces to \cite[(1.15)]{CL}.

\begin{proof}
Write $\rho_\eps-1=\eps Y+\eps^2 h_2+O(\eps^3)$ as in
\eqref{eq:polar-normalisation}. For $Z\in\mathcal H_\ell$ with $\ell\ge1$, we
have $\av{Z}=0$. Taylor expansion of $F_\ell$ about $\rho=1$ in
\eqref{eq:radial-moments} therefore gives
\begin{equation}\label{eq:radial-taylor}
0=b_\ell(1;k_\eps,\kappa_\eps)\av{(\rho_\eps-1)Z}
+\tfrac12\partial_r b_\ell(1;k_\eps,\kappa_\eps)
\av{(\rho_\eps-1)^2 Z}+O(\eps^3).
\end{equation}

(i) Take $\ell=m$ and $Z=Y$. By \eqref{eq:b-values},
\[
b_m(1;k_\eps,\kappa_\eps)
=\sj_0(k_\eps)\sj_m(\kappa_\eps)
=\frac{\kappa^{(1)}}{\kappa_*}b_m'\eps+O(\eps^2),
\]
and $\av{(\rho_\eps-1)Y}=\eps\av{Y^2}$ by \eqref{eq:polar-normalisation}.
Equating the coefficient of $\eps^2$ in \eqref{eq:radial-taylor} to
zero yields
\[
\frac{\kappa^{(1)}}{\kappa_*}b_m'\av{Y^2}
+\tfrac12 b_m'\av{Y^3}=0,
\]
which gives the formula for $\kappa^{(1)}$. The unnormalised wave
numbers satisfy $\Lambda_0(\tilde k_\eps)=
\Lambda_0(\tilde\kappa_\eps)$, and $R_\eps=1+O(\eps^2)$ by
\eqref{fin}. Hence the coefficient $k^{(1)}$ of $\eps$ in
$k_\eps$ satisfies $\Lambda_0'(k_*)k^{(1)}
=\Lambda_0'(\kappa_*)\kappa^{(1)}$. By the first identity in
\eqref{eq:ck-dprime},
\[
\frac{\sigma^{(1)}}{\sigma_*}
=2\left(\frac{\kappa^{(1)}}{\kappa_*}-\frac{k^{(1)}}{k_*}\right)
=\frac{2\kappa^{(1)}}{\kappa_*}
\left(1-\frac{\kappa_*\Lambda_0'(\kappa_*)}{k_*\Lambda_0'(k_*)}\right)
=\frac{2\kappa^{(1)}}{\kappa_*}
\frac{k_*^2-\kappa_*^2}{k_*^2+\Lambda_*(\Lambda_*+d-2)}.
\]

(ii) In case (b), $Y^3$ is odd. In cases (a) and (c), we use the
spherical moment formula
\begin{equation}\label{eq:sphere-moments}
\left\langle\prod_{i=1}^d\omega_i^{2n_i}\right\rangle
=\frac{\prod_{i=1}^d(2n_i-1)!!}{d(d+2)\cdots(d+2n-2)},
\qquad n=\sum_{i=1}^d n_i,
\end{equation}
where the $n_i$ are non-negative integers and $(-1)!!=1$.
In case (a), this gives
\[
\av{(d\omega_1^2-1)^2}=\frac{2(d-1)}{d+2},
\qquad
\av{(d\omega_1^2-1)^3}=\frac{8(d-1)(d-2)}{(d+2)(d+4)}.
\]
In case (c), setting $W=\sum_{i=1}^d\omega_i^4$, we obtain
\[
\begin{gathered}
\av{W}=\frac3{d+2},\qquad
\av{W^2}=\frac{9d+96}{(d+2)(d+4)(d+6)},\\
\av{W^3}=\frac{27d^2+864d+9504}{(d+2)(d+4)(d+6)(d+8)(d+10)}.
\end{gathered}
\]
Since $Y=W-\av{W}$, this gives
$\av{Y^2}=24(d-1)/((d+2)^2(d+4)(d+6))$ and the ratio in
\eqref{eq:Y-moments}.

(iii) In case (a), the $\Gamma$-invariant spherical harmonics are the
zonal harmonics of even degree with axis $e_1$, one up to scaling for
each even degree. Since $Y^2$ is a polynomial of degree four in
$\omega_1$, it has components only of degrees $0$, $2$ and $4$, and
$P_4(Y^2)\ne0$. For even $\ell\ge4$, we have $\sj_\ell(\kappa_*)\ne0$
by Lemma~\ref{lem:bessel}(iv). Equating the coefficient of $\eps^2$
in \eqref{eq:radial-taylor} to zero gives
\[
b_\ell\av{h_2Z}+\tfrac12 b_\ell'\av{Y^2Z}=0,
\qquad\text{that is,}\qquad
P_\ell h_2=-\frac{b_\ell'}{2b_\ell}P_\ell(Y^2).
\]
Since $h_2$ is $\Gamma$-invariant and $\av{h_2}=\av{h_2Y}=0$, it
follows that $h_2=-\tfrac12(b_4'/b_4)P_4(Y^2)$. By
\eqref{eq:b-values} and \eqref{eq:seed-values},
\[
-\frac{b_4'}{2b_4}
=-\frac12\left(d-1-\frac{\kappa_*^2}d+\frac{\kappa_*^2}{d+4}-(d+2)\right)
=\frac32+\frac{2\kappa_*^2}{d(d+4)}.
\]
This proves \eqref{eq:quad-radius}. If $\Omega_\eps$ were an ellipsoid,
it would be centred at the origin since $-\Id\in\Gamma$. Its inverse
squared polar radius $\rho_\eps^{-2}$ would then be the restriction of
a quadratic form to the sphere, so $P_4(\rho_\eps^{-2})=0$. However,
\eqref{eq:quad-radius} gives
\[
P_4(\rho_\eps^{-2})
=\left(3-2\left(\frac32+\frac{2\kappa_*^2}{d(d+4)}\right)\right)
\eps^2 P_4(Y^2)+O(\eps^3)
=-\frac{4\kappa_*^2}{d(d+4)}\eps^2 P_4(Y^2)+O(\eps^3),
\]
which is non-zero for all sufficiently small $\eps\ne0$.
\end{proof}

\subsection{The planar case}\label{sec:plane}

For $d=2$, the first derivative of $\sigma_\eps$ at $\eps=0$ vanishes
by Proposition~\ref{prop:expansions}. We compute the next term for
$m\in\{2,4\}$. In this case $\sj_\ell=J_\ell$, $\kappa_*=j_{m,1}$,
and the symmetry groups are the dihedral groups $\Dih_2$ and
$\Dih_4$, respectively.

We take $Y(\theta)=\cos(m\theta)$ in both cases. For $m=2$ this
agrees with \eqref{eq:quad-y}. For $m=4$, the generator in
\eqref{eq:cube-y} is
\[
\cos^4\theta+\sin^4\theta-\frac34=\frac14\cos(4\theta).
\]
Thus, if $s$ denotes the parameter in \eqref{eq:polar-normalisation}
for the generator \eqref{eq:cube-y}, the parameter used here and in
Figure~\ref{fig:planar-m4} is $\eps=s/4$.

\begin{proposition}\label{prop:planar}
Let $d=2$, $m\in\{2,4\}$ and $Y(\theta)=\cos(m\theta)$. Then
\begin{equation}\label{eq:quad-planar-material}
\sigma_\eps=\sigma_*+c_m\,\eps^2+O(\eps^4),\qquad
c_m=-\frac{\sigma_*\left(2+3\Lambda_*+\Lambda_{2m}(\kappa_*)\right)
\left(\kappa_*^2-k_*^2\right)}{4\left(k_*^2+\Lambda_*^2\right)}>0.
\end{equation}
For $m=2$,
$c_2=2\sigma_*(2\kappa_*^2+3)(\kappa_*^2-k_*^2)/
\left(3(\kappa_*^4+4k_*^2)\right)$, which is the constant $c_*$
in \cite[(1.16)]{CL}. For $m=4$, the coefficient of $s^2$ in the
parametrisation corresponding to \eqref{eq:cube-y} is therefore $c_4/16$.
\end{proposition}

\begin{proof}
We work with the unnormalised family of Proposition~\ref{lem:center-bif},
for which \eqref{eq:ck-match} holds. Since $\av{Y^3}=0$,
Proposition~\ref{prop:expansions}(i), \eqref{eq:ck-match} and
$R_\eps=1+O(\eps^2)$ give
\[
\tilde r_\eps=1+\eps Y+\eps^2 H+O(\eps^3),\qquad
\tilde k_\eps=k_*+\tilde k^{(2)}\eps^2+O(\eps^3),\qquad
\tilde\kappa_\eps=\kappa_*+\tilde\kappa^{(2)}\eps^2+O(\eps^3).
\]
The moment identities \eqref{eq:radial-moments} also hold for
$(\tilde r_\eps;\tilde k_\eps,\tilde\kappa_\eps)$.
We use the three test functions $Z=\cos(j\theta)$ with $j=0,m,2m$.
Since $Y^2=\tfrac12(1+\cos(2m\theta))$, we have
\[
\av{Y^2H}=\tfrac12 \widehat H_0+\tfrac14 \widehat H_{2m},\qquad
\widehat H_0:=\av{H},\qquad \widehat H_{2m}:=2\av{H\cos(2m\theta)}.
\]

For $j=0$, Green's identity on the unit disk $\D$ applied to
$J_0(k|y|)$ and $J_0(\kappa|y|)$ gives
\[
(\kappa^2-k^2)F_0(1;k,\kappa)
=J_0(k)J_0(\kappa)\left(\Lambda_0(k)-\Lambda_0(\kappa)\right),
\]
as in \cite[Lemma~A.2(d)]{CL}. Thus
$F_0(1;\tilde k_\eps,\tilde\kappa_\eps)=0$ by
\eqref{eq:ck-match}. For $j>0$, the contribution of the unit disk
vanishes upon integration in $\theta$. Comparing the coefficients of
$\eps^2$ in the moments for $j=0$ and $j=2m$ and using
\eqref{eq:b-values}, we obtain
\[
\widehat H_0=-\frac{b_0'}{4b_0}=-\frac{1+2\Lambda_*}{4},\qquad
\widehat H_{2m}=-\frac{b_{2m}'}{4b_{2m}}
=-\frac{1+\Lambda_*+\Lambda_{2m}(\kappa_*)}{4}.
\]
Here $J_{2m}(\kappa_*)\ne0$ by Lemma~\ref{lem:bessel}(iv).

For $j=m$, we have $b_m=0$ and
\[
b_m(1;\tilde k_\eps,\tilde\kappa_\eps)
=\frac{\tilde\kappa^{(2)}}{\kappa_*}\,b_m'\eps^2+O(\eps^3),
\qquad b_m''=(1+2\Lambda_*)b_m',
\]
where the second identity follows from Bessel's equation.
Dividing the coefficient of $\eps^3$ in the moment for $j=m$ by $b_m'$
gives
\[
0=\frac{\tilde\kappa^{(2)}}{\kappa_*}\av{Y^2}
+\av{Y^2H}+\frac{1+2\Lambda_*}{6}\av{Y^4}.
\]
Using $\av{Y^2}=1/2$, $\av{Y^4}=3/8$ and \eqref{eq:ck-match}, we find
\begin{equation}\label{eq:planar-k2}
\frac{\tilde\kappa^{(2)}}{\kappa_*}
=\frac{2+3\Lambda_*+\Lambda_{2m}(\kappa_*)}{8},\qquad
\Lambda_0'(k_*)\,\tilde k^{(2)}=\Lambda_0'(\kappa_*)\,\tilde\kappa^{(2)}.
\end{equation}
Since $\sigma_\eps=\tilde\kappa_\eps^2/\tilde k_\eps^2$,
\eqref{eq:ck-dprime} yields
\[
c_m=2\sigma_*\left(\frac{\tilde\kappa^{(2)}}{\kappa_*}
-\frac{\tilde k^{(2)}}{k_*}\right)
=-2\sigma_*\frac{\tilde\kappa^{(2)}}{\kappa_*}
\frac{\kappa_*^2-k_*^2}{k_*^2+\Lambda_*^2}.
\]
This proves the formula in \eqref{eq:quad-planar-material}. It remains to
show that $2+3\Lambda_*+\Lambda_{2m}(\kappa_*)<0$.

For $m=2$, \eqref{eq:seed-values} gives $\Lambda_*=-\kappa_*^2/2$ and
$\Lambda_4(\kappa_*)=\kappa_*^2/6-4$. Hence
$2+3\Lambda_*+\Lambda_4(\kappa_*)=-(4\kappa_*^2+6)/3<0$,
which also gives the stated value of $c_2$.

For $m=4$, put $X=\kappa_*^2=j_{4,1}^2$. The function
$\sqrt r\,J_4(\kappa_*r)$ is a Dirichlet eigenfunction of
$-\partial_r^2+63/(4r^2)$ on $(0,1)$. Thus
$X>\pi^2+63/4>24$. Testing the Rayleigh quotient in the proof of
Lemma~\ref{lem:bessel}(iv) with $f(r)=r^4(1-r^2)^2$ gives $X\le60$.
Starting from $J_4(\kappa_*)=0$, the recurrences in
\eqref{eq:mode-recur} give
\[
\Lambda_*=-\frac{X(24-X)}{48-8X},\qquad
\Lambda_8(\kappa_*)=\frac{X(120-X)}{1680-24X}-8.
\]
Consequently,
\[
2+3\Lambda_*+\Lambda_8(\kappa_*)
=-\frac{(X-24)(X-60)(X+12)-9720}{3(X-70)(X-6)}<0
\]
for $24\le X\le60$.

Finally, the rotation through $\pi/m$ normalises $\Dih_m$ and maps $Y$ to
$-Y$. By the equivariance in Proposition~\ref{lem:gauge}, the local
uniqueness in Proposition~\ref{lem:center-bif} and \eqref{fin}, it maps the
member of the family with parameter $\eps$ to the one with parameter $-\eps$.
Hence $\sigma_{-\eps}=\sigma_\eps$, and the remainder in
\eqref{eq:quad-planar-material} is $O(\eps^4)$ by analyticity.
\end{proof}

\begin{proposition}\label{prop:CL}
For $d=2$ and $m=2$, the family \eqref{eq:normalized-family} coincides,
for small $\eps$, with that of \cite[Theorem~1.2]{CL}.
\end{proposition}

\begin{proof}
To apply the
local uniqueness assertion of Proposition~\ref{lem:center-bif}, we
also need to show that the field variable $p$ tends to zero.  To this end, fix $0<\alpha'<\alpha$. The unnormalised domains in
\cite[Proposition~2.7]{CL} are $\Dih_2$-invariant, their wave
numbers satisfy \eqref{eq:ck-match}, and their conformal maps converge
to the identity in $C^{4,\alpha}$. Reparametrising the boundary by its
polar angle, we may therefore write these domains as $\Bd_h$ with
$h\to0$ in $C^{4,\alpha'}$ and $\kappa\to\kappa_*$. Indeed, the
boundary angle map converges to the identity in $C^{4,\alpha}$ and its
derivative stays bounded away from zero.

For these domains, let $w$ solve \eqref{eq:clamped} with $V=v_k$
and set $W=w\circ\Phi_h$. By Remark~\ref{rem:converse} with exponent $\alpha'$,
$W\in C^{5,\alpha'}(\overline{\Bd})$. Set
$T_{h,\kappa}z:=A_h:\Hess z+\kappa^2z$ and $T_*=T_{0,\kappa_*}=\Delta+\kappa_*^2$.
For every $z\in C^{5,\alpha'}(\overline{\Bd})$ with
$z=\partial_\nu z=0$ on $\Sph$, we claim that
\[
\|z\|_{5,\alpha'}\le C\|T_*z\|_{3,\alpha'}.
\]
The Dirichlet Schauder estimate gives this bound with an additional
term $C\|z\|_0$ on the right. If the claim failed, a sequence of
clamped functions of unit $C^{5,\alpha'}$ norm with $T_*z_j\to0$ in
$C^{3,\alpha'}$ would have a subsequence converging in $C^2$ to a
solution of $T_*z=0$ with zero Cauchy data. This solution is zero by
Cauchy uniqueness, contradicting the Schauder estimate. Since
$T_{h,\kappa}\to T_*$ in operator norm from $C^{5,\alpha'}$ to
$C^{3,\alpha'}$, the estimate holds uniformly with $T_{h,\kappa}$ in
place of $T_*$ for small $h$ and $\kappa$ close to $\kappa_*$.

Apply this estimate to $z=W-w_0(\cdot;\kappa)$, which has zero Cauchy
data. By \eqref{eq:pullback} and \eqref{eq:diskcurve},
\[
T_{h,\kappa}z
=S_\kappa\circ\Phi_h-S_\kappa+(\Id-A_h):\Hess w_0(\cdot;\kappa)
\longrightarrow0\quad\text{in }C^{3,\alpha'}.
\]
Thus $p=z-B_\kappa h\to0$ in $C^{5,\alpha'}$ by
Lemma~\ref{lem:lift-regularity}. Uniqueness for the Cauchy problem
and the equivariance of $\Phi_h$ and the lift imply that $p$ is
$\Dih_2$-invariant. Hence, by Remark~\ref{rem:converse}, the triples
$(p,h;\kappa)$ are zeros of $\Fcal$ converging to $(0,0;\kappa_*)$
in the spaces with exponent $\alpha'$. Proposition~\ref{lem:center-bif} applies with this exponent. The
branch constructed with exponent $\alpha$ lies in the same spaces by
continuous inclusion. Since the domains in \cite{CL} are not disks
for non-zero parameter, local uniqueness places both families on the
same bifurcating branch. After normalisation, both use the coefficient
of $\cos(2\theta)$ in \eqref{eq:polar-normalisation} as parameter,
which proves the assertion.
\end{proof}

\begin{proof}[Proof of Theorem~\ref{thm:finite-overview}]
For $m=2,3,4$, respectively, take the groups in cases (a), (b) and (c)
of Lemma~\ref{lem:invariants}. Use the generators given there, with the
planar normalisation $Y=\cos(4\theta)$ when $(d,m)=(2,4)$.
The first three assertions follow from Theorem~\ref{thm:branches} and
\eqref{eq:normalized-family}, since rescaling the generator only reparametrises
the branch. For $m\in\{2,4\}$ and $d\ge3$,
Proposition~\ref{prop:expansions} gives $\sigma^{(1)}>0$.
The inverse function theorem therefore shows that the values of
$\sigma_\eps$ for $0<|\eps|<\eps_0$ cover a punctured neighbourhood of
$\sigma_*$. For $m\in\{2,4\}$ and $d=2$,
Proposition~\ref{prop:planar} and analyticity give
$\sigma_\eps'=2c_m\eps+O(\eps^2)>0$ for all sufficiently small
$\eps>0$. Hence the values of $\sigma_\eps$ cover an interval
$(\sigma_*,\sigma_*+\delta)$ with $\delta>0$, as in the proof of
\cite[Corollary~1.5]{CL}. The last assertion follows from
Proposition~\ref{prop:CL}.
\end{proof}

%%%%%%%%%%%%%%%%%%%%%%%%%%%%%%%%%%%%%%%%%%%%%%%%%%%%%%%%%%%%%%%%
\section{Continuation from Schiffer domains}\label{sec:results}
In this section we develop a general continuation theory for
non-scattering domains starting from Schiffer domains. This provides
a common framework for the proofs of Theorems~\ref{thm:main}
and~\ref{thm:two-planar}. The main difficulty arises from the lack
of invertibility of the linearised operator at a Schiffer solution.
We overcome this difficulty by means of a Lyapunov--Schmidt reduction,
exploiting the freedom to translate and rotate the domain. A key
feature of our analysis is the uniformity of the estimates with
respect to the index of the critical sphere, which allows us to
construct infinitely many non-scattering domains for the same
incident wave and the same prescribed coefficient $\sigma$.
The continuation results are also of independent interest, as they
apply to general Schiffer domains satisfying the non-degeneracy
condition \eqref{eq:ND}, without requiring any symmetry assumptions
on the domain.

We fix a Schiffer solution $(D,\phi,\mu)$ in the sense of
\eqref{eq:schiffer}. Throughout this section and the next two, we assume
that $D$ is bounded, has connected exterior and real-analytic boundary,
and has its centroid at the origin. By elliptic regularity, $\phi$ is
real analytic up to $\partial D$. Setting $w_0:=\phi-1$, we obtain
\begin{equation}\label{eq:w0}
\begin{cases}
(\Delta+\mu)w_0=-\mu&\text{in }D,\\
w_0=\partial_\nu w_0=0&\text{on }\partial D,
\end{cases}
\qquad
\Hess w_0=-\mu\,\nu\otimes\nu
\quad\text{on }\partial D.
\end{equation}
Indeed, since $\nabla w_0=0$ on $\partial D$, the Hessian vanishes on
tangent vectors, and the equation determines its normal component.
Thus \eqref{eq:w0} is the limiting problem in \eqref{eq:clamped} with
$D'=D$, $\kappa^2=\mu$, $k=0$ and $V\equiv1$.

We fix $\kappa=\sqrt\mu$. For small $k>0$ we seek domains
$\Omega=x_0+RD_h$ with coefficient $\sigma=\mu/k^2$ that are
non-scattering for $v_k$. Here $x_0$ is the image of the reference
origin under the rigid motion. Since $D$ has centroid zero, the
centroid of $\Omega$ is $x_0+O(\|h\|_{4,\alpha})$, as follows by
changing variables from $D_h$ to $D$ using $\Phi_h$.
We apply \S\ref{sec:lift} with the data
\begin{equation}\label{eq:schiffer-data}
\kappa_\lambda^2=\mu,\qquad w_0=\phi-1,\qquad
S_\lambda=(k^2-\mu)V,\qquad C_\lambda=-\mu,
\end{equation}
where $V$ depends on $k$ and on parameters describing the placement of
the domain. Since $w_0$ is independent of these parameters, we write
$B_0h:=\nabla w_0\cdot E_h$ for the lift in \eqref{eq:lift}.
At $k=0$ we have $V\equiv1$, so \eqref{eq:w0} gives the hypothesis
of \eqref{eq:gauge-derivative}.

A \emph{symmetry group} of $(D,\phi,\mu)$ is a closed subgroup
$\Gamma\subset O(d)$ such that $\gamma D=D$ and $\phi\circ\gamma=\phi$ for
every $\gamma\in\Gamma$. A superscript $\Gamma$ denotes the subspace of
$\Gamma$-invariant elements.

\subsection{Rigid motions and the Dirichlet eigenspace}\label{sec:facts}

Let $E_\mu$ be the real Dirichlet eigenspace of $-\Delta$ on $D$ at
$\mu$, and let $\Pi:L^2(D)\to E_\mu$ be the orthogonal projection.
A Killing field on $\R^d$ is a vector field of the form
$\xi(y)=c+My$, where $c\in\R^d$ and $M\in\so(d)$. We set
\begin{equation}\label{eq:psi-xi}
\psi_\xi:=\xi\cdot\nabla\phi,
\end{equation}
and write $\psi_c$ and $\psi_M$ for the translation and rotation modes
corresponding to $\xi(y)=c$ and $\xi(y)=My$, respectively. Let $\Tcal$
denote the image of the linear map $\xi\mapsto\psi_\xi$, and let
\[
\cI:=\int_D y\otimes y\,\dr y
\]
be the second-moment tensor of $D$ about its centroid.

\begin{lemma}\label{lem:modes}
\begin{enumerate}[\rm(i)]
\item For every $g\in C^2(\overline D)$,
\begin{equation}\label{eq:general-moment}
\mu\int_D\phi\, g\,\dr y=\int_D(1-\phi)\Delta g\,\dr y .
\end{equation}
In particular, $\int_D\phi\, g\,\dr y=0$ if $g$ is harmonic, and
\begin{equation}\label{eq:moments-phi}
\int_D(1-\phi)\,\dr y=|D|,\qquad\int_D(1-\phi)\,y\,\dr y=0,\qquad
\int_D(1-\phi)\,y\otimes y\,\dr y=\cI-\frac{2|D|}{\mu}\,\Id .
\end{equation}
\item $\Tcal\subset E_\mu$, and
$\partial_\nu\psi_\xi=-\mu\,\xi\cdot\nu$ on $\partial D$. If
$\psi_\xi=0$, then $c=0$ and the flow of $\xi$ preserves $D$ and $\phi$.
In particular, $c\mapsto\psi_c$ is injective, and $\dim\Tcal\ge d$.
\item For $f\in C^1(\overline D)$ and every Killing field $\xi$,
\begin{equation}\label{eq:pairing}
\int_D f\,\psi_\xi\,\dr y=\int_D(1-\phi)\,\xi\cdot\nabla f\,\dr y .
\end{equation}
\item The operator
\begin{equation}\label{eq:L-schiffer}
L:\Xcal\to\Ycal,\qquad
L(q,b)=\left((\Delta+\mu)q,\ \partial_\nu q|_{\partial D}-\mu b\right)
\end{equation}
has kernel $\{(\psi,\mu^{-1}\partial_\nu\psi):\psi\in E_\mu\}$ and range
$\{(G,g)\in\Ycal:\Pi G=0\}$. For $\psi=\psi_\xi$, the second component of
the kernel element is $-\xi\cdot\nu$. The spaces $\Xcal$ and $\Ycal$ are defined in \eqref{space2}.
\end{enumerate}
\end{lemma}

\begin{proof}
(i) Green's identity and the two boundary conditions in
\eqref{eq:schiffer} give \eqref{eq:general-moment}. The identities
\eqref{eq:moments-phi} follow by taking $g=1$, $g=y_i$ and $g=y_iy_j$, and
using that the centroid of $D$ is at the origin.

(ii) The operator $\xi\cdot\nabla$ commutes with $\Delta$, and
$\nabla\phi=0$ on $\partial D$, so $\psi_\xi\in E_\mu$. The formula for
$\partial_\nu\psi_\xi$ follows from \eqref{eq:w0}. If $\psi_\xi=0$,
then $\xi$ is tangent to $\partial D$. Its flow preserves $D$ and hence
fixes the centroid. Differentiating at time zero gives $c=\xi(0)=0$.
The flow also preserves $\phi$ since $\xi\cdot\nabla\phi=0$.

(iii) Integrate $\operatorname{div}\left((\phi-1)f\xi\right)$ over $D$ and
use $\operatorname{div}\xi=0$.

(iv) By Green's identity, $(\Delta+\mu)q$ is orthogonal to $E_\mu$
for every $q\in\Pcal$. Conversely, if $G\perp E_\mu$, the Fredholm
alternative and Schauder regularity give a unique solution
$q\in\Pcal$ of \eqref{eq:linear-dirichlet} with $\kappa^2=\mu$ and
$q\perp E_\mu$. The boundary equation then gives
$b=\mu^{-1}(\partial_\nu q-g)$. For $(G,g)=(0,0)$ the solutions are
precisely the pairs $(q,\mu^{-1}\partial_\nu q)$ with $q\in E_\mu$.
\end{proof}

The Schiffer solution corresponds to $(p,h)=(0,0)$ at $k=0$.
Since $\kappa_\lambda^2=\mu$ and $C_\lambda=-\mu$ by
\eqref{eq:schiffer-data}, it follows from
\eqref{eq:gauge-derivative} that the operator $L$ in
\eqref{eq:L-schiffer} is the Fr\'echet derivative of $\Fcal$ defined by \eqref{eq:F}
with respect to $(p,h)$ at this solution. By Lemma~\ref{lem:modes}(iv), the flow of $-\xi$
gives the kernel element $(\psi_\xi,-\xi\cdot\nu)$. Thus the
non-degeneracy condition \eqref{eq:ND} is equivalent to $\Tcal=E_\mu$.
It means that at fixed $\mu$ every element of the kernel is generated
by an infinitesimal rigid motion.

\begin{lemma}\label{lem:moment-extra}
We have
\begin{equation}\label{eq:projections}
\Pi 1=\Pi\phi=0,\qquad \Pi(y_i)=\frac{2}{\mu}\,\partial_i \phi,\qquad
\int_D \phi^2\,\dr y=\frac d2\,|D|,
\end{equation}
and, for $1\le i,j\le d$ and $M\in\so(d)$,
\begin{equation}\label{eq:translation-gram}
\int_D\partial_i \phi\,\partial_j \phi\,\dr y
=\frac{\mu|D|}{2}\,\delta_{ij},\qquad
\int_D\partial_i \phi\ \psi_M\,\dr y=0 .
\end{equation}
\end{lemma}

\begin{proof}
The functions $w_0$, $y\cdot\nabla \phi$ and $y_iw_0$ vanish on
$\partial D$, and
\[
(\Delta+\mu)w_0=-\mu,\qquad
(\Delta+\mu)(y\cdot\nabla \phi)=-2\mu \phi,\qquad
(\Delta+\mu)(y_iw_0)=-\mu y_i+2\partial_i \phi .
\]
By Green's identity, the left-hand sides are orthogonal to $E_\mu$.
Since $\partial_i\phi\in E_\mu$, this gives the projection formulas.
Pairing the second equation with $w_0$ and using the first, we obtain
\[
2\int_D\phi^2\,\dr y=\int_D y\cdot\nabla\phi\,\dr y
=d\int_D(1-\phi)\,\dr y=d|D|.
\]
Finally, \eqref{eq:pairing} with $f=y_i$ and
\eqref{eq:moments-phi} give
$\int_Dy_i\,\partial_j \phi\,\dr y=|D|\delta_{ij}$ and
$\int_Dy_i\,\psi_M\,\dr y=0$. Since only $\Pi(y_i)$ contributes to these
integrals, \eqref{eq:translation-gram} follows.
\end{proof}

\begin{remark}\label{rem:nd}
A bounded planar domain with smooth boundary and connected exterior that is invariant
under a non-trivial one-parameter group of rotations is a disk.
If a planar Schiffer domain has connected exterior and is not a disk, Lemma~\ref{lem:modes}(ii) implies
that $\dim\Tcal=3$. Hence
$\dim E_\mu\ge3$, with equality if and only if \eqref{eq:ND} holds.
\end{remark}

\subsection{The reduced equation}\label{sec:reduction}

Let $\mathcal K$ be a compact subset of a finite-dimensional
real-analytic parameter manifold. We use local coordinates for the
parameter $\pi$ when applying the implicit function theorem. Suppose
that $V=V(y;k,\pi)$ is real valued and jointly real analytic for $y$ in
a neighbourhood of $\overline D$, $|k|<k_1$ and $\pi$ in a neighbourhood
of $\mathcal K$, and that
\begin{equation}\label{eq:admissible}
(\Delta_y+k^2)V=0,\qquad V(\,\cdot\,;0,\pi)\equiv1 .
\end{equation}
For example, with $z=kx_0$ and $\pi=(z,R)$, \eqref{eq:V} becomes
$V(y;k,\pi)=v_1(z+kRy)/v_1(z)$, where we restrict $z$ to a compact
subset of $\{v_1\ne0\}$. A second example is the field
\eqref{eq:sphere-V} of \S\ref{sec:profile}, with $\pi=(\delta,\tau,\bb)$.

Let $\Fcal=(\Fcal_1,\Fcal_2)$ be the map in \eqref{eq:F} for the data
\eqref{eq:schiffer-data}, with $\lambda=(k,\pi)$. We remove the kernel
of the linearised problem by restricting the field variable to
\[
\Pcal_\perp:=\{p\in\Pcal:\Pi p=0\}.
\]

\begin{proposition}\label{prop:projected}
There exist $k_0>0$, a neighbourhood $\mathcal V$ of $\mathcal K$
and a neighbourhood $\mathcal U$ of $(0,0)$ in
$\Pcal_\perp\times C^{4,\alpha}(\partial D;\R)$ such that,
for $|k|<k_0$ and $\pi\in\mathcal V$, the system
\begin{equation}\label{eq:projected}
(\Id-\Pi)\Fcal_1(p,h;k,\pi)=0,\qquad \Fcal_2(p,h;k,\pi)=0
\end{equation}
has a unique solution $(p,h)$ in $\mathcal U$. This solution
depends real analytically on $(k,\pi)$ and vanishes at $k=0$. Set
\begin{equation}\label{eq:beta}
\beta(k,\pi):=\Pi\Fcal_1(p,h;k,\pi)\in E_\mu .
\end{equation}
Then $w=(w_0+p+B_0h)\circ\Phi_h^{-1}$ satisfies
\begin{equation}\label{eq:defect}
\begin{cases}
(\Delta+\mu)w=(k^2-\mu)V+\beta\circ\Phi_h^{-1}&\text{in }D_h,\\
w=\partial_{\nu_h}w=0&\text{on }\partial D_h.
\end{cases}
\end{equation}
If $\Gamma$ is a symmetry group of $(D,\phi,\mu)$ and $V(\,\cdot\,;k,\pi)$
is $\Gamma$-invariant, then so are $p$ and $h$, and
$\beta(k,\pi)\in E_\mu^\Gamma$.
\end{proposition}

\begin{proof}
The eigenfunctions in $E_\mu$ are smooth up to $\partial D$, so
$\Pi$ is bounded on $C^{3,\alpha}(\overline D)$. By
Proposition~\ref{lem:gauge}, the left-hand side of \eqref{eq:projected}
defines a real-analytic map into
$(\Id-\Pi)C^{3,\alpha}(\overline D)\times C^{4,\alpha}(\partial D)$.
It vanishes at $(p,h;k)=(0,0;0)$ for every $\pi$. By
\eqref{eq:gauge-derivative} and Lemma~\ref{lem:modes}(iv), its derivative
in $(p,h)$ there is the restriction of $L$ to
$\Pcal_\perp\times C^{4,\alpha}(\partial D)$, an isomorphism onto this
target space. The analytic implicit function theorem gives a locally
unique solution. By compactness of $\mathcal K$ and local uniqueness,
these solutions agree on overlaps and may be taken on uniform
neighbourhoods.

By \eqref{eq:projected} and \eqref{eq:beta}, $\Fcal_1=\beta$ and
$\Fcal_2=0$. The pullback identity \eqref{eq:pullback} and the
equivalence of the boundary conditions in the proof of
Proposition~\ref{lem:gauge} give \eqref{eq:defect}. Finally, $\Pi$
commutes with the action of $\Gamma$, since $\Gamma$ preserves $E_\mu$
and acts orthogonally on $L^2(D)$. Equivariance of $\Fcal$ and uniqueness
now give the symmetry assertion.
\end{proof}
We call $\beta$ in \eqref{eq:beta} the \emph{residual}.
If $\beta(k,\pi)=0$ for some $k>0$, then \eqref{eq:defect} reduces to
the clamped problem \eqref{eq:clamped} with $D'=D_h$ and $\kappa^2=\mu$.
When $V$ has the form \eqref{eq:V}, this gives a domain $x_0+R D_h$
that is non-scattering for $v_k$.
Since $\beta$ takes values in the finite-dimensional space $E_\mu$, the
equation $\beta=0$ is a finite system. The next proposition gives its
leading part.

\begin{proposition}\label{prop:leading}
Suppose that, uniformly for $\pi$ near $\mathcal K$,
\[
V=1+k^2 V_2+O_{C^{3,\alpha}(\overline D)}(k^3),\qquad
V_2(y)=a+\tilde{\mathsf g}\cdot y+\tfrac12 y^\top\mathsf H y,
\]
where $a\in\R$, $\tilde{\mathsf g}\in\R^d$ and the symmetric matrix
$\mathsf H$ depend on $\pi$. Then $p$ and $h$ are $O(k^2)$ in their
respective spaces, and $\beta=k^2\hat\beta$ with $\hat\beta$ real
analytic in $(k,\pi)$. We have $\hat\beta(0,\pi)=\mu\,\Pi V_2$ and,
for every Killing field $\xi(y)=c+My$,
\begin{equation}\label{eq:leading}
\int_D\hat\beta(0,\pi)\,\psi_\xi\,\dr y
=\mu\left(|D|\,c\cdot\tilde{\mathsf g}
-\tfrac12\tr\left(M[\mathsf H,\cI]\right)\right),
\end{equation}
where $[\mathsf H,\cI]=\mathsf H\cI-\cI\mathsf H$.
\end{proposition}

\begin{proof}
We have $\Fcal(0,0;k,\pi)=\left((\mu-k^2)V-\mu,\,0\right)$, whose
derivative in $k$ vanishes at $k=0$. Differentiating
\eqref{eq:projected} in $k$ at $k=0$ and using the invertibility of the
linearisation gives $\partial_kp=\partial_kh=0$ there, so $p,h=O(k^2)$.
By joint analyticity, the expansion of $V$ also holds in
$C^{4,\alpha}(\overline D)$. By \eqref{eq:L-general}, the derivative
of $\Fcal_1$ in $(p,h)$ at $(0,0;k,\pi)$ is
\[
(q,b)\longmapsto(\Delta+\mu)q+(\mu-k^2)E_b\cdot\nabla V.
\]
The first term is orthogonal to $E_\mu$, and the second is
$O(k^2)\|b\|_{4,\alpha}$ in $C^{3,\alpha}(\overline D)$.
Taylor expansion in $(p,h)$ thus gives
\begin{equation}\label{eq:beta-expansion}
\beta=(\mu-k^2)\,\Pi(V-1)+O(k^4),
\end{equation}
since $\Pi1=0$ by \eqref{eq:projections}. Analyticity now gives the
factorisation and the asserted value of $\hat\beta(0,\pi)$. The constant
$a$ makes no contribution. By \eqref{eq:pairing} and
\eqref{eq:moments-phi},
\[
\int_DV_2\,\psi_\xi\,\dr y
=\int_D(1-\phi)\,(c+My)\cdot(\tilde{\mathsf g}+\mathsf H y)\,\dr y
=|D|\,c\cdot\tilde{\mathsf g}+\tr\left(M^\top\mathsf H\cI\right),
\]
since $\tr(M^\top\mathsf H)=0$. Finally,
$\tr(M^\top\mathsf H\cI)=-\tfrac12\tr(M[\mathsf H,\cI])$, because $M$ is
skew-symmetric and both $\mathsf H$ and $\cI$ are symmetric.
\end{proof}

For the field \eqref{eq:V} with $\pi=(kx_0,R)$, the first-order term
in \eqref{eq:V-expansion} has a direct interpretation. Differentiating
\eqref{eq:beta} at $k=0$ with $\pi$ fixed and using
$\Pi(\Delta+\mu)q=0$ gives
\[
\partial_k\beta(0,\pi)=\mu\,\Pi(\mathsf g\cdot y),\qquad
\int_D\partial_k\beta(0,\pi)\,\psi_c\,\dr y
=\mu|D|\,c\cdot\mathsf g .
\]
Thus $\beta=0$ for small $k>0$ requires $\mathsf g=O(k)$, so that
$|\nabla v_k(x_0)|=O(k^2)$ on the compact parameter sets considered
above. In particular, every limit point of $kx_0$ is a critical point
of $v_1$. When $\mathsf g=k\tilde{\mathsf g}+O(k^2)$ and the expansion
of Proposition~\ref{prop:leading} holds, the leading translation and
rotation equations are $\tilde{\mathsf g}=0$ and $[\mathsf H,\cI]=0$,
respectively.

We next derive an exact identity relating the symmetries of the
incident field to the residual.

\begin{lemma}\label{lem:noether}
Let $D'$ be a bounded $C^2$ domain, and let $w\in C^2(\overline{D'})$
satisfy $(\Delta+\mu)w=f+\tilde\beta$ in $D'$ and
$w=\partial_\nu w=0$ on $\partial D'$, with
$f\in C^1(\overline{D'})$. Then, for every Killing field $\xi$,
\begin{equation}\label{eq:noether-general}
\int_{D'}\tilde\beta\ \xi\cdot\nabla w\,\dr y
=\int_{D'}w\ \xi\cdot\nabla f\,\dr y.
\end{equation}
In particular, in the situation of \eqref{eq:defect}, if
$\xi\cdot\nabla V=0$ then
\begin{equation}\label{eq:noether}
\int_{D_h}\left(\beta\circ\Phi_h^{-1}\right)\,\xi\cdot\nabla w\,\dr y=0.
\end{equation}
\end{lemma}

\begin{proof}
Multiply the equation by $\xi\cdot\nabla w$ and integrate over $D'$.
Since $w$ and $\nabla w$ vanish on $\partial D'$ and
$\operatorname{div}\xi=0$,
\[
\int_{D'}\Delta w\ \xi\cdot\nabla w\,\dr y
=-\int_{D'}\nabla w\cdot (D\xi)^\top\nabla w\,\dr y
-\frac12\int_{D'}\xi\cdot\nabla|\nabla w|^2\,\dr y=0,
\]
because $D\xi$ is skew-symmetric. Similarly,
$\int_{D'}w\,\xi\cdot\nabla w\,\dr y=\tfrac12\int_{D'}\xi\cdot\nabla(w^2)\,\dr y=0$.
The remaining terms give \eqref{eq:noether-general} after one more
integration by parts.
\end{proof}

To see which equations this identity eliminates, regard the left-hand
side of \eqref{eq:noether} as a linear functional of $q\in E_\mu$ in
place of $\beta$. If $\xi=\xi(k)$ tends to $\xi_0$ as $k\to0$, pulling
the integral back to $D$ shows that the functional converges to
$q\mapsto\int_D q\,\psi_{\xi_0}\,\dr y$. Thus symmetries of $V$ whose
limiting modes are linearly independent give the same number of
independent constraints on $\beta$ for small $k$. For a one-parameter
group of rotations preserving $D$ and $\phi$, the limiting mode is
zero, so the argument gives no independent constraint.

\medskip

At the origin the radial incident field is invariant under $O(d)$. In a suitable symmetry class, this can force the residual to vanish.
\begin{theorem}\label{thm:centre-sym}
Let $\Gamma$ be a symmetry group of $(D,\phi,\mu)$ such that
$E_\mu^\Gamma=\{0\}$. Then there exist $k_0>0$ and a real-analytic map
$k\mapsto h(k)\in C^{4,\alpha}(\partial D;\R)^\Gamma$, $|k|<k_0$, even in
$k$, with $\|h(k)\|_{4,\alpha}=O(k^2)$, such that for $0<k<k_0$ the domain
$D_{h(k)}$ with the coefficient $\sigma=\mu/k^2$ is non-scattering for
the incident wave $v_k$. Its boundary is real analytic.
\end{theorem}

\begin{proof}
Take $x_0=0$ and $R=\Id$. Then $V(y)=v_k(y)=\sj_0(k|y|)$ is
$\Gamma$-invariant, depends analytically on $k^2$ and satisfies
\eqref{eq:admissible}. Proposition~\ref{prop:projected} gives
$\beta\in E_\mu^\Gamma=\{0\}$. Thus \eqref{eq:defect} yields
\eqref{eq:clamped} with $D'=D_h$ and $\kappa^2=\mu$. By uniqueness,
$h$ is even in $k$, so $h(0)=0$ implies $h=O(k^2)$.
Since $(k^2-\mu)V\to-\mu$ uniformly near $\overline D$, the boundary
is real analytic by Proposition~\ref{lem:geometry}(iii).
\end{proof}

The same conclusion holds for a translated domain $x_0(k)+D_{h(k)}$
if $E_\mu^\Gamma$ is spanned by derivatives of $\phi$ along
$\Gamma$-invariant Killing fields. Indeed, let $F$ be the subspace of
$\R^d$ fixed by $\Gamma$. For $x_0\in F$ near zero and $R=\Id$, the field
\[
V(y)=\frac{v_k(x_0+y)}{v_k(x_0)}
=1-\frac{k^2}{d}\left(x_0\cdot y+\tfrac12|y|^2\right)+O(k^4)
\]
is $\Gamma$-invariant and even in $k$. For $c\in F$,
\eqref{eq:leading} gives
$\int_D\hat\beta(0,x_0)\psi_c\,\dr y=-\mu|D|\,c\cdot x_0/d$.
The residual is even in $k$ by uniqueness.
The implicit function theorem on $F$ therefore gives an even
real-analytic $x_0(k)=O(k^2)$ for which all these translation
pairings vanish. For each $M\in\so(d)$ commuting with $\Gamma$,
the field $\xi(y)=M(y+x_0(k))$ preserves $V$. By
Lemma~\ref{lem:noether}, the corresponding functionals vanish on
$\beta$. At $k=0$ these functionals and the translation pairings
span the dual of $E_\mu^\Gamma$ by hypothesis, since an invariant
Killing field has $c\in F$ and $M$ commuting with $\Gamma$.
They continue to span it for small $k$, so $\beta=0$. The conclusions
for $h$ and the boundary follow as in Theorem~\ref{thm:centre-sym}.

\subsection{The incident wave near a critical sphere}\label{sec:profile}
To obtain estimates uniform in the index $n$ of the critical sphere,
we use $\tau=1/a_n$, the reciprocal of the rescaled radius, as a parameter. By
Lemma~\ref{lem:bessel}(iii), these values lie in the compact interval
\[
I:=[0,1/a_1]
\]
and accumulate only at $\tau=0$. For $\tau\in I$, let $f_\tau$ be the local
solution of the initial value problem
\begin{equation}\label{eq:profile}
f_\tau''(s)+\frac{(d-1)\tau}{1+\tau s}f_\tau'(s)+f_\tau(s)=0,
\qquad f_\tau(0)=1,\quad f_\tau'(0)=0.
\end{equation}
By the radial equation in Lemma~\ref{lem:bessel}(i),
\begin{equation}\label{eq:profile-values}
f_{1/a_n}(s)=\frac{\sj_0(a_n+s)}{\sj_0(a_n)},\qquad f_0(s)=\cos s .
\end{equation}
Fix a unit vector $\be\in\Sph$. For $k>0$ place the body at
\begin{equation}\label{eq:x0-sphere}
x_0=\frac{a_n+\delta}{k}\,\be
\end{equation}
with $|\delta|$ small. Thus $\delta/k$ is the signed radial displacement
of $x_0$ from the sphere $\{|x|=a_n/k\}$. Let
\begin{equation}\label{eq:body-direction}
\bb:=R^\top\be\in\Sph
\end{equation}
be the radial direction expressed in the coordinates of the body, and write
$y_\bb:=\bb\cdot y$. For $\tau\in I$ we define
\begin{equation}\label{eq:sphere-V}
\begin{gathered}
Q_\tau:=1+2\tau(\delta+ky_\bb)+\tau^2|\delta \bb+ky|^2,\qquad
\varrho_\tau:=\frac{2(\delta+ky_\bb)+\tau|\delta \bb+ky|^2}{1+\sqrt{Q_\tau}},\\
V(y;k,\delta,\tau,\bb):=\frac{f_\tau(\varrho_\tau)}{f_\tau(\delta)}.
\end{gathered}
\end{equation}

\begin{lemma}\label{lem:profile}
Let $K\subset\R^d$ be compact. For $\tau\in I$, $\bb\in\Sph$ and
$|k|,|\delta|$ sufficiently small, the following assertions hold on a
neighbourhood of $K$, with the bounds on $|k|$ and $|\delta|$
independent of $\tau$ and $\bb$.
\begin{enumerate}[\rm(i)]
\item The field $V$ in \eqref{eq:sphere-V} satisfies $(\Delta_y+k^2)V=0$.
For $\tau=1/a_n$ and $k>0$, it is the normalised incident field
\eqref{eq:V} with $x_0$ given by \eqref{eq:x0-sphere} and
$R^\top\be=\bb$. For $\tau=0$,
$V(y)=\cos(\delta+ky_\bb)/\cos\delta$.
\item The field $V$ is jointly real analytic in $(y,k,\delta,\tau,\bb)$,
with $\tau$ in a neighbourhood of $I$ and $\bb$ in local coordinates on
$\Sph$. It extends holomorphically in $y$ to a common complex
neighbourhood of $K$, and $V\equiv1$ at $k=0$.
\item The expansion \eqref{eq:V-expansion} holds with
\begin{equation}\label{eq:sphere-data}
\mathsf g=\frac{f_\tau'(\delta)}{f_\tau(\delta)}\,\bb
=-\delta\,\bb+O(\delta^2),
\qquad \mathsf H=-\bb\otimes\bb+O(\delta),
\end{equation}
uniformly in $\tau$ and $\bb$. If $\delta=O(k^2)$, then
\begin{equation}\label{eq:V-cubic}
V=1-\tfrac12 k^2 y_\bb^2-k\delta\, y_\bb
+k^3\tau\, C_\bb(y)+O(k^4),\qquad
C_\bb(y):=\tfrac16\left((d+2)y_\bb^3-3y_\bb |y|^2\right),
\end{equation}
where $C_\bb$ is harmonic. The remainder is uniform in $\tau$ and $\bb$
and the estimate holds in $C^{4,\alpha}$ on any fixed closed ball
contained in the neighbourhood under consideration.
\item The field $V$ is invariant under every orthogonal transformation
fixing $\bb$, and
\begin{equation}\label{eq:sphere-sym-fields}
\xi_t\cdot\nabla V=0,\qquad
\xi_t(y):=t+\frac{k\tau}{1+\tau\delta}
\left(y_\bb\, t-(t\cdot y)\,\bb\right),
\end{equation}
for every $t\in\R^d$ with $t\perp\bb$.
\end{enumerate}
\end{lemma}

\begin{proof}
(i) Write $u=(1+\tau\delta)\bb+\tau k y$. Since $|\bb|=1$, we have
$Q_\tau=|u|^2$ and $1+\tau\varrho_\tau=\sqrt{Q_\tau}$. Differentiation
gives
\[
\nabla_y\varrho_\tau=\frac{k u}{\sqrt{Q_\tau}},\qquad
|\nabla_y\varrho_\tau|^2=k^2,\qquad
\Delta_y\varrho_\tau=\frac{(d-1)\tau k^2}{1+\tau\varrho_\tau}.
\]
The Helmholtz equation follows from \eqref{eq:profile} by the chain
rule. For $\tau=1/a_n$ and $k>0$, rationalising the square root gives
\[
\varrho_\tau=|(a_n+\delta)\bb+ky|-a_n=k|x_0+Ry|-a_n.
\]
The identification with \eqref{eq:V} follows from
\eqref{eq:profile-values}. For $\tau=0$ we have
$\varrho_0=\delta+ky_\bb$ and $f_0(s)=\cos s$.

(ii) The coefficients of \eqref{eq:profile} are holomorphic near
$\{0\}\times I$ in the complex $(s,\tau)$ variables. Analytic dependence
for ordinary differential equations and compactness give a common
neighbourhood on which $f_\tau(s)$ is holomorphic. In particular,
$f_\tau(\delta)$ stays bounded away from zero for small $|\delta|$.
For $|k|$ and $|\delta|$ sufficiently small, $Q_\tau$ is uniformly
close to one on a complex neighbourhood of $K$, where $|z|^2$ in
\eqref{eq:sphere-V} is extended as $\sum_j z_j^2$.
Choosing the square root near one gives the claimed analyticity.
At $k=0$ we have $\varrho_\tau=\delta$, so $V\equiv1$.

(iii) Differentiating \eqref{eq:sphere-V} at $k=0$ gives the
formula for $\mathsf g$ and
\[
\mathsf H=\frac{f_\tau''(\delta)}{f_\tau(\delta)}\,\bb\otimes\bb
+\frac{\tau f_\tau'(\delta)}{(1+\tau\delta)f_\tau(\delta)}
(\Id-\bb\otimes\bb).
\]
Since $f_\tau'(0)=0$ and $f_\tau''(0)=-1$, this proves
\eqref{eq:sphere-data}. Differentiating \eqref{eq:profile} gives
$f_\tau'''(0)=(d-1)\tau$. Thus
$f_\tau(s)=1-\tfrac12s^2+\tfrac16(d-1)\tau s^3+O(s^4)$, and
\[
\varrho_\tau=\delta+ky_\bb+\tfrac12\tau k^2\left(|y|^2-y_\bb^2\right)+O(k^3)
\]
for $\delta=O(k^2)$. Since $f_\tau(\delta)=1+O(k^4)$, substitution gives
\eqref{eq:V-cubic}. The uniform estimates for the derivatives follow
from part~(ii) and Cauchy's estimates. Finally,
$\Delta(y_\bb^3)=6y_\bb$ and $\Delta(y_\bb|y|^2)=(2d+4)y_\bb$,
so $\Delta C_\bb=0$.

(iv) The dependence on $y$ is only through $y_\bb$ and $|y|^2$.
For $t\perp\bb$, direct substitution in \eqref{eq:sphere-sym-fields}
gives $\xi_t(y)\cdot u=0$. The gradient formula in part~(i) then gives
$\xi_t\cdot\nabla V=0$. At $\tau=0$ these symmetries reduce to
translations orthogonal to $\bb$.
\end{proof}

\subsection{Continuation near critical spheres in a symmetry class}
\label{sec:sphere-sym}

Fix $\be\in\Sph$ and use the placement in \S\ref{sec:profile}.
We first consider a symmetry class in which the only remaining mode
is the translation along the radial direction $\bb=R^\top\be$.

\begin{theorem}\label{thm:sphere-sym}
Let $\bb_*\in\Sph$, and let $\Gamma$ be a symmetry group of $(D,\phi,\mu)$
which fixes $\bb_*$ and satisfies
\begin{equation}\tag{ND$_\Gamma$}\label{eq:NDG}
E_\mu^\Gamma=\spanop\{\bb_*\cdot\nabla \phi\}.
\end{equation}
Choose $R\in SO(d)$ with $R\bb_*=\be$. There exist $k_0,C>0$ and
real-analytic maps
\[
(k,\tau)\longmapsto\delta(k,\tau)\in\R,\qquad
(k,\tau)\longmapsto h(k,\tau)\in C^{4,\alpha}(\partial D;\R)^\Gamma,
\]
defined for $|k|<k_0$ and $\tau$ in a neighbourhood of $I$, satisfying
\begin{equation}\label{eq:sphere-sym-bounds}
|\delta(k,\tau)|+\|h(k,\tau)\|_{4,\alpha}\le Ck^2,
\end{equation}
such that, for every $0<k<k_0$ and $\tau\in I$,
\eqref{eq:clamped} has a solution on $D_{h(k,\tau)}$ with
$\kappa^2=\mu$ and $V$ given by \eqref{eq:sphere-V} with
$\bb=\bb_*$ and $\delta=\delta(k,\tau)$.
In particular, for every $n\in\N$ and $0<k<k_0$, the domain
\begin{equation}\label{eq:Omega-kn}
\Omega_{k,n}:=\frac{a_n+\delta}{k}\,\be+R D_h,\qquad
\delta=\delta(k,1/a_n),\quad h=h(k,1/a_n),
\end{equation}
with the coefficient $\sigma=\mu/k^2$ is non-scattering for the incident
wave $v_k$. Its boundary is real analytic.
\end{theorem}

\begin{proof}
Set $\delta=k\tilde\delta$ and $\bb=\bb_*$ in \eqref{eq:sphere-V}.
By Lemma~\ref{lem:profile}, the resulting field satisfies
\eqref{eq:admissible} for $\pi=(\tilde\delta,\tau)$ near
$[-1,1]\times I$ and is $\Gamma$-invariant. By
Proposition~\ref{prop:projected} and \eqref{eq:NDG},
$\beta\in\spanop\{\psi_{\bb_*}\}$. Moreover, \eqref{eq:sphere-data}
and the uniform Taylor expansion in $k$ give
\[
V=1-k^2\left(\tilde\delta\,y_{\bb_*}+\tfrac12 y_{\bb_*}^2\right)
+O_{C^{4,\alpha}}(k^3).
\]
Proposition~\ref{prop:leading} therefore gives $\beta=k^2\hat\beta$,
where
\[
\int_D\hat\beta(0,\tilde\delta,\tau)\,\psi_{\bb_*}\,\dr y
=-\mu|D|\,\tilde\delta .
\]
The derivative with respect to $\tilde\delta$ is non-zero and independent
of $\tau$. By the analytic implicit function theorem and compactness
of $I$, the equation
$\int_D\hat\beta(k,\tilde\delta,\tau)\,\psi_{\bb_*}\,\dr y=0$
has a unique small solution $\tilde\delta=\tilde\delta(k,\tau)$.
It is real analytic and vanishes at $k=0$, so
$\delta=k\tilde\delta=O(k^2)$ uniformly in $\tau$.
Substituting this solution into the map of
Proposition~\ref{prop:projected} gives $h(k,\tau)=O_{C^{4,\alpha}}(k^2)$
by Proposition~\ref{prop:leading}.

Since $\psi_{\bb_*}\ne0$ by Lemma~\ref{lem:modes}(ii), the scalar
equation implies $\beta=0$ for every $\tau\in I$. The first conclusion
now follows from \eqref{eq:defect}. For $\tau=1/a_n$,
Lemma~\ref{lem:profile}(i) identifies $V$ with the normalised incident
field, giving \eqref{eq:Omega-kn}. The source $(k^2-\mu)V$ tends to
$-\mu$ uniformly near $\overline D$, so the boundary is real analytic
by Proposition~\ref{lem:geometry}(iii).
\end{proof}

The next proposition gives the leading terms of the boundary deformation
and the radial displacement parameter.

\begin{proposition}\label{prop:coefficients}
Under the hypotheses of Theorem~\ref{thm:sphere-sym}, $\bb_*$ is an
eigenvector of $\cI$. Write $\cI\bb_*=s_*\bb_*$. Uniformly for $\tau\in I$,
\begin{equation}\label{eq:radius-coefficient}
\delta(k,\tau)=\frac{k^2\tau}{2|D|}\left(d\,s_*-\tr\cI\right)+O(k^3),
\qquad
h(k,\tau)=\frac{k^2}{\mu}\left.\partial_\nu p_2\right|_{\partial D}
+O_{C^{4,\alpha}}(k^3),
\end{equation}
where $p_2\in\Pcal_\perp$ is the unique solution of
\[
(\Delta+\mu)p_2=(\Id-\Pi)\left(1+\tfrac{\mu}{2}y_{\bb_*}^2\right)
\quad\text{in }D,\qquad p_2=0\quad\text{on }\partial D.
\]
In particular, the leading boundary deformation is the same on every
critical sphere.
\end{proposition}

\begin{proof}
For any vector $c$ fixed by $\Gamma$, the function $\psi_c$ belongs to
$E_\mu^\Gamma$. By \eqref{eq:NDG} and the injectivity in
Lemma~\ref{lem:modes}(ii), the fixed subspace of $\Gamma$ is precisely
$\R\bb_*$. Since $\cI$ commutes with $\Gamma$, it preserves this line.

Write $p=k^2p_2+O(k^3)$ and $h=k^2h_2+O(k^3)$. By \eqref{eq:V-cubic},
\[
(k^2-\mu)V=-\mu+k^2\left(1+\tfrac\mu2 y_{\bb_*}^2\right)+O(k^3).
\]
Using \eqref{eq:L-schiffer} to collect the terms of order $k^2$ in
\eqref{eq:projected} gives the stated equation for $p_2$ and
$\partial_\nu p_2-\mu h_2=0$. The condition $\Pi p_2=0$ determines
$p_2$ uniquely, independently of $\tau$.

Since $\beta=0$, \eqref{eq:beta-expansion}, \eqref{eq:pairing} and
\eqref{eq:V-cubic} give
\[
0=\int_D(V-1)\,\psi_{\bb_*}\,\dr y+O(k^4)
=\int_D(1-\phi)\left(-k^2y_{\bb_*}-k\delta
+k^3\tau\,\bb_*\cdot\nabla C_{\bb_*}\right)\dr y+O(k^4).
\]
The first term vanishes by \eqref{eq:moments-phi}, and the second is
$-k\delta|D|$. Since $\bb_*\cdot\nabla C_{\bb_*}$ is harmonic, its
integral against $\phi$ vanishes by Lemma~\ref{lem:modes}(i). Moreover,
\[
\int_D\bb_*\cdot\nabla C_{\bb_*}\,\dr y
=\frac12\int_D\left(d\,y_{\bb_*}^2-|y|^2\right)\dr y
=\frac12\left(d\,s_*-\tr\cI\right).
\]
Dividing by $k|D|$ gives the expansion of $\delta$.
\end{proof}

\subsection{Continuation near critical spheres with free orientation}\label{sec:action}

Under \eqref{eq:ND} alone, we must also choose the orientation of the
body. We do so by varying its position and orientation while keeping
the incident field fixed in space.

Fix $\be\in\Sph$. For $\tau=1/a_n$ and $k>0$, introduce coordinates
$z$ by $x=(a_n/k)\be+z$ and normalise the incident field at $z=0$.
For all $\tau\in I$ the resulting profile is given by
\begin{equation}\label{eq:g-field}
g(z)=g_{k,\tau}(z):=f_\tau(\varrho),\qquad
\varrho:=\frac{2k\,\be\cdot z+\tau k^2|z|^2}
{1+\sqrt{1+2\tau k\,\be\cdot z+\tau^2k^2|z|^2}}.
\end{equation}
This is \eqref{eq:sphere-V} with $\delta=0$ and $\bb=\be$.
For $s\in[-1,1]$ and $R\in SO(d)$, place the body at
\begin{equation}\label{eq:body}
\mathcal B:=s\be+RD_h,\qquad
\frac{a_n}{k}\,\be+\mathcal B=\frac{a_n+ks}{k}\,\be+RD_h.
\end{equation}
Writing $\bb=R^\top\be$, we have in the coordinates of the body
\[
G(y):=g(s\be+Ry)=f_\tau(ks)\,V(y;k,ks,\tau,\bb).
\]
Thus $G$ satisfies \eqref{eq:admissible} for $\pi=(s,R,\tau)$ near
$[-1,1]\times SO(d)\times I$. The normalisation of $g$ at $z=0$ is
independent of the placement. In particular,
\[
G(y)=1-\tfrac12 k^2(s+y_\bb)^2+O_{C^{4,\alpha}}(k^3)
\]
uniformly in these parameters. Let $(p,h)$ and $\beta$ be given by
Proposition~\ref{prop:projected} for $G$. Define
\[
\Psi(y):=s\be+R\Phi_h(y),\qquad
w:=(w_0+p+B_0h)\circ\Psi^{-1},\qquad
\tilde\beta:=\beta\circ\Psi^{-1}.
\]
By \eqref{eq:defect},
\begin{equation}\label{eq:defect-z}
(\Delta+\mu)w=(k^2-\mu)g+\tilde\beta\quad\text{in }\mathcal B,\qquad
w=\partial_\nu w=0\quad\text{on }\partial\mathcal B.
\end{equation}
We define the \emph{reduced action}
\begin{equation}\label{eq:action}
\mathcal A(k,s,R,\tau):=\int_{\mathcal B}
\left(\frac12|\nabla w|^2-\frac\mu2 w^2+(k^2-\mu)g w\right)\dr z.
\end{equation}

\begin{lemma}\label{lem:action}
The function $\mathcal A$ is real analytic. Write $\partial_\theta$
for either $\partial_s$ or the derivative $\partial_M$ along the curve
$R\exp(tM)$ at $t=0$, with $M\in\so(d)$. Then
\begin{equation}\label{eq:action-derivative}
\partial_\theta \mathcal A=\ell_\theta(\beta),\qquad
\ell_\theta(q):=-\int_D q\,(\dot w_\theta\circ\Psi)
\det D\Phi_h\,\dr y,\qquad q\in E_\mu,
\end{equation}
where $\dot w_\theta$ is the derivative of $w$ in $\theta$ at a fixed
point $z$. Moreover, uniformly in $(s,R,\tau)$,
\begin{equation}\label{eq:rotation-functional}
\ell_s(q)=\int_D q\,\psi_{\bb}\,\dr y+O(k^2)\|q\|_{L^2(D)},\qquad
\ell_M(q)=\int_D q\,\psi_M\,\dr y+O(k^2)|M|\,\|q\|_{L^2(D)} .
\end{equation}
\end{lemma}

\begin{proof}
Pulling the integral in \eqref{eq:action} back to $D$ gives an analytic
expression in the parameters. Since $w=\nabla w=0$ on
$\partial\mathcal B$, the integrand vanishes there and the motion of
the boundary contributes no term to the first variation. The field $g$
is independent of $s$ and $R$. Integration by parts and
\eqref{eq:defect-z} therefore give
\[
\partial_\theta\mathcal A
=\int_{\mathcal B}\left(-\Delta w-\mu w+(k^2-\mu)g\right)
\dot w_\theta\,\dr z
=-\int_{\mathcal B}\tilde\beta\,\dot w_\theta\,\dr z.
\]
Changing variables by $z=\Psi(y)$ yields
\eqref{eq:action-derivative}. Differentiating
$w\circ\Psi=w_0+p+B_0h$ gives
\[
\dot w_\theta\circ\Psi=\partial_\theta(p+B_0h)
-\nabla(w_0+p+B_0h)\cdot(D\Psi)^{-1}\partial_\theta\Psi .
\]
By Proposition~\ref{prop:leading} and analyticity, $p$ and $h$ are
$k^2$ times analytic functions. Thus their $s$- and $R$-derivatives
are also $O(k^2)$ uniformly on the compact parameter set.
Consequently, $\det D\Phi_h=1+O(k^2)$ and
\[
(D\Psi)^{-1}\partial_s\Psi=\bb+O(k^2),\qquad
(D\Psi)^{-1}\partial_M\Psi=My+O(k^2)|M|.
\]
Since $\nabla w_0=\nabla\phi$, these estimates give
\eqref{eq:rotation-functional}.
\end{proof}

\begin{theorem}\label{thm:sphere-variational}
Assume \eqref{eq:ND}. Then there exist $k_0,C>0$ such that for every
$\be\in\Sph$, every $n\in\N$ and every $0<k<k_0$ there exist
$\delta\in\R$, $R\in SO(d)$ and $h\in C^{4,\alpha}(\partial D;\R)$, with
$|\delta|+\|h\|_{4,\alpha}\le Ck^2$, for which the domain
\[
\Omega_{k,n}=\frac{a_n+\delta}{k}\,\be+RD_{h}
\]
with the coefficient $\sigma=\mu/k^2$ is non-scattering for the incident
wave $v_k$. Its boundary is real analytic.
\end{theorem}

\begin{proof}
By rotational invariance of $v_k$, it suffices to fix one $\be\in\Sph$.
The expansion of $G$ above allows us to apply
Proposition~\ref{prop:leading} with $V_2(y)=-\tfrac12(s+y_\bb)^2$.
In particular, $\beta=k^2\hat\beta$ and
\begin{equation}\label{eq:unnormalised-leading}
\left.\hat\beta\,\right|_{k=0}=-\frac\mu2\,\Pi\left((s+y_\bb)^2\right).
\end{equation}

We first solve the radial equation.
By Lemma~\ref{lem:action}, $k^{-2}\partial_s\mathcal A=\ell_s(\hat\beta)$
extends analytically to $k=0$. By \eqref{eq:unnormalised-leading},
\eqref{eq:pairing} and \eqref{eq:moments-phi}, its value there is
\[
-\frac\mu2\int_D(1-\phi)\,\bb\cdot\nabla\left((s+y_\bb)^2\right)\dr y
=-\mu|D|\,s .
\]
The derivative with respect to $s$ is $-\mu|D|\ne0$.
The analytic implicit function theorem and compactness of $SO(d)\times I$
give a unique small solution $s=s(k,R,\tau)$ of the divided equation.
It depends real analytically on the parameters and satisfies $s=O(k)$
uniformly. In particular, $\partial_s\mathcal A=0$ along this solution.

We next choose the orientation.
For fixed $0<k<k_0$ and $\tau\in I$, choose $R$ maximising
\[
R\longmapsto\mathcal A(k,s(k,R,\tau),R,\tau)
\]
on the compact manifold $SO(d)$. Since $\partial_s\mathcal A=0$, the chain rule gives
$\partial_M\mathcal A=0$ for every $M\in\so(d)$. Thus, by
\eqref{eq:action-derivative},
\[
\ell_s(\beta)=0,\qquad \ell_M(\beta)=0\quad\text{for every }M\in\so(d).
\]

We now turn to the translations tangent to the sphere.
For $t\perp\bb$, the Killing field $\xi_t$ in
\eqref{eq:sphere-sym-fields} with $\delta=ks$ satisfies
$\xi_t\cdot\nabla G=0$ by Lemma~\ref{lem:profile}(iv).
Set $w':=(w_0+p+B_0h)\circ\Phi_h^{-1}$ on $D_h$.
By Lemma~\ref{lem:noether}, the functional
\[
\ell^t(q):=\int_D q\,\left((\xi_t\cdot\nabla w')\circ\Phi_h\right)
\det D\Phi_h\,\dr y
\]
vanishes at $q=\beta$. Since $\xi_t=t+O(k)|t|$ on bounded sets and
$(\nabla w')\circ\Phi_h=\nabla\phi+O(k^2)$, we have
\[
\ell^t(q)=\int_D q\,\psi_t\,\dr y+O(k)|t|\,\|q\|_{L^2(D)}
\]
uniformly in the parameters.

It remains to show that the residual vanishes.
Let $M_1,\ldots,M_N$ be a basis of $\so(d)$, let $e_1,\ldots,e_d$
be the standard basis of $\R^d$, and set
$t_i=e_i-(e_i\cdot\bb)\bb$. The linear map
\[
E_\mu\ni q\longmapsto
\left(\ell_s(q),\ \ell_{M_1}(q),\ldots,\ell_{M_N}(q),\
\ell^{t_1}(q),\ldots,\ell^{t_d}(q)\right)
\]
converges as $k\to0$, uniformly in $(R,\tau)$, to the map whose components
are the $L^2(D)$ pairings with $\psi_\bb$, $\psi_{M_j}$ and $\psi_{t_i}$.
Since the $t_i$ span $\bb^\perp$, these modes span $\Tcal=E_\mu$
by \eqref{eq:ND}. The limiting map is therefore injective. By compactness of
$\Sph$ and of the unit sphere in $E_\mu$, the norm of the image of
a unit vector is bounded below by a positive constant independent of
$\bb$. For small $k$ the perturbed map is still injective.
All its components vanish at $\beta$, so $\beta=0$.

Finally, take $\tau=1/a_n$. By \eqref{eq:profile-values},
\[
g(z)=\frac{v_k((a_n/k)\be+z)}{\sj_0(a_n)},\qquad \sj_0(a_n)\ne0.
\]
Translating \eqref{eq:defect-z} by $(a_n/k)\be$ and multiplying the
field by $\sj_0(a_n)$ gives the non-scattering problem on
$\Omega_{k,n}$ with $\delta=ks=O(k^2)$ and $h=O_{C^{4,\alpha}}(k^2)$.
Since $(k^2-\mu)G\to-\mu$ uniformly near $\overline D$,
Proposition~\ref{lem:geometry}(iii) gives real analyticity of the
boundary.
\end{proof}

\begin{remark}\label{rem:limiting}
The reduced action constrains the limiting directions in
Theorem~\ref{thm:sphere-variational}. At $k=0$ its value is
$\mu|D|/2$ by \eqref{eq:w0} and \eqref{eq:moments-phi}.
The first variation with respect to the field and the domain vanishes
there, by the integration by parts in the proof of
Lemma~\ref{lem:action}. Since $p,h=O(k^2)$, the coefficient of $k^2$
comes entirely from the source. By \eqref{eq:moments-phi} it equals
\[
\int_D\left(1+\tfrac\mu2(s+y_\bb)^2\right)(\phi-1)\,\dr y
=-\frac{\mu}{2}\left(|D|s^2+\bb^\top\cI\bb\right).
\]
Thus, uniformly in $(s,R,\tau)$,
\begin{equation}\label{eq:action-expansion-sphere}
\mathcal A(k,s,R,\tau)=\frac\mu2|D|-\frac{\mu k^2}{2}
\left(|D|\,s^2+\bb^\top\cI\,\bb\right)+O(k^3).
\end{equation}
Since $s(k,R,\tau)=O(k)$ and $R^\top\be$ ranges over $\Sph$, every
limit point of the directions $\bb=R^\top\be$ of the maximisers as
$k\to0$ belongs to the eigenspace of the smallest eigenvalue of $\cI$.
Choosing minimisers gives the corresponding conclusion for the largest
eigenvalue. Neither conclusion requires the eigenvalue to be simple.
\end{remark}

\begin{remark}\label{rem:general-wave}
In the proof of Theorem~\ref{thm:sphere-variational}, radial symmetry
compensates for the degeneracy of the Hessian along a critical sphere, in
the treatment of the tangential translations. At a non-degenerate critical point all translation equations
can be solved directly. Indeed, let $v^{(1)}$ be a real entire solution
of $(\Delta+1)v^{(1)}=0$ and let $x_*$ be a non-degenerate critical point
with $v^{(1)}(x_*)\ne0$. For the incident wave $v(x)=v^{(1)}(kx)$, set
\[
g(z)=\frac{v^{(1)}(x_*+kz)}{v^{(1)}(x_*)},\qquad
H_*=\frac{\Hess v^{(1)}(x_*)}{v^{(1)}(x_*)}.
\]
Replace $s\be$ by a translation $u\in\R^d$ and use
$G(y)=g(u+Ry)$. The quadratic coefficient is
$V_2(y)=\tfrac12(u+Ry)^\top H_*(u+Ry)$.
The calculation for the radial equation in that proof, applied to each
translation direction, gives
\[
\left.k^{-2}\nabla_u\mathcal A\right|_{k=0}=\mu|D|H_*u
\]
for the analytic extension of the divided gradient. Since $H_*$ is
invertible, the implicit function theorem gives $u=O(k)$ uniformly in
$R$. Maximising over $SO(d)$ as before and using all $d$ translation
pairings in the final injectivity argument gives $\beta=0$ under
\eqref{eq:ND}. Hence, for
every sufficiently small $k>0$, there is a non-scattering domain
$x_0+RD_h$ for $v$ with $\sigma=\mu/k^2$,
$x_0=x_*/k+u$ and $h=O_{C^{4,\alpha}}(k^2)$. In particular,
$kx_0=x_*+O(k^2)$.
\end{remark}

If $\cI$ has a simple eigenvalue, we can prescribe the corresponding
limiting direction $\bb_*$ and select $\bb$ analytically.

\begin{theorem}\label{thm:sphere}
Assume \eqref{eq:ND}, and let $\bb_*\in\Sph$ be an eigenvector of $\cI$
with simple eigenvalue $s_*$. There exist $k_0>0$ and real-analytic
maps $(k,\tau)\mapsto(\delta,\bb,h)$ with values in
$\R\times\Sph\times C^{4,\alpha}(\partial D;\R)$, defined for $|k|<k_0$
and $\tau$ in a neighbourhood of $I$, such that, uniformly for $\tau\in I$,
\[
\bb=\bb_*+O(k),\qquad \delta=O(k^2),\qquad h=O_{C^{4,\alpha}}(k^2).
\]
For every $n\in\N$ and $0<k<k_0$, evaluate $(\delta,\bb,h)$ at
$(k,1/a_n)$. Then for every $\be\in\Sph$ and every $R\in SO(d)$
satisfying $R^\top\be=\bb$, the domain
\[
\Omega_{k,n}=\frac{a_n+\delta}{k}\,\be+RD_h
\]
with coefficient $\sigma=\mu/k^2$ is non-scattering for $v_k$ and
has a real-analytic boundary.
\end{theorem}

\begin{proof}
Use \eqref{eq:sphere-V} with $\delta=k\tilde\delta$ and
$\pi=(\tilde\delta,\tau,\bb)$. As in the proof of
Theorem~\ref{thm:sphere-sym}, Proposition~\ref{prop:leading} applies
with $\tilde{\mathsf g}=-\tilde\delta\,\bb$ and
$\mathsf H=-\bb\otimes\bb$. At $k=0$, \eqref{eq:leading} becomes
\begin{equation}\label{eq:leading-sphere}
\int_D\hat\beta\,\psi_c\,\dr y
=-\mu|D|\,\tilde\delta\,(c\cdot\bb),\qquad
\int_D\hat\beta\,\psi_M\,\dr y=\mu\,(\cI\bb)\cdot M\bb .
\end{equation}
Choose a real-analytic orthonormal frame $t_1(\bb),\ldots,t_{d-1}(\bb)$
of $\bb^\perp$ near $\bb_*$. Consider the $d$ equations
\begin{equation}\label{eq:d-equations}
\int_D\hat\beta\,\psi_{\bb}\,\dr y=0,\qquad
\int_D\hat\beta\,\psi_{M_i}\,\dr y=0,\quad
M_i:=t_i\bb^\top-\bb\, t_i^\top,\quad i=1,\ldots,d-1,
\end{equation}
for the $d$ unknowns $(\tilde\delta,\bb)\in\R\times\Sph$. Since
$M_i\bb=t_i$, at $k=0$ these equations are
$-\mu|D|\tilde\delta=0$ and $\mu\,(\cI\bb)\cdot t_i=0$. They hold at
$(\tilde\delta,\bb)=(0,\bb_*)$. Differentiating
$\bb\cdot t_i(\bb)=0$ in a tangent direction $v\in\bb_*^\perp$ gives
$\bb_*\cdot Dt_i(\bb_*)[v]=-v\cdot t_i(\bb_*)$. Thus, in the chosen
frame, the derivative of the system at this point is
\[
\operatorname{diag}\left(-\mu|D|,\
\left.\mu\left(\cI-s_*\Id\right)\right|_{\bb_*^\perp}\right),
\]
which is invertible because $s_*$ is simple. The implicit function
theorem gives a real-analytic solution
$\tilde\delta=O(k)$, $\bb=\bb_*+O(k)$ of \eqref{eq:d-equations}, uniformly
in $\tau\in I$.

It remains to prove that $\beta=0$. For $i<j$ put
$N_{ij}=t_it_j^\top-t_jt_i^\top$. These matrices span the skew-symmetric
matrices annihilating $\bb$. By Lemma~\ref{lem:profile}(iv), $V$ is
invariant under the rotations generated by $N_{ij}$ and under the
Killing fields $\xi_{t_i}$ in \eqref{eq:sphere-sym-fields}.
Lemma~\ref{lem:noether} supplies functionals vanishing on $\beta$ whose
limits at $k=0$ are the pairings with $\psi_{N_{ij}}$ and $\psi_{t_i}$,
evaluated at $\bb=\bb_*$. Together with the pairings in
\eqref{eq:d-equations}, these account for all translations and rotations,
since the $M_i$ and $N_{ij}$ span $\so(d)$. By \eqref{eq:ND}, the
limiting functionals therefore span the dual of $E_\mu$. The convergence
is uniform in $\tau$, so the injectivity argument at the end of the proof
of Theorem~\ref{thm:sphere-variational} gives $\beta=0$ for small $k$.

Taking $\delta=k\tilde\delta$ and substituting the solution into
Proposition~\ref{prop:projected} gives the claimed analytic maps and
bounds. For $\tau=1/a_n$, \eqref{eq:defect} and
Lemma~\ref{lem:profile}(i) give the non-scattering property for every
$R$ with $R^\top\be=\bb$. The boundary is real analytic by
Proposition~\ref{lem:geometry}(iii), since $(k^2-\mu)V$ is uniformly
close to $-\mu$.
\end{proof}

%%%%%%%%%%%%%%%%%%%%%%%%%%%%%%%%%%%%%%%%%%%%%%%%%%%%%%%%%%%%%%%%
\section{Non-congruence and the domains obtained from the ball}
\label{sec:noncongruence}
In this section we build the arguments for the proof of Theorem~\ref{thm:main}.
To this end we note that the domains constructed in \S\ref{sec:results} near different critical
spheres are small perturbations of congruent copies of the same Schiffer
domain $D$. We bound the number of domains in each congruence class by
the multiplicity of $\mu$ as an eigenvalue of the clamped buckling problem
on $D$. For the ball, the eigenvalue we use is simple. This gives pairwise
non-congruence and is a key step in the proof of Theorem~\ref{thm:main}.

\medskip

We start by proving the disjointness of the domains constructed in the previous section.
\begin{proposition}\label{prop:geometry}
Fix $\be\in\Sph$ and let $\Omega_{k,n}$, $n\in\N$, be domains given by
Theorem~\ref{thm:sphere-sym}, \ref{thm:sphere-variational}
or~\ref{thm:sphere} for the same $k\in(0,k_0)$. After reducing $k_0$ if
necessary, the closures $\overline{\Omega_{k,n}}$ are pairwise disjoint,
and each $\Omega_{k,n}$ is contained in the ball of radius $C$ centred at
$(a_n/k)\,\be$, with $C$ independent of $k$ and $n$. If the principal
curvatures of $\partial D$ are positive, then
every $\Omega_{k,n}$ is strictly convex and has positive principal
curvatures.
\end{proposition}

\begin{proof}
Since $\delta/k=O(k)$ and the domains $D_h$ are uniformly bounded,
$\overline{\Omega_{k,n}}$ lies in a ball of fixed radius $C$ about
$(a_n/k)\be$, hence in the annulus
$\{x\in\R^d:\bigl||x|-a_n/k\bigr|\le C\}$. By \eqref{eq:gap},
these annuli are disjoint if $2Ck<\pi$. If $\partial D$ has positive
principal curvatures, so does $\partial D_h$ by
Proposition~\ref{lem:geometry}(ii). Since $D$ is bounded and has
connected exterior, its smooth boundary is connected. The same is true
of $\partial D_h$. Strict convexity now follows as in the proof of
Proposition~\ref{lem:geometry}(ii).
\end{proof}

\subsection{Counting congruent copies}

To count congruent copies, we fix the domain and vary the centre of
the radial incident wave. In Lemma~\ref{lem:translate-independence}
and Proposition~\ref{prop:finite-centres} we fix $k>0$.
For an entire solution $\tilde v$ of \eqref{eq:incident-equation},
we use \eqref{eq:physical} with $v=\tilde v$ to characterise
non-scattering.

\begin{lemma}\label{lem:translate-independence}
Let $c_1,\ldots,c_N$ be distinct points of $\R^d$, $d\ge2$. Then the
functions $v_k(\,\cdot+c_1),\ldots,v_k(\,\cdot+c_N)$ are linearly independent
on every non-empty open subset of $\R^d$.
\end{lemma}

\begin{proof}
Since $v_k(x+c)=v_1(kx+kc)$, it suffices to consider $k=1$.
Suppose that $\sum_{j=1}^N\beta_j v_1(x+c_j)=0$ on a non-empty open set.
By analyticity, the identity holds throughout $\R^d$.
By \eqref{eq:incident} and uniqueness of the Fourier transform of a finite
measure, the continuous density of the corresponding measure on $\Sph$
vanishes identically. Thus
\[
\sum_{j=1}^N \beta_j e^{\ir c_j\cdot\theta}=0\qquad\text{for every }\theta\in\Sph.
\]
Choose a unit vector $\eta$ for which the numbers $c_j\cdot\eta$ are
distinct, order the points so that these numbers increase, and choose a
unit vector $\xi\perp\eta$. The function
\[
\zeta\longmapsto\sum_{j=1}^N\beta_j
\exp\left(\ir c_j\cdot(\xi\cos \zeta+\eta\sin \zeta)\right)
\]
is entire and vanishes for real $\zeta$, hence identically. At
$\zeta=\ir s$, division by the non-zero exponential factor
corresponding to $j=1$ gives
\[
\beta_1+\sum_{j=2}^N \beta_j
\exp\left(\ir(c_j-c_1)\cdot\xi\cosh s
-(c_j-c_1)\cdot\eta\sinh s\right)=0 .
\]
Letting $s\to+\infty$ gives $\beta_1=0$, and repeating the argument gives
$\beta_2=\cdots=\beta_N=0$.
\end{proof}

\begin{proposition}\label{prop:finite-centres}
Let $\Omega\subset\R^d$ be a bounded $C^2$ domain and let $\sigma>0$,
$\sigma\ne1$. The number of points $c\in\R^d$ for which $\Omega$ is
non-scattering for $v_k(\,\cdot+c)$ is at most the dimension of
\begin{equation}\label{eq:K-sigma}
\mathcal K_{k,\sigma}(\Omega):=\left\{w\in H_0^2(\Omega):
(\Delta+k^2)(\Delta+k^2\sigma)w=0\ \text{in }\Omega\right\},
\end{equation}
which is finite.
\end{proposition}

\begin{proof}
Let $c_1,\ldots,c_N$ be distinct points with this property. For each
$j$, let $u_j$ be a corresponding interior field and put
$w_j=u_j-v_k(\,\cdot+c_j)$. The boundary conditions give
$w_j\in H^2_0(\Omega)$, and
\[
(\Delta+k^2\sigma)w_j=k^2(1-\sigma)v_k(\,\cdot+c_j).
\]
Applying $\Delta+k^2$ shows that $w_j\in\mathcal K_{k,\sigma}(\Omega)$.
Applying $\Delta+k^2\sigma$ to any linear relation among
the $w_j$ gives the same relation among the translates of $v_k$,
since $k^2(1-\sigma)\ne0$. Lemma~\ref{lem:translate-independence}
therefore gives $N\le\dim\mathcal K_{k,\sigma}(\Omega)$.

The space $\mathcal K_{k,\sigma}(\Omega)$ is the kernel of the operator from
$H^2_0(\Omega)$ to its dual defined by the form
\[
\int_\Omega\left(\Delta w\,\Delta\varphi
-k^2(1+\sigma)\nabla w\cdot\nabla\varphi+k^4\sigma w\varphi\right)\dr x .
\]
On $H^2_0(\Omega)$ the norm $\|\Delta w\|_{L^2}$ is equivalent to
the $H^2$ norm, by the identity
$\|\Delta w\|_{L^2}=\|\Hess w\|_{L^2}$ and Poincar\'e's inequality.
Thus the first term defines an isomorphism. The remaining terms define
a compact operator by the compact embedding of $H^2_0(\Omega)$ into
$H^1(\Omega)$. The kernel is therefore finite dimensional.
\end{proof}

For a Schiffer solution $(D,\phi,\mu)$, set $k^2\sigma=\mu$.
On the fixed domain $D$, the operators in \eqref{eq:K-sigma} converge
as $k\to0$ to $\Delta(\Delta+\mu)$ in operator norm from $H^2_0(D)$
to its dual. The kernel of the limiting operator is the eigenspace of
the clamped buckling problem at $\mu$. Denote its dimension by
\begin{equation}\label{eq:mD}
m_D(\mu):=\dim\left\{w\in H_0^2(D):\Delta(\Delta+\mu)w=0\ \text{in }D\right\}.
\end{equation}
We have $m_D(\mu)\ge1$, because $w_0=\phi-1$ belongs to this space.

\begin{theorem}\label{thm:noncongruent}
Let $(D,\phi,\mu)$ be a Schiffer solution satisfying the assumptions of
Theorem~\ref{thm:sphere-sym}, \ref{thm:sphere-variational}
or~\ref{thm:sphere}. There exists $k_0>0$ such that, for every
$k\in(0,k_0)$ and every choice of domains $\Omega_{k,n}$, $n\in\N$, given
by that theorem, we have
\begin{equation}\label{eq:K-bound}
\dim\mathcal K_{k,\sigma}(\Omega_{k,n})\le m_D(\mu)
\qquad\text{for every }n\in\N,\quad\text{where }\sigma=\mu/k^2,
\end{equation}
and each congruence class contains at most $m_D(\mu)$ of the
domains $\Omega_{k,n}$. In particular, if $m_D(\mu)=1$, then the domains
$\Omega_{k,n}$, $n\in\N$, are pairwise non-congruent.
\end{theorem}

\begin{proof}
We first prove \eqref{eq:K-bound} for small $k$, uniformly in $n$. In the coordinates of the body,
$\mathcal K_{k,\sigma}(\Omega_{k,n})$ is the space of
$w\in H^2_0(D_h)$ with $(\Delta+k^2)(\Delta+\mu)w=0$, defined by the form
\[
\int_{D_h}\left(\Delta w\,\Delta\varphi
-(\mu+k^2)\nabla w\cdot\nabla\varphi+\mu k^2w\varphi\right)\dr y .
\]
Pulling this form back by $\Phi_h$ gives an operator
$T_{k,n}:H^2_0(D)\to H^2_0(D)^*$. Since $\|h\|_{4,\alpha}=O(k^2)$
uniformly in $n$, Lemma~\ref{lem:Phi} gives
$\|\Phi_h-\id\|_{C^2}=O(k^2)$. By the chain rule and change of
variables, the coefficients of the pulled-back form differ from their
limiting values by $O(k^2)$ in $L^\infty(D)$. Thus, with
$T_0=\Delta(\Delta+\mu)$ on $H^2_0(D)$,
\[
\sup_{n\in\N}\|T_{k,n}-T_0\|_{H^2_0(D)\to H^2_0(D)^*}=O(k^2).
\]
As in the proof of Proposition~\ref{prop:finite-centres}, $T_0$ is
Fredholm. It is therefore bounded below on $(\ker T_0)^\perp$ in
$H^2_0(D)$. For small $k$ the same bound, with half the constant,
holds there for every $T_{k,n}$. Hence the orthogonal projection onto
$\ker T_0$ is injective on $\ker T_{k,n}$. This proves
\eqref{eq:K-bound}.

Let $c_n$ be the centroid of $\Omega_{k,n}$. The ball in
Proposition~\ref{prop:geometry} contains the centroid as well as the
domain, so $\bigl||c_n|-a_n/k\bigr|\le C$. Hence the numbers $|c_n|$
are distinct for small $k$ by \eqref{eq:gap}. Fix a congruence class
and choose a representative $\Omega$ with centroid at the origin. Write
$\Omega_{k,n}=Q_n\Omega+c_n$ with $Q_n\in O(d)$ for $n$ in the corresponding index set
$\mathcal N$. Since $v_k$ is radial, $\Omega$ is non-scattering for
$v_k(\,\cdot+Q_n^\top c_n)$ for every $n\in\mathcal N$. The translation
vectors $Q_n^\top c_n$ are distinct because their lengths are distinct.
By Proposition~\ref{prop:finite-centres}, the number of
elements of $\mathcal N$ is at most
$\dim\mathcal K_{k,\sigma}(\Omega)=\dim\mathcal K_{k,\sigma}(\Omega_{k,n})
\le m_D(\mu)$.
\end{proof}

\begin{remark}\label{rem:analytic-noncongruence}
For the analytic branches in Theorems~\ref{thm:sphere-sym}
and~\ref{thm:sphere}, Theorem~\ref{thm:noncongruent} implies that, for
each fixed sufficiently small $k>0$, the domains $\Omega_{k,n}$ are
pairwise non-congruent for all sufficiently large $n$.

Indeed, the moments of $D_{h(k,\tau)}$ about its centroid depend
analytically on $\tau$ near zero, as is seen by changing variables
using $\Phi_h$. Here $h(k,\tau)$ is the boundary deformation given by
the corresponding theorem, and $D_{h(k,\tau)}$ is the perturbed domain
defined by \eqref{eq:normal-graph}. Every $O(d)$-invariant polynomial in finitely many
of these moments is therefore an analytic congruence invariant.
If one such invariant is non-constant near zero, its first non-constant
Taylor term implies strict monotonicity on some interval $(0,\tau_0)$.
It then separates the domains with $1/a_n<\tau_0$.

Otherwise, all these invariants are constant on a common interval
about zero by analyticity. For each finite order, the lists of centred
moments up to that order then lie in a single $O(d)$-orbit. Indeed,
two distinct compact orbits can be separated by a continuous function,
which can be approximated on their union by a polynomial and then
averaged over $O(d)$. For any two domains in the family, the sets of
orthogonal transformations matching the two lists are non-empty,
compact and nested as the order increases. A single transformation
therefore matches all their centred moments. Polynomial approximation
on a common closed ball gives equality of the centred volume measures
after this transformation. Their supports are the closures of the
centred domains, and the domains are the interiors of their closures
because their boundaries are smooth. Thus all these domains would be
congruent, contradicting Theorem~\ref{thm:noncongruent}.
\end{remark}

\subsection{Non-scattering perturbations of off-centre balls}\label{sec:offset}

On the unit ball $\Bd$, every solution of \eqref{eq:schiffer} is radial
by rotational invariance and uniqueness for the Cauchy problem. Thus
$\phi(y)=\sj_0(\kappa|y|)/\sj_0(\kappa)$ with $\sj_0'(\kappa)=0$.
We take the smallest positive value, $\kappa=a_1$, and consider the
Schiffer solution
\begin{equation}\label{eq:ball-schiffer}
D=\Bd,\qquad \mu=a_1^2,\qquad
\phi(y)=\frac{\sj_0(a_1|y|)}{\sj_0(a_1)} .
\end{equation}
By Lemma~\ref{lem:bessel}, $\sj_1(a_1)=0$, $\sj_0(a_1)\ne0$ and
$t_\ell>t_1=a_1$ for $\ell\ge2$. Thus the Dirichlet eigenspace at $\mu$ is
\begin{equation}\label{eq:ball-eigenspace}
E_\mu=\spanop\left\{\sj_1(a_1r)\,\omega_i:\ 1\le i\le d\right\}
=\left\{\psi_c:\ c\in\R^d\right\},
\end{equation}
where $\psi_c=-a_1\sj_1(a_1r)\,c\cdot\omega/\sj_0(a_1)$.
Thus \eqref{eq:ND} holds. Fix
$\be\in\Sph$ and let $\Gamma_\be\subset O(d)$ be the group of orthogonal
transformations fixing $\be$. It is a symmetry group of
\eqref{eq:ball-schiffer}, and
$E_\mu^{\Gamma_\be}=\spanop\{\psi_\be\}$, so that \eqref{eq:NDG} holds
with $\bb_*=\be$ and $R=\Id$. Theorem~\ref{thm:sphere-sym} gives the
non-scattering domains
\begin{equation}\label{eq:ball-domains}
\Omega_{k,n}=\frac{a_n+\delta}{k}\,\be+\Bd_h,
\qquad k=\frac{a_1}{\sqrt\sigma},
\end{equation}
where $\Bd_h$ is defined in \eqref{eq:Bh}. The functions
$\delta=\delta(k,\tau)$ and $h=h(k,\tau)$ are real analytic for
$|k|<k_0$ and $\tau$ near $I$. In \eqref{eq:ball-domains} they are evaluated
at $\tau=1/a_n$. The function $h$ is invariant under $\Gamma_\be$.

\begin{lemma}\label{cor:ball-full-sequence}
For the Schiffer solution \eqref{eq:ball-schiffer} we have
$m_{\Bd}(a_1^2)=1$. Consequently, for every sufficiently small $k>0$ the
domains $\Omega_{k,n}$, $n\in\N$, in \eqref{eq:ball-domains} are pairwise
non-congruent, and $\dim\mathcal K_{k,\sigma}(\Omega_{k,n})=1$ for every
$n\in\N$, where $\sigma=a_1^2/k^2$.
\end{lemma}

\begin{proof}
Let $w\in H^2_0(\Bd)$ satisfy $\Delta(\Delta+\mu)w=0$.
Then $u:=\mu^{-1}(\Delta+\mu)w$ is harmonic and $w-u$ satisfies
$(\Delta+\mu)(w-u)=0$. Both are smooth in $\Bd$. For each spherical
harmonic of degree $\ell$, the corresponding radial coefficient of $w$
therefore has the form $A_\ell r^\ell+B_\ell\,\sj_\ell(a_1r)$. The
clamped boundary conditions at $r=1$ give a homogeneous linear system
for $(A_\ell,B_\ell)$ with determinant
\[
a_1\sj_\ell'(a_1)-\ell\,\sj_\ell(a_1)=-a_1\sj_{\ell+1}(a_1),
\]
by \eqref{eq:mode-recur}. By Lemma~\ref{lem:bessel}(iv), this vanishes
only for $\ell=0$, where the system has rank one. Thus the space in
\eqref{eq:mD} is spanned by $\phi-1$. The remaining assertions follow from
Theorem~\ref{thm:noncongruent}, since
$\mathcal K_{k,\sigma}(\Omega_{k,n})$ contains the non-zero function $w$ of
\eqref{eq:nonscat}.
\end{proof}

The same count determines all the symmetries of these domains.

\begin{proposition}\label{prop:ball-symmetries}
For every sufficiently small $k>0$ and every $n\in\N$, the isometries of
$\R^d$ preserving the domain $\Omega_{k,n}$ in \eqref{eq:ball-domains} are
precisely the elements of $\Gamma_\be$. In particular, $\Omega_{k,n}$ has no
centre of symmetry.
\end{proposition}

\begin{proof}
Write $\Omega=\Omega_{k,n}$, and let $T(x)=Qx+c$, $Q\in O(d)$, preserve
$\Omega$. If $u$ is the interior field in \eqref{eq:physical} for $v_k$, then
$u\circ T$ solves the same equation in $\Omega$ and has the Cauchy data of
$v_k\circ T$ on $\partial\Omega$. Since $v_k$ is radial,
$v_k(Qx+c)=v_k(x+Q^\top c)$. Thus $\Omega$ is non-scattering both for $v_k$
and for $v_k(\,\cdot+Q^\top c)$. By Proposition~\ref{prop:finite-centres} and
Lemma~\ref{cor:ball-full-sequence}, $Q^\top c=0$, so $c=0$ and $Q$ fixes the
centroid of $\Omega$. This centroid lies on $\R\be$, the fixed subspace of
$\Gamma_\be$, and in the ball of radius $C$ about $(a_n/k)\,\be$ given by
Proposition~\ref{prop:geometry}. It is therefore a non-zero multiple of $\be$
when $k<a_1/C$. Hence $Q\be=\be$. Conversely, every element of $\Gamma_\be$
preserves $\Omega$ by Theorem~\ref{thm:sphere-sym}. Finally, a centre of
symmetry would give a preserving isometry with $Q=-\Id$.
\end{proof}

The departure from central symmetry can also be seen quantitatively. We
compute the leading term of degree three in the support function. Let $Z_\ell$ be the zonal spherical
harmonic of degree $\ell$ with axis $\be$, normalised by
$Z_\ell(\be)=1$. In particular,
\begin{equation}\label{eq:zonal}
Z_2(\omega)=\frac{d\,(\be\cdot\omega)^2-1}{d-1},\qquad
Z_3(\omega)=\frac{(d+2)(\be\cdot\omega)^3-3\,\be\cdot\omega}{d-1}.
\end{equation}
For a $\Gamma_\be$-invariant function $g$ on $\Sph$ we write
$[g]_\ell:=\av{gZ_\ell}/\av{Z_\ell^2}$ for its coefficient along $Z_\ell$.
Recall that the support function of a convex body $K$ is
$\varsigma_K(\omega)=\max_{x\in K}x\cdot\omega$, $\omega\in\Sph$.

\begin{proposition}\label{prop:offset}
Let $h=h(k,\tau)$ be as in \eqref{eq:ball-domains}. Uniformly in $\tau\in I$,
\begin{align}
h&=\frac{k^2}{d\, a_1^2}
\left(1+\frac{(d-1)(d+2)}{2}Z_2\right)
+O_{C^{4,\alpha}}(|k|^3),\label{eq:h-even}\\
[h]_3&=-c_d\,\tau k^3+O(\tau |k|^5),\qquad
c_d:=\frac{(d-1)\left((d+2)(d+4)-a_1^2\right)}{6(d+2)\,a_1^2}>0 .
\label{eq:h-odd}
\end{align}
The support function $\varsigma$ of $\overline{\Bd_h}$ satisfies
\begin{equation}\label{eq:support}
[\varsigma]_3=-c_d\,\tau k^3+O(\tau |k|^5).
\end{equation}
In particular, for every sufficiently small $k>0$ the function
$\tau\mapsto[\varsigma]_3$ is strictly decreasing on $I$ and vanishes at
$\tau=0$, and none of the domains $\Omega_{k,n}$ has a centre of symmetry.
\end{proposition}

\begin{proof}
We first address the parity in $k$.
For fixed $\delta$ and $\tau$, the field \eqref{eq:sphere-V} depends on
$k$ and $y$ only through $ky$. Hence replacing $k$ by $-k$ amounts to
composing with the inversion $y\mapsto-y$, which preserves $\Bd$ and
$\phi$ and maps $\psi_\be$ to $-\psi_\be$. In the parametrisation
$\delta=k\tilde\delta$ used in the proof of
Theorem~\ref{thm:sphere-sym}, this corresponds to replacing
$(k,\tilde\delta)$ by $(-k,-\tilde\delta)$. Equivariance and uniqueness
in Proposition~\ref{prop:projected}, followed by local uniqueness of the
solution of the scalar equation in Theorem~\ref{thm:sphere-sym}, give
\begin{equation}\label{eq:ball-parity}
\delta(-k,\tau)=\delta(k,\tau),\qquad
h(-k,\tau)(\omega)=h(k,\tau)(-\omega).
\end{equation}
For $\tau=0$ and $\delta=0$, the field $\cos(ky_\be)$ is even.
The residual is therefore even and belongs to
$\spanop\{\psi_\be\}$, hence vanishes. By uniqueness,
$\delta(k,0)=0$ and $h(k,0)$ is an even function on $\Sph$.

We next derive the moment identities.
By Theorem~\ref{thm:sphere-sym} and Lemma~\ref{lem:moments}, for every
$\tau\in I$ and every spherical harmonic $Y_\ell$ of degree $\ell$,
\begin{equation}\label{eq:ball-moments}
\int_{\Bd_h}V\,\sj_\ell(a_1r)\,Y_\ell(\omega)\,\dr y=0.
\end{equation}
In polar coordinates, we split the radial integral at $r=1$, keeping
the orientation of the integral from $1$ to $1+h(\omega)$ even when
$h(\omega)<0$. Since $V=1+O(k^2)$ and $h=O(k^2)$, for each fixed
$\ell$ we have, uniformly in $\omega$ and $\tau$,
\[
\int_1^{1+h(\omega)}
V(r\omega)\,\sj_\ell(a_1r)\,r^{d-1}\,\dr r
=\sj_\ell(a_1)h(\omega)+O(k^4).
\]
On the unit ball, \eqref{eq:V-cubic} and $\delta=O(k^2)$ give, with
$y=r\omega$,
\begin{equation}\label{eq:ball-V}
V=1-\frac{k^2r^2}{2d}\left(1+(d-1)Z_2\right)
-k\delta\,r\,\be\cdot\omega
+\frac{(d-1)\tau k^3r^3}{6}\,Z_3+O(k^4).
\end{equation}

We now determine the even part of $h$ to order $k^2$.
Since $\sj_1(a_1)=0$, the recurrence \eqref{eq:mode-recur} and
integration by parts using \eqref{eq:mode-integral} give
\begin{equation}\label{eq:ball-bessel}
\sj_2(a_1)=-\sj_0(a_1),\qquad
\sj_3(a_1)=\frac{d+2}{a_1}\,\sj_2(a_1),\qquad
\int_0^1 r^{d+1}\sj_0(a_1r)\,\dr r=\frac{2\,\sj_0(a_1)}{a_1^2}.
\end{equation}
Taking $Y_0\equiv1$ and $Y_2=Z_2$ in \eqref{eq:ball-moments} and
using \eqref{eq:mode-integral} and \eqref{eq:ball-bessel}, we obtain
\[
\av h=\frac{k^2}{d\,a_1^2}+O(k^3),\qquad
[h]_2=\frac{(d-1)\,\sj_3(a_1)}{2d\,a_1\sj_2(a_1)}\,k^2+O(k^3)
=\frac{(d-1)(d+2)}{2d\,a_1^2}\,k^2+O(k^3).
\]
Write $h=k^2h_2+O_{C^{4,\alpha}}(|k|^3)$ by analyticity. For each
$\ell\ge3$, the integral over the unit ball in \eqref{eq:ball-moments} is $O(k^3)$
by orthogonality. Since $\sj_\ell(a_1)\ne0$, the projection of
$h_2$ onto degree $\ell$ vanishes. Its degree-one projection vanishes
by \eqref{eq:ball-parity}, and its degree-two projection is a multiple
of $Z_2$ by axial symmetry. Completeness of the spherical harmonics
now gives \eqref{eq:h-even}.

We turn to the harmonic of degree three.
Taking $Y_3=Z_3$ in \eqref{eq:ball-moments} and using
\eqref{eq:mode-integral} in the term of order $k^3$ gives
\[
[h]_3=-\frac{(d-1)\,\sj_4(a_1)}{6\,a_1\sj_3(a_1)}\,\tau k^3+O(k^4)
=-c_d\,\tau k^3+O(k^4).
\]
Here we used $\sj_4(a_1)=(d+4)\sj_3(a_1)/a_1-\sj_2(a_1)$ and
\eqref{eq:ball-bessel}. Since $a_1<t_3<t_4$, both $\sj_3(a_1)$ and
$\sj_4(a_1)$ are positive, so $c_d>0$. By \eqref{eq:ball-parity} and the
evenness of $h(k,0)$, $[h]_3$ is real analytic in $(k,\tau)$, odd in $k$,
and vanishes for $\tau=0$. Therefore
$[h]_3+c_d\tau k^3=\tau k^5A(k,\tau)$ with $A$ real analytic near
$\{0\}\times I$, which gives \eqref{eq:h-odd} and
$\partial_\tau[h]_3=-c_dk^3+O(|k|^5)$.

Finally, we pass to the support function.
By Proposition~\ref{lem:geometry}(ii), $\Bd_h$ is strictly convex with
positive principal curvatures. Hence
\[
\varsigma(\omega)=\max_{\eta\in\Sph}(1+h(\eta))\,\eta\cdot\omega
\]
has a unique maximiser $\eta=\eta(\omega)$, and the outward unit normal
at $(1+h(\eta))\eta$ is $\omega$. The normal to this radial graph is
parallel to $(1+h(\eta))\eta-\nabla_{\Sph}h(\eta)$, so
$|\eta-\omega|=O(k^2)$ uniformly. The maximum is non-degenerate, and
differentiation at the maximiser gives
\[
\partial_\tau\varsigma(\omega)
=(\partial_\tau h)(\eta)\,\eta\cdot\omega .
\]
By joint analyticity and the independence of $h_2$ from $\tau$ in
\eqref{eq:h-even}, $\|\partial_\tau h\|_{C^1}=O(|k|^3)$. Consequently,
$\|\partial_\tau\varsigma-\partial_\tau h\|_\infty=O(|k|^5)$, so
$\partial_\tau[\varsigma]_3=-c_dk^3+O(|k|^5)$ uniformly on $I$.
This derivative is strictly negative for all sufficiently small $k>0$.
For $\tau=0$ the body
$\overline{\Bd_h}$ is symmetric about the origin, so $\varsigma$ is even
and $[\varsigma]_3=0$. Integration in $\tau$ gives \eqref{eq:support}.

Finally, if a convex body is symmetric about a point $c$, then
$\varsigma(\omega)-c\cdot\omega$ is even, and its component of degree
three vanishes. By \eqref{eq:support}, $[\varsigma]_3<0$ for
$\tau=1/a_n$ and small $k>0$.
\end{proof}

\begin{proof}[Proof of Theorem~\ref{thm:main}]
By rotational invariance it suffices to fix one $\be\in\Sph$.
Choose $0<k_0=k_0(d)<a_1$ so that Theorem~\ref{thm:sphere-sym},
Proposition~\ref{prop:geometry}, Lemma~\ref{cor:ball-full-sequence} and
Proposition~\ref{prop:ball-symmetries} apply to \eqref{eq:ball-schiffer}
for $0<k<k_0$. Set $\sigma_0(d)=a_1^2/k_0^2>1$ and let
$\sigma>\sigma_0(d)$.
We first consider the wave number $k=a_1/\sqrt\sigma<k_0$, for which the
interior wave number is $\kappa=a_1=\sqrt\mu$, and let
$\Omega_n:=\Omega_{k,n}$ be the domains \eqref{eq:ball-domains}. They are
non-scattering for $v_k$ with the coefficient
$\mu/k^2=\sigma$, have real-analytic boundaries, and are invariant under
$\Gamma_\be$, by Theorem~\ref{thm:sphere-sym}. They are contained in the
balls of radius $C=C(d)$ about $(a_n/k)\,\be$, have pairwise
disjoint closures, and are strictly convex with positive principal
curvatures, by Proposition~\ref{prop:geometry}. They are pairwise
non-congruent by Lemma~\ref{cor:ball-full-sequence}, and have no centre of
symmetry by Proposition~\ref{prop:ball-symmetries}. This proves the theorem
for $k=a_1/\sqrt\sigma$, with $C_d=a_1C$. For an arbitrary wave number
$k'>0$, the domains $(k/k')\,\Omega_n$ have the required properties, by
the scaling invariance of Remark~\ref{rem:scaling}.
\end{proof}

\begin{remark}
The pairwise non-congruence in Theorem~\ref{thm:main} also follows
from Proposition~\ref{prop:offset}. Indeed, let $P_3$ denote
the orthogonal projection in $L^2(\Sph)$ onto the space of spherical
harmonics of degree three. By axial symmetry, the support function
$\varsigma$ of $\overline{\Bd_h}$ satisfies
\[
P_3\varsigma=[\varsigma]_3 Z_3,
\qquad
\|P_3\varsigma\|_{L^2(\Sph)}
=|[\varsigma]_3|\,\|Z_3\|_{L^2(\Sph)}.
\]
This norm is invariant under orthogonal transformations and
translations, since the latter add only a spherical harmonic of
degree one to the support function. Hence it is a congruence
invariant. By the last part of the proof of
Proposition~\ref{prop:offset}, it is strictly increasing
in $\tau$ for each sufficiently small $k>0$. Since the values
$\tau=1/a_n$ are distinct, the corresponding domains are pairwise
non-congruent. This property is preserved under a common dilation.
\end{remark}
\begin{remark}\label{rem:numerics}
For $\sigma=64$, $k=1$ and $n=1$, we illustrate the construction
numerically in dimensions four and six. We solve a truncated system of
the moment equations \eqref{eq:ball-moments} and rescale as in the
proof of Theorem~\ref{thm:main}.
The reference ball has radius $a_1/\sqrt\sigma=a_1/8$.
We choose the polar origin on the symmetry axis so that the degree-one
coefficient of the polar radius vanishes. For any unit vector
$\eta\perp\be$, the approximate radii in the directions $-\be$
(towards the centre of the wave), $\eta$ and $\be$, respectively, are
\begin{align*}
&0.67524,\quad 0.63658,\quad 0.66897&&\text{for }d=4,\quad a_1/8\approx0.64195,\\
&0.86807,\quad 0.79066,\quad 0.84497&&\text{for }d=6,\quad a_1/8\approx0.79752.
\end{align*}
These computations are not used in the proof, which gives no explicit
threshold for $\sigma$.
\end{remark}

%%%%%%%%%%%%%%%%%%%%%%%%%%%%%%%%%%%%%%%%%%%%%%%%%%%%%%%%%%%%%%%%

\section{The tenfold planar Schiffer domain}\label{sec:concrete-offcentre}

We now apply the continuation results of \S\ref{sec:results} to the tenfold
planar Schiffer domain of \cite[Theorem~1.1]{ColbrookStepaniants2026}.
This gives the non-convex family in Theorem~\ref{thm:two-planar}.
To distinguish the domains near different critical circles, we use
a moment of angular order three.

Throughout this section $d=2$, $v_k(x)=J_0(k|x|)$ and $a_n$ is the
$n$th positive zero of $J_1$. We identify $\R^2$ with $\C$ and write
$y=re^{\ir\theta}$. Let $D=D_{\mathrm{CS}}$ denote the above Schiffer
domain, scaled so that $\mu=1$ in \eqref{eq:schiffer}, and let $\phi$
be the corresponding Schiffer function. The domain $D$ is simply
connected, has a real-analytic boundary and centroid at the origin, and
is invariant under the dihedral group $\Dih_{10}$ generated by rotation
through $\pi/5$ and reflection in the real axis. For each
$Q\in\Dih_{10}$, the functions $\phi\circ Q$ and $\phi$ solve the same
Helmholtz equation with identical Cauchy data on $\partial D$. Hence
$\phi\circ Q=\phi$ by uniqueness.

The computer-assisted proof in \cite{ColbrookStepaniants2026} provides
rigorous enclosures for a conformal map of the unit disk onto $D$.
The estimates we use are stated in
Appendix~\ref{sec:planar-certificates} and proved in the
Supplement~\cite{Supp}.

The following theorem characterises the Dirichlet eigenspace at $\mu=1$.

\begin{theorem}\label{thm:cs-full-spectrum}
The domain $D_{\mathrm{CS}}$ satisfies \eqref{eq:ND}. More precisely,
\begin{equation}\label{eq:planar-eigenspace}
E_1=\spanop\left\{\partial_1\phi,\ \partial_2\phi,\
(y_1\partial_2-y_2\partial_1)\phi\right\},
\qquad \dim E_1=3 .
\end{equation}
Consequently $E_1^{\Dih_{10}}=\{0\}$. If $\bb_*$ is a unit vector
along a symmetry axis of $D$ and $\Gamma$ is the group generated by
reflection in this axis, then
$E_1^\Gamma=\spanop\{\bb_*\cdot\nabla\phi\}$.
\end{theorem}

\begin{proof}
By Proposition~\ref{prop:cert-geometry}(iii), $D$ is non-convex.
In particular, it is not a disk. Remark~\ref{rem:nd} therefore gives
three linearly independent elements of $E_1$, namely the functions in
\eqref{eq:planar-eigenspace}. Proposition~\ref{prop:cert-spectral}(i)
gives the reverse bound $\dim E_1\le3$.

Rotation through $\pi/5$ fixes no non-zero translation mode and
preserves the rotation mode. Reflection in the real axis changes the
sign of the rotation mode, so $E_1^{\Dih_{10}}=\{0\}$. Reflection in
the axis spanned by $\bb_*$ fixes the translation mode
$\psi_{\bb_*}=\bb_*\cdot\nabla\phi$ and changes the signs of both the
orthogonal translation mode and the rotation mode. This proves the
last assertion.
\end{proof}

Since $E_1^{\Dih_{10}}=\{0\}$, we can apply
Theorem~\ref{thm:centre-sym} to construct non-scattering domains
centred at the origin that retain all the symmetries of $D$.

\begin{corollary}\label{thm:cs-direct}
There exist $k_0>0$ and a real-analytic map
$k\mapsto h(k)\in C^{4,\alpha}(\partial D;\R)^{\Dih_{10}}$,
$|k|<k_0$, even in $k$ and satisfying $\|h(k)\|_{4,\alpha}=O(k^2)$,
such that for $0<k<k_0$ the domain $D_{h(k)}$ with coefficient
$\sigma=k^{-2}$ is non-scattering for $J_0(k|x|)$. These domains
are simply connected and $\Dih_{10}$-invariant, have real-analytic
boundaries and are not ellipses.

For $0<t\le10^{-12}$ there is an analytic family of domains $D(t)$
with the same geometric properties. Each $D(t)$ with coefficient
$\sigma=1/t\ge10^{12}$ is non-scattering for $J_0(\sqrt t\,|x|)$.
\end{corollary}

\begin{proof}
The first assertion follows from Theorems~\ref{thm:cs-full-spectrum}
and~\ref{thm:centre-sym} with $\Gamma=\Dih_{10}$.
Simple connectivity follows from Proposition~\ref{lem:geometry}(i).
For small $k$ the domains remain non-convex by
Proposition~\ref{prop:cert-geometry}(iii), so they cannot be ellipses.
For the explicit range, apply Proposition~\ref{prop:cert-centred}
with $t=k^2=1/\sigma$.
\end{proof}

\subsection{Domains near the critical circles}\label{sec6.3}

Fix a unit vector $\bb_*$ along a symmetry axis of $D$ and a direction
$\be\in\mathbb S^1$. Let $R\in SO(2)$ satisfy $R\bb_*=\be$.
In this subsection we choose the complex coordinate in the body so
that $\bb_*$ points along the positive real axis. Thus $\theta$ is
measured from $\bb_*$.
Recall that $I=[0,1/a_1]$.

\begin{theorem}\label{thm:concrete-offcentre}
There exist constants $k_0\in(0,1)$ and $C>0$ and a real-analytic map
$(k,\tau)\mapsto(\delta,h)\in\R\times C^{4,\alpha}(\partial D;\R)$,
defined for $|k|<k_0$ and $\tau$ in a neighbourhood of $I$, such that
$h$ is invariant under reflection in the chosen axis and, uniformly
for $\tau\in I$,
\begin{equation}\label{eq:planar-bounds}
\|h(k,\tau)\|_{4,\alpha}\le Ck^2,\qquad
|\delta(k,\tau)|\le Ck^4\tau .
\end{equation}
For $0<k<k_0$ and $n\in\N$, the domain
\[
\Omega_{k,n}=\frac{a_n+\delta}{k}\,\be+R D_h,\qquad
\delta=\delta(k,1/a_n),\quad h=h(k,1/a_n),
\]
with coefficient $\sigma=k^{-2}$ is non-scattering for $J_0(k|x|)$.
For each fixed $k$, the domains $\Omega_{k,n}$ have pairwise disjoint
closures and are pairwise non-congruent. Each is non-convex, has
a real-analytic boundary and has no centre of symmetry.

For every $0<k\le10^{-11}$, equivalently $\sigma=k^{-2}\ge10^{22}$,
there is a family of domains $\Omega_{k,n}$, $n\in\N$, with the same
non-scattering and geometric properties. Each $\Omega_{k,n}$ lies in
the disk of radius $36$ about $(a_n/k)\,\be$.
\end{theorem}

\begin{proof}[Construction for small $k$ and proof of \eqref{eq:planar-bounds}]
Let $\Gamma$ be generated by reflection in the chosen axis.
Theorem~\ref{thm:cs-full-spectrum} gives \eqref{eq:NDG}, so
Theorem~\ref{thm:sphere-sym} yields the family with
$\|h\|_{4,\alpha}+|\delta|=O(k^2)$ uniformly on $I$. In particular,
the clamped problem \eqref{eq:clamped} on $D_{h(k,\tau)}$ with
$\kappa=1$ and $V$ given by \eqref{eq:sphere-V} is solvable for every
$\tau\in I$. The values $\tau=1/a_n$ give the physical domains.

Since the second-moment tensor $\cI$ commutes with rotation through
$\pi/5$, it is a scalar multiple of the identity. Thus
$2s_*-\tr\cI=0$ in \eqref{eq:radius-coefficient}, giving
$\delta=O(k^3)$. Inversion $y\mapsto-y$ preserves $D$ and $\phi$
and changes the sign of $\psi_{\bb_*}$. As in the proof of
\eqref{eq:ball-parity}, replacing $k$ by $-k$ in
\eqref{eq:sphere-V} amounts to replacing $y$ by $-y$ at fixed $\delta$.
Uniqueness in the reduction of Theorem~\ref{thm:sphere-sym} gives
\[
\delta(-k,\tau)=\delta(k,\tau),\qquad
h(-k,\tau)(y)=h(k,\tau)(-y).
\]
For $\tau=\delta=0$, the field $\cos(k\,\bb_*\cdot y)$ is even.
The residual is then even and belongs to the span of the odd
function $\psi_{\bb_*}$, hence vanishes. It follows that
$\delta(k,0)=0$ and $D_{h(k,0)}=-D_{h(k,0)}$.
Evenness in $k$ improves the bound on $\delta$ to $O(k^4)$.
Joint analyticity and vanishing at $\tau=0$ now give the factor
$\tau$ in \eqref{eq:planar-bounds}.
\end{proof}

The leading boundary displacement used in Figure~\ref{fig:tenfold}
follows directly from Proposition~\ref{prop:coefficients} with
$\mu=1$. Indeed, by the symmetries of $D$ and
\eqref{eq:planar-eigenspace},
\[
1+\tfrac12(\bb_*\cdot y)^2\perp E_1
\quad\text{in }L^2(D),
\]
so that $h_2=\partial_\nu p_2$ on $\partial D$, where $p_2\in\Pcal_\perp$
solves $(\Delta+1)p_2=1+\tfrac12(\bb_*\cdot y)^2$ in $D$.
In particular, the leading boundary displacement $h_2$ is
independent of $\tau$ and satisfies $h_2(-y)=h_2(y)$.
Thus the quadratic approximation retains central symmetry.
The loss of this symmetry is detected at order $k^3$, as we
show below.

For a bounded planar domain $\Omega$ with centroid $c_\Omega$, define
\begin{equation}\label{eq:M3}
\mathcal M_3(\Omega):=\int_\Omega\Psi_3(y-c_\Omega)\,\dr y,\qquad
\Psi_3(re^{\ir\theta}):=J_3(r)e^{3\ir\theta}.
\end{equation}
The function $\Psi_3$ is an odd entire solution of $(\Delta+1)\Psi_3=0$.
Centring at $c_\Omega$ makes the moment invariant under translations.
Rotation through an angle $\vartheta$ multiplies it by
$e^{3\ir\vartheta}$, and reflection in the axis $\theta=0$ conjugates
it. Hence $|\mathcal M_3|$ is invariant under congruences. If $\Omega$
has a centre of symmetry, it coincides with $c_\Omega$, and oddness
of $\Psi_3$ gives $\mathcal M_3(\Omega)=0$.

\begin{proposition}\label{prop:planar-cubic-separation}
For the family $D_{h(k,\tau)}$ constructed above,
$\mathcal M_3(D_{h(k,\tau)})$ is real and
\begin{equation}\label{eq:M3-expansion}
\mathcal M_3(D_{h(k,\tau)})
= k^3\tau\left(m_3+k\,r_3(k,\tau)\right),\qquad
m_3:=-\frac1{12}\int_D r^3J_3(r)\,\dr y,
\end{equation}
where $r_3$ is real analytic for $|k|<k_0$ and $\tau$ near $I$,
and $|m_3|>3000$. For every sufficiently small $k>0$, the function
$\tau\mapsto|\mathcal M_3(D_{h(k,\tau)})|$ is strictly increasing on
$I$ and vanishes at $\tau=0$.
\end{proposition}

\begin{proof}
Write $D_h=D_{h(k,\tau)}$ and let $c$ be its centroid.
Since $D$ has centroid zero, \eqref{eq:planar-bounds} gives
$|D_h\mathbin{\triangle}D|+|c|=O(k^2)$, where $\triangle$ denotes
symmetric difference. For each $\tau\in I$, apply
Lemma~\ref{lem:moments} with $\kappa=1$ and test function
$\Psi_3(\,\cdot-c)$. We obtain
\[
\int_{D_h}V(y)\Psi_3(y-c)\,\dr y=0,\qquad
\mathcal M_3(D_h)=-\int_{D_h}(V(y)-1)\Psi_3(y-c)\,\dr y .
\]
By \eqref{eq:V-cubic} and \eqref{eq:planar-bounds}, uniformly on a
fixed bounded neighbourhood of $\overline D$ and for $\tau\in I$,
\[
V-1=-\tfrac12 k^2r^2\cos^2\theta
+\tfrac16 k^3\tau r^3\cos(3\theta)+O(k^4).
\]
Here we used $4\cos^3\theta-3\cos\theta=\cos(3\theta)$.
Since $V-1=O(k^2)$ and $\Psi_3$ and its first derivatives are bounded
on this neighbourhood, replacing $D_h$ by $D$ and $c$ by $0$ in the
last integral changes its value by $O(k^4)$.

The quadratic term integrates to zero by inversion symmetry of $D$
and oddness of $\Psi_3$. For the cubic term we use
\[
\cos(3\theta)e^{3\ir\theta}=\tfrac12(1+e^{6\ir\theta}).
\]
Rotation of $D$ through $\pi/5$ multiplies the integral containing
$e^{6\ir\theta}$ by $e^{6\ir\pi/5}\ne1$, so this integral vanishes.
Thus $\mathcal M_3(D_h)=k^3\tau m_3+O(k^4)$.
To see why $m_3$ is non-zero, let $b(\theta)$ be the polar radius
of $\partial D$. Since $(r^4J_4(r))'=r^4J_3(r)$, polar integration gives
\[
m_3=-\frac1{12}\int_0^{2\pi} b(\theta)^4J_4(b(\theta))\,\dr\theta .
\]
By Proposition~\ref{prop:cert-geometry}(i)--(ii), $J_4$ has constant
sign on the range of $b$ and $|J_4|>0.008$ there. It follows that
$|m_3|>(2\pi/12)\,30^4\cdot0.008>3000$.

Reflection symmetry fixes the centroid and makes the moment real.
Pulling the integrals defining the centroid and the moment back to $D$
by $\Phi_h$ shows that both are real analytic in $(k,\tau)$. It follows
that $\mathcal M_3(D_h)-k^3\tau m_3=k^4 F(k,\tau)$ with $F$ real analytic.
Since $D_{h(k,0)}$ is centrally symmetric, $F(k,0)=0$.
Consequently $F(k,\tau)=\tau r_3(k,\tau)$ with $r_3$ real analytic,
which proves \eqref{eq:M3-expansion}. Finally,
\[
\partial_\tau\mathcal M_3(D_{h(k,\tau)})
=k^3\left(m_3+O(k)\right)
\]
uniformly on $I$. For sufficiently small $k>0$ this derivative has
the sign of $m_3$ throughout $I$. Since the moment vanishes at
$\tau=0$, its modulus is strictly increasing.
\end{proof}

\begin{proof}[Completion of the proof of Theorem~\ref{thm:concrete-offcentre}]
For small $k>0$, Proposition~\ref{prop:geometry} gives disjointness
of the closures, and Theorem~\ref{thm:sphere-sym} gives real-analytic
boundaries. Non-convexity persists under small deformations by
Proposition~\ref{prop:cert-geometry}(iii). The numbers $\tau=1/a_n$
are positive and pairwise distinct. Proposition~\ref{prop:planar-cubic-separation}
therefore gives non-zero, pairwise distinct values of $|\mathcal M_3|$.
Since each $\Omega_{k,n}$ is congruent to the corresponding $D_h$, the
domains have no centre of symmetry and are pairwise non-congruent.

For $0<k\le10^{-11}$ we use the conformal maps $P_{k,\tau}$ of
Proposition~\ref{prop:cert-effective}. Let $P\colon\D\to D$ be the
conformal map normalised by $P(0)=0$ and $P'(0)>0$, so that
$P_{0,\tau}=P$ for every $\tau\in I$. Write $\delta_{\mathrm{c}}$ for the
displacement in this conformal representation. With $\tau=1/a_n$ the domains
are
\[
\Omega_{k,n}=\frac{a_n+\delta_{\mathrm{c}}(k,\tau)}{k}\,\be+R\,P_{k,\tau}(\D).
\]
These domains are non-scattering for $J_0(k|x|)$ with coefficient
$k^{-2}$ and agree with the preceding family for sufficiently small
$k$. Univalence on a neighbourhood of $\overline\D$ gives real-analytic
boundaries. By \eqref{eq:planar-reference-radii} and
\eqref{eq:planar-placement-bounds}, for $x\in\overline{\Omega_{k,n}}$,
\[
\begin{aligned}
\left|x-\frac{a_n}{k}\,\be\right|
&\le\frac{|\delta_{\mathrm{c}}(k,\tau)|}{k}
+\|P_{k,\tau}-P\|_{L^\infty(\D)}+\|P\|_{L^\infty(\D)}\\
&<0.075\cdot34+2\cdot10^{-10}+33.42<36 .
\end{aligned}
\]
Part~(ii) of Proposition~\ref{prop:cert-effective} gives disjointness
of the closures and non-convexity. Part~(iii) gives the same strict
monotonicity and vanishing at $\tau=0$ used above, so the argument
with $|\mathcal M_3|$ applies throughout this range.
\end{proof}

\subsection{Proof of Theorem~\ref{thm:two-planar}}\label{sec:threeproof}

Set $q=\sigma^{-1/2}$ and first work at wave number $q$, so that
$q\sqrt\sigma=1$. For sufficiently large $\sigma$, let $U_n^{(1)}$
be the domains of Theorem~\ref{thm:main} for $d=2$, $\be=\be_1$ and
wave number $q$. By the proof of that theorem, they are obtained by
dilating the domains in \eqref{eq:ball-domains} at wave number $a_1q$
by the factor $a_1$. Let $U_n^{(2)}$ be the domains of
Theorem~\ref{thm:concrete-offcentre} with $\be=\be_2$ and wave number
$q$. Both families are non-scattering for $J_0(q|x|)$ with the same
coefficient $\sigma$. Their boundaries are real analytic, and none
of the domains has a centre of symmetry. Within each family the
domains are pairwise non-congruent. The first family has positive
boundary curvature and is strictly convex, whereas the second is
non-convex, so congruence between the two families is also excluded.

Set $z_n^{(j)}=(a_n/q)\,\be_j$, $K_1=a_1\overline\D$ and
$K_2=R\overline{D_{\mathrm{CS}}}$, where $R\bb_*=\be_2$.
The factor $a_1$ in $K_1$ accounts for the different Schiffer
eigenvalues, $a_1^2$ on the unit disk and $1$ on $D_{\mathrm{CS}}$.

Let $\delta_1$ and $\delta_2$ denote the displacement parameters for
the unit disk and $D_{\mathrm{CS}}$, respectively. The second-moment
tensor of the disk is a scalar multiple of the identity, so the
coefficient of $k^2$ in \eqref{eq:radius-coefficient} vanishes.
Hence $\delta_1(k,\tau)=O(k^3)$. By \eqref{eq:ball-parity},
$\delta_1$ is even in $k$. Analyticity therefore gives
$\delta_1(k,\tau)=O(k^4)$ uniformly for $\tau\in I$.
For $\tau=1/a_n$, the radial shifts from the respective critical
circles therefore satisfy
\[
a_1\frac{\delta_1(a_1q,\tau)}{a_1q}=O(q^3),\qquad
\frac{\delta_2(q,\tau)}{q}=O(q^3),
\]
where the factor $a_1$ accounts for the dilation of the first family
and the second estimate follows from \eqref{eq:planar-bounds}.
For both families, \eqref{eq:sphere-sym-bounds} gives
$\|h\|_{4,\alpha}=O(q^2)$. By Lemma~\ref{lem:Phi}(i)--(ii),
$\Phi_h$ maps the closure of the reference domain onto that of the
deformed domain and satisfies $\|\Phi_h-\id\|_\infty=O(q^2)$.
The fixed dilation by $a_1$ and the rotation $R$ preserve this order
of approximation. Combining the deformation and translation estimates
gives
\[
d_H\left(\overline{U_n^{(j)}}-z_n^{(j)},K_j\right)
=O(q^2)=O(\sigma^{-1}) \qquad (j=1,2)
\]
uniformly in $n$.

In particular, each $\overline{U_n^{(j)}}$ lies in the disk of radius
$C$ about $z_n^{(j)}$, with $C$ independent of $n$ and $q$.
By \eqref{eq:gap} and the reverse triangle inequality, points
$z_n^{(j)}$ on distinct critical circles are separated by more than
$\pi/q$. On the same circle their distance is
$(a_n/q)|\be_1-\be_2|$. Hence all the closures are pairwise disjoint
as soon as
\[
2Cq<\min\{\pi,a_1|\be_1-\be_2|\}.
\]

For arbitrary $k>0$ set $\Omega_n^{(j)}=(q/k)U_n^{(j)}$.
By Remark~\ref{rem:scaling} the incident field becomes $J_0(k|x|)$ and
the coefficient remains $\sigma$. The containing disks now have
radius $C/(k\sqrt\sigma)$. Finally,
\[
k\sqrt\sigma\left(\overline{\Omega_n^{(j)}}-\frac{a_n}{k}\,\be_j\right)
=\overline{U_n^{(j)}}-z_n^{(j)}.
\]
Since the right-hand side is independent of $k$, the Hausdorff
distance to $K_j$ is $O(\sigma^{-1})$ as $\sigma\to\infty$,
uniformly in $n\in\N$ and $k>0$.
\qed

%%%%%%%%%%%%%%%%%%%%%%%%%%%%%%%%%%%%%%%%%%%%%%%%%%%%%%%%%%%%%%%%
%%%%%%%%%%%%%%%%%%%%%%%%%%%%%
\section*{\phantomsection Acknowledgements}
\addcontentsline{toc}{section}{Acknowledgements}
The work of FC was partially supported by NSF grant DMS-2406313. The work of ML was partially supported by the AI for Math Fund, an initiative by Renaissance Philanthropy funded by XTX Markets. FC, MC, and ML would like to thank the Isaac Newton Institute for Mathematical Sciences, Cambridge, where this
investigation started, for support and hospitality during the programme Geometric spectral theory and applications, supported by EPSRC grant EP/Z000580/1. ML’s stay at INI was supported by a Simons Foundation Award SFI-MPS-T-Institutes-00006117.

%%%%%%%%%%%%%%%%%%%%%%%%%%%%%
\section*{\phantomsection AI usage statement}
\addcontentsline{toc}{section}{AI usage statement}
We used Claude Fable 5.2 to write the code used in the computer-assisted parts of the proofs in Appendix~\ref{sec:planar-certificates}. We also used GPT-6.3 to check our calculations and identify possible gaps in the proofs of the main theorems. The authors have independently checked all the mathematics and code and take full responsibility for the paper.

%%%%%%%%%%%%%%%%%%%%%%%%%%%%%
\section*{\phantomsection Data availability statement}
\addcontentsline{toc}{section}{Data availability statement}
The verification programs for the computer-assisted estimates of
Appendix~\ref{sec:planar-certificates}, together with the coefficient data
which they use, are available at
\url{https://github.com/michaellevitin/non-scattering}
and are described in the Supplement \cite[\S S1.3]{Supp}. The only input data
are the coefficients of the conformal map of the tenfold Schiffer domain,
taken from the archive of \cite{ColbrookStepaniants2026}. The Supplement and
the links to the programs are also available at
\url{https://michaellevitin.net/non-scattering.html#CCLS26}.
No other data were generated or analysed in this work.

%%%%%%%%%%%%%%%%%%%%%%%%%%%%%%%%%%%%%%%%%%%%%%%%%%%%%%%%%%%%%%%%
\appendix
\section{Radial modes}\label{sec:modes}

We collect here the definitions and properties of the radial modes used
throughout the paper. For each non-negative integer $\ell$, we set
\begin{equation}\label{eq:modes}
\sj_\ell(t):=\Gamma\left(\tfrac d2\right)\left(\tfrac 2t\right)^{d/2-1}
J_{d/2-1+\ell}(t),
\qquad
\sj_\ell(t)=\frac{\Gamma(d/2)}{2^\ell\,\Gamma(d/2+\ell)}\,t^\ell
\left(1+O(t^2)\right)\quad\text{as }t\to0.
\end{equation}
Thus $\sj_\ell=J_\ell$ for $d=2$, and $\sj_0$ is the function defined in
\eqref{eq:incident}. Since $d\ge2$ is fixed throughout, we suppress the
dependence of $\sj_\ell$ and related quantities on $d$. If $Y_\ell$ is a
spherical harmonic of degree $\ell$ on $\Sph$, then
$\sj_\ell(\kappa r)Y_\ell(\omega)$ is an entire solution of
$(\Delta+\kappa^2)u=0$, where $x=r\omega$. We denote the $n$th positive
zero of $J_\beta$ by $j_{\beta,n}$ and set
\begin{equation}\label{eq:first-zeros}
t_\ell:=j_{d/2-1+\ell,1},\qquad a_n:=j_{d/2,n},
\end{equation}
so that $t_\ell$ is the first positive zero of $\sj_\ell$ and $a_1=t_1$.
Let $\Bd$ be the open unit ball in $\R^d$. By completeness of the spherical
harmonics, the Dirichlet eigenspace of $-\Delta$ on $\Bd$ at an eigenvalue
$\kappa^2>0$ is spanned by the functions
$\sj_\ell(\kappa r)Y_\ell(\omega)$ with $\sj_\ell(\kappa)=0$.

\begin{lemma}\label{lem:bessel}
\begin{enumerate}[\rm(i)]
\item For $t>0$, the functions $\sj_\ell$ satisfy the differential equation
\[
\sj_\ell''+\frac{d-1}{t}\sj_\ell'
+\left(1-\frac{\ell(\ell+d-2)}{t^2}\right)\sj_\ell=0
\]
and the recurrences
\begin{equation}\label{eq:mode-recur}
\begin{gathered}
\sj_\ell'=\frac{\ell}{t}\sj_\ell-\sj_{\ell+1},\qquad
\sj_{\ell+1}'=\sj_\ell-\frac{\ell+d-1}{t}\sj_{\ell+1},\\
\sj_{\ell+1}=\frac{2\ell+d-2}{t}\sj_\ell-\sj_{\ell-1}.
\end{gathered}
\end{equation}
In \eqref{eq:mode-recur}, the first two recurrences hold for all
$\ell\ge0$, while the last requires $\ell\ge1$.
For every $\ell\ge0$ and $t>0$, we also have
\begin{equation}\label{eq:mode-integral}
\int_0^1 r^{d+\ell-1}\,\sj_\ell(tr)\,\dr r=\frac{\sj_{\ell+1}(t)}{t}.
\end{equation}
\item The incident wave in \eqref{eq:incident} is $v_k(x)=\sj_0(k|x|)$,
where $\sj_0'=-\sj_1$. The critical points of $v_k$ are the origin and
the spheres $|x|=a_n/k$, $n\in\N$. Moreover, $\sj_0(a_n)\ne0$ and
\begin{equation}\label{eq:hessians}
\Hess v_k(0)=-\frac{k^2}d\,\Id,\qquad
\Hess v_k(x)=-k^2v_k(x)\,\be\otimes \be\quad
\text{for }x=\frac{a_n}{k}\,\be,\ \be\in\Sph.
\end{equation}
\item We have $a_1>\pi$ and
\begin{equation}\label{eq:gap}
a_{n+1}-a_n>\pi\qquad\text{for every }n\in\N.
\end{equation}
\item The sequence $t_\ell$ is strictly increasing in $\ell$.
\end{enumerate}
\end{lemma}

\begin{proof}
(i) The differential equation and the recurrences follow from Bessel's
equation and the standard recurrence relations for $J_{d/2-1+\ell}$.
By the second recurrence in \eqref{eq:mode-recur},
\[
\frac{\dr}{\dr r}\left(r^{d+\ell-1}\sj_{\ell+1}(tr)\right)
=t\,r^{d+\ell-1}\sj_\ell(tr).
\]
Integrating from $0$ to $1$ and using \eqref{eq:modes} at $r=0$ gives
\eqref{eq:mode-integral}.

(ii) The spherical average in \eqref{eq:incident} is the unique radial
solution of \eqref{eq:incident-equation} that is regular at the origin and
takes the value one there. The first recurrence in \eqref{eq:mode-recur}
with $\ell=0$ gives $\sj_0'=-\sj_1$. Since $\sj_1$ is a positive multiple
of $t^{1-d/2}J_{d/2}(t)$ for $t>0$, this identifies the critical spheres.
Since $\sj_0'(a_n)=0$, uniqueness for the radial equation implies that
$\sj_0(a_n)\ne0$, for otherwise $\sj_0$ would vanish identically.
By radial symmetry, $\Hess v_k(0)$ is a multiple of the identity, and its
trace is $\Delta v_k(0)=-k^2$. At $x=(a_n/k)\be$, the tangential eigenvalues
of the Hessian are $k^2\sj_0'(a_n)/a_n=0$, while the radial eigenvalue is
$k^2\sj_0''(a_n)=-k^2\sj_0(a_n)$ by the radial equation.

(iii) The function $g(t)=\sqrt t\,J_{d/2}(t)$ satisfies
$-g''+(d^2-1)g/(4t^2)=g$. Let $I$ be either $(0,a_1)$ or
$(a_n,a_{n+1})$ for some $n\in\N$. Since $g(t)=O(t^{(d+1)/2})$ and
$g'(t)=O(t^{(d-1)/2})$ as $t\to0$, integration by parts is valid also
when the left endpoint is zero. Multiplying the equation by $g$,
integrating over $I$ and applying the Poincar\'e inequality, we obtain
\[
\frac{\pi^2}{|I|^2}\int_I g^2\,\dr t
\le \int_I |g'|^2\,\dr t
=\int_I g^2\,\dr t-\frac{d^2-1}{4}\int_I\frac{g^2}{t^2}\,\dr t
<\int_I g^2\,\dr t.
\]
Hence $|I|>\pi$.

(iv) Fix a non-zero spherical harmonic $Y_\ell$ of degree $\ell$.
In the subspace of functions of the form $f(r)Y_\ell(\omega)$, the
first Dirichlet eigenvalue of $-\Delta$ on $\Bd$ is $t_\ell^2$, with
radial eigenfunction $\sj_\ell(t_\ell r)$. By the Rayleigh principle,
$t_\ell^2$ is the minimum of
\[
\frac{\int_0^1\left(|f'|^2+\ell(\ell+d-2)r^{-2}|f|^2\right)r^{d-1}\,\dr r}
{\int_0^1|f|^2r^{d-1}\,\dr r}
\]
over all non-zero $f$ such that $f(r)Y_\ell(\omega)\in H^1_0(\Bd)$.
The minimiser for $\ell+1$ is admissible for $\ell$, and its Rayleigh
quotient strictly decreases when $\ell+1$ is replaced by $\ell$.
Thus $t_\ell^2<t_{\ell+1}^2$. See also \cite[\S15.6]{Watson}.
\end{proof}

%%%%%%%%%%%%%%%%%%%%%%%%%%%%%%%%%%%%%%%%%%%%%%%%%%%%%%%%%%%%%%%%
\section{Computer-assisted estimates for the tenfold domain}
\label{sec:planar-certificates}

We state here the estimates on the domain $D=D_{\mathrm{CS}}$ which are
used in \S\ref{sec:concrete-offcentre}. Their proofs combine the validated
conformal data of \cite{ColbrookStepaniants2026} with finite computations
in exact rational or ball arithmetic. An outline of the methods, the
complete derivations with all constants, and the description of the
accompanying code are given in the Supplement \cite{Supp}.
The correspondence between the statements below and the sections of
\cite{Supp} is tabulated in \cite[\S S1.1]{Supp}.
% The section numbers of the supplement are typed by hand here and after the
% four propositions. They stand for the following labels of
% CCLS-supplement-v1.tex:
%   \S S1.1 Correspondence with the main paper (unlabelled),
%   \S S2   sec:cs-direct,           \S S3.1 sec:cs-full-spectrum,
%   \S S3.2 sec:planar-cubic-check,  \S S4.1 sec:eff-reference,
%   \S S4.2 sec:eff-linear,          \S S4.3 sec:eff-nonlinear,
%   \S S4.4 sec:effective-moment.
Throughout, $D$ is normalised by $\mu=1$, and $P:\D\to D$ is the conformal
map with $P(0)=0$, $P'(0)>0$.

\begin{proposition}\label{prop:cert-geometry}
Let $b(\theta)$ denote the polar radius of $\partial D$.
\begin{enumerate}[\rm(i)]
\item The domain $D$ is star-shaped with respect to the origin, and
\begin{equation}\label{eq:planar-reference-radii}
30.52<b(\theta)<33.42 .
\end{equation}
\item The function $J_4$ does not vanish on the interval $[30.52,33.42]$,
and $|J_4|>0.008$ there. Consequently the constant $m_3$ in
\eqref{eq:M3-expansion} satisfies
\[
|m_3|=\frac1{12}\left|\int_0^{2\pi}b(\theta)^4J_4(b(\theta))\,\dr\theta\right|
>\frac{2\pi}{12}\cdot30^4\cdot0.008>3000 .
\]
\item The boundary radii $r_+$ and $r_-$ of $D$ on its two classes of
symmetry rays satisfy $r_+>33.4$ and $r_-<31.03$. For this calculation choose the
positive real axis along a symmetry ray of radius $r_-$. For the positively
ordered boundary points $z_\pm=r_+e^{\pm\ir\pi/10}$ and $z_0=r_-$,
\[
\det\left(z_0-z_-,\,z_+-z_-\right)
=2r_+\sin\frac\pi{10}\left(r_--r_+\cos\frac\pi{10}\right)<-14 .
\]
Hence $D$ is not convex, and neither is any domain whose boundary is
sufficiently close to $\partial D$ in the Hausdorff distance.
\end{enumerate}
\end{proposition}

Parts (i) and (ii) are proved in \cite[\S S3.2]{Supp}, and part (iii) in
\cite[\S S4.3]{Supp}.

\begin{proposition}\label{prop:cert-spectral}
\begin{enumerate}[\rm(i)]
\item The multiplicity of the Dirichlet eigenvalue $\mu=1$ of $D$ is at
most three.
\item Every Dirichlet eigenvalue $\lambda\ne1$ of $D$ with an
eigenfunction which is even with respect to the reflection in a symmetry
axis of $D$ satisfies
\begin{equation}\label{eq:effective-gap}
|\lambda-1|>0.000079 .
\end{equation}
\end{enumerate}
\end{proposition}

Part (i) is proved in \cite[\S S3.1]{Supp}, and part (ii) in
\cite[\S S4.1]{Supp}.

\begin{proposition}\label{prop:cert-centred}
There exists a family of domains $D(t)$, $0\le t\le10^{-12}$, depending
analytically on $t$, such that $D(0)=D$ and, for every
$t\in(0,10^{-12}]$, the domain $D(t)$ with the coefficient
$\sigma=1/t$ is non-scattering for $J_0(\sqrt t\,|x|)$. Each $D(t)$ is simply
connected and $\Dih_{10}$-invariant, has a real-analytic boundary, and is
not an ellipse.
\end{proposition}

The proof is given in \cite[\S S2]{Supp}.

\begin{proposition}\label{prop:cert-effective}
Fix $\bb_*$, $\be$, $R$ and $I$ as in \S\ref{sec6.3}.
Let $k_0=10^{-11}$, $L=34$ and $\epsilon=2\cdot10^{-10}$. There exist a
real-valued function $\delta_{\mathrm{c}}(k,\tau)$ and conformal maps $P_{k,\tau}\colon
\D\to\C$, univalent in a neighbourhood of $\overline\D$ and symmetric with
respect to the chosen axis, which depend analytically on $(k,\tau)$ for
$|k|\le k_0$ and $\tau$ in a neighbourhood of $I$, with $P_{0,\tau}=P$,
such that for $0<k\le k_0$ and $\tau=1/a_n$, $n\in\N$, the domain
\[
\Omega_{k,n}=\frac{a_n+\delta_{\mathrm{c}}(k,\tau)}{k}\,\be+R\,P_{k,\tau}(\D)
\]
with the coefficient $\sigma=k^{-2}$ is non-scattering for $J_0(k|x|)$. For
small $k$ these are the domains of Theorem~\ref{thm:concrete-offcentre};
see \cite[\S S4.3]{Supp}.
For each $0<k\le k_0$ the following properties hold.
\begin{enumerate}[\rm(i)]
\item For every $\tau\in I$ we have
\begin{equation}\label{eq:planar-placement-bounds}
\frac{|\delta_{\mathrm{c}}(k,\tau)|}{kL}\le0.075,\qquad
\|P_{k,\tau}-P\|_{L^\infty(\D)}<\epsilon .
\end{equation}
\item The domains $\Omega_{k,n}$, $n\in\N$, have pairwise disjoint
closures and are not convex.
\item The function
$\tau\mapsto\left|\mathcal M_3\left(P_{k,\tau}(\D)\right)\right|$ is
strictly increasing on $I$ and vanishes at $\tau=0$.
\end{enumerate}
\end{proposition}

The existence statement and parts (i) and (ii) are proved in
\cite[\S\S S4.2--S4.3]{Supp}, and part (iii) in \cite[\S S4.4]{Supp}.

%%%%%%%%%%%%%%%%%%%%%%%%%%%%%%%%%%%%%%%%%%%%%%%%%%%%%%%%%%%%%%%%


\begin{thebibliography}{CCLS26supp}
\phantomsection\addcontentsline{toc}{section}{References}
\small

\bibitem[BrScTa73]{BST}
L.~Brown, B.~M.~Schreiber, and B.~A.~Taylor,
\emph{Spectral synthesis and the Pompeiu problem},
Ann. Inst. Fourier (Grenoble) \textbf{23} (1973), no.~3, 125--154.
\mydoi{10.5802/aif.474}.

\bibitem[BuTo03]{BT}
B.~Buffoni and J.~Toland,
\emph{Analytic Theory of Global Bifurcation: An Introduction},
Princeton University Press, 2003.
\mydoi{10.2307/j.ctt1dwstqb}.

\bibitem[CCLS26supp]{Supp}
F.~Cakoni, M.~J.~Colbrook, M.~Levitin, and G.~Stepaniants,
\emph{Computer-assisted estimates for the tenfold planar Schiffer domain},
supplement to the present paper (2026).
\href{https://michaellevitin.net/non-scattering.html\#CCLS26}{michaellevitin.net}
and \href{https://github.com/michaellevitin/non-scattering}{github}.

\bibitem[CaCoHa23]{CakoniColtonHaddar2023}
F.~Cakoni, D.~Colton and H.~Haddar,
\emph{Inverse Scattering Theory and Transmission Eigenvalues},
2nd edition, CBMS-NSF Regional Conference Series in Applied Mathematics
\textbf{98}, SIAM, Philadelphia, 2023.
\mydoi{10.1137/1.9781611977424}.

\bibitem[CaLe26]{CL}
F.~Cakoni and M.~Levitin,
\emph{A family of homogeneous convex non-scattering domains with analytic
non-circular boundaries},
preprint (2026).
\myarXiv{2611.25999}.

\bibitem[CaVo23]{CV}
F.~Cakoni and M.~S.~Vogelius,
\emph{Singularities almost always scatter: Regularity results for
non-scattering inhomogeneities},
Comm. Pure Appl. Math. \textbf{76} (2023), 4022--4047.
\mydoi{10.1002/cpa.22117}.

\bibitem[CLdDP26]{CaoLaboraDeDiosPont2026}
G.~Cao-Labora and J.~de~Dios~Pont,
\emph{Counterexamples to Schiffer's conjecture},
preprint (2026).
\myarXiv{2608.05114}.

\bibitem[CoSt26a]{ColbrookStepaniants2026}
M.~J.~Colbrook and G.~Stepaniants,
\emph{A computer-assisted counterexample to the planar Pompeiu and
Schiffer conjectures},
preprint (2026), to appear in Invent. Math.
\myarXiv{2608.01579}.

\bibitem[CoSt26b]{ColbrookStepaniants2026b}
M.~J.~Colbrook and G.~Stepaniants,
\emph{Strictly convex counterexamples to the Schiffer and Berenstein
conjectures in every dimension},
preprint (2026).
\myarXiv{2612.38035}.

\bibitem[CoKr19]{ColtonKress2019}
D.~Colton and R.~Kress,
\emph{Inverse Acoustic and Electromagnetic Scattering Theory},
4th edition, Applied Mathematical Sciences \textbf{93},
Springer, Cham, 2019.
\mydoi{10.1007/978-3-030-30351-8}.

\bibitem[CrRa71]{CR}
M.~G.~Crandall and P.~H.~Rabinowitz,
\emph{Bifurcation from simple eigenvalues},
J. Funct. Anal. \textbf{8} (1971), 321--340.
\mydoi{10.1016/0022-1236(71)90015-2}.

\bibitem[DVEnPS23]{DEP}
M.~Dom\'inguez-V\'azquez, A.~Enciso, and D.~Peralta-Salas,
\emph{Overdetermined boundary problems with nonconstant Dirichlet and
Neumann data},
Anal. PDE \textbf{16} (2023), 1989--2003.
\mydoi{10.2140/apde.2023.16.1989}.

\bibitem[GiTr01]{GilbargTrudinger}
D.~Gilbarg and N.~S.~Trudinger,
\emph{Elliptic Partial Differential Equations of Second Order},
Classics in Mathematics, Springer-Verlag, Berlin, 2001.
\mydoi{10.1007/978-3-642-61798-0}.

\bibitem[Gu26]{Guo2026}
J.~Guo,
\emph{Convex counterexamples to the Schiffer and Pompeiu conjectures in
dimensions 2--18, 20, and 21},
preprint (2026).
\myarXiv{2609.35419v3}.

\bibitem[HoVo26]{HV1}
N.~Hovsepyan and M.~S.~Vogelius,
\emph{Scattering from analytic and piecewise analytic inhomogeneities},
Arch. Ration. Mech. Anal. \textbf{250} (2026), Paper No.~60.
\mydoi{10.1007/s00205-026-02215-2}.

\bibitem[KiNi77]{KinderlehrerNirenberg}
D.~Kinderlehrer and L.~Nirenberg,
\emph{Regularity in free boundary problems},
Ann. Scuola Norm. Sup. Pisa Cl. Sci. (4) \textbf{4} (1977), 373--391.
\url{https://www.numdam.org/item/ASNSP_1977_4_4_2_373_0/}.

\bibitem[KLSS24]{KLSS}
P.-Z.~Kow, S.~Larson, M.~Salo, and H.~Shahgholian,
\emph{Quadrature domains for the Helmholtz equation with applications to
non-scattering phenomena},
Potential Anal. \textbf{60} (2024), 387--424.
\mydoi{10.1007/s11118-022-10054-5}.

\bibitem[SaSh21]{SS}
M.~Salo and H.~Shahgholian,
\emph{Free boundary methods and non-scattering phenomena},
Res. Math. Sci. \textbf{8} (2021), Paper No.~58.
\mydoi{10.1007/s40687-021-00294-z}.


\bibitem[SaSh25]{SaSh}
M.~Salo and H.~Shahgholian,
\emph{A free boundary approach to non-scattering obstacles with vanishing contrast},
preprint (2025), to appear in Arch. Rational Mech. Anal.
 \myarXiv{2506.22328}.

\bibitem[VoXi25]{VX25}
M.~S.~Vogelius and J.~Xiao,
\emph{Finiteness results for nonscattering Herglotz waves: The case of
inhomogeneities obtained by very general perturbations of disks},
SIAM J. Math. Anal. \textbf{57} (2025), 5135--5160.
\mydoi{10.1137/24M1709844}.

\bibitem[Wa44]{Watson}
G.~N.~Watson,
\emph{A Treatise on the Theory of Bessel Functions},
2nd edition, Cambridge University Press, Cambridge, 1944.

\bibitem[Wi76]{Williams}
S.~A.~Williams,
\emph{A partial solution of the Pompeiu problem},
Math. Ann. \textbf{223} (1976), 183--190.
\mydoi{10.1007/BF01360881}.

\bibitem[Xi26]{Xiao2026}
J.~Xiao,
\emph{Finiteness of nonscattering wavenumbers for Herglotz incident waves},
SIAM J. Math. Anal. \textbf{58} (2026), 5752--5779.
\mydoi{10.1137/26M185484}.

\end{thebibliography}
\end{document}